\documentclass[reqno]{amsart}

\usepackage{amsmath}
\usepackage{amsfonts}
\usepackage{amssymb}
\usepackage{amsthm}
\usepackage{thmtools}
\usepackage{amscd}
\usepackage{euscript}
\usepackage[shortlabels]{enumitem}
\setlist[enumerate]{font=\upshape}
\setlist[itemize]{font=\upshape}
\usepackage{subcaption}
\usepackage{stmaryrd}
\usepackage[dvipsnames]{xcolor}
\usepackage[hypertexnames=false]{hyperref}
    \hypersetup{
        colorlinks,
        linkcolor={blue!50!white},
        citecolor={blue!50!white},
        urlcolor={blue!80!white}
    }
\usepackage{comment}

\newtheorem{theorem}{Theorem}[section]
\newtheorem*{theorem*}{Theorem}
\newtheorem{claim}[theorem]{Claim}
\newtheorem{corollary}[theorem]{Corollary}
\newtheorem{lemma}[theorem]{Lemma}

\newtheorem{proposition}[theorem]{Proposition}

\theoremstyle{definition}

\newtheorem{remark}[theorem]{Remark}

\newtheorem{definition}[theorem]{Definition}

\renewcommand{\emptyset}{\varnothing}

\newcommand{\trace}{\textstyle{\int}}
\newcommand{\<}{\langle}
\newcommand{\st}{:}
\newcommand{\ot}{\mathop{\rm ot}\nolimits}
\newcommand{\restrict}{\upharpoonright}
\newcommand{\res}{\mathrm{|}}
\newcommand{\crit}{\mathop{\rm crit}}

\newcommand{\REG}{{\rm REG}}

\newcommand{\SING}{{\rm SING}}
\newcommand{\LIM}{{\rm LIM}}

\renewcommand{\>}{\rangle}
\renewcommand{\tilde}{\widetilde}
\newcommand{\cohere}{\text{coh}}
\newcommand{\avoid}{\text{avo}}

\newcommand{\dd}{d}

\newcommand{\FF}{{\mathcal F}}

\newcommand{\ZFC}{\mathrm{ZFC}}

\newcommand{\NS}{\mathrm{NS}}

\numberwithin{equation}{section}

\begin{document}

\title[Hypersquares]{Hypersquares
}
\author{Joan Bagaria}
\address{ICREA (Instituci\'o Catalana de Recerca i Estudis Avan\c{c}ats) and
\newline \indent Departament de Matem\`atiques i Inform\`atica, Universitat de Barcelona. 
Gran Via de les Corts Catalanes, 585,
08007 Barcelona, Catalonia.}
\email{joan.bagaria@icrea.cat}

\author{Brent Cody}
\address{Department of Mathematics and Applied Mathematics.
Virginia Commonwealth University. Grace E. Harris Hall, 1015 Floyd Ave., room 4110. Richmond, Virginia 23284, USA.}

\email{bmcody@vcu.edu}
\thanks{The work of the first author was partially supported by  the Generalitat de Catalunya (Catalan Government) under grant 2021 SGR 00348, and by the Spanish
Government under grant PID2023-147428NB-I00.}

\date{\today }
\subjclass[2010]{03E05, 03E35, 03E45, 03E55}
\keywords{Derived topology, ordinals, stationary reflection, indescribable cardinals, square sequences, hypersquares}

\begin{abstract}
We show that diagonal hypersquares avoiding hyperstationary sets exist in the constructible universe, $L$. This extends results of Jensen and Brickhill-Welch on the existence of square and hypersquare sequences in $L$, respectively. After giving a new proof of the Brickhill-Welch result, we prove that, in $L$, regular uncountable cardinals $\kappa$ carry diagonal hypersquare sequences that avoid some $\xi$-stationary subset of any $\xi$-stationary subset of $\kappa$, for each $\xi < \kappa^+$, provided that $\kappa$ is not $\Pi^1_\xi$-indescribable, which is a necessary requirement. As a consequence, in $L$, a regular cardinal $\kappa$ is $\Pi^1_\xi$-indescribable if and only if it is $(\xi+1)$-stationary, for $0< \xi<\kappa^+$. Thus, in $L$, the incompactness witnessed by hypersquares persists at every level $\xi<\kappa^+$ of the indescribability hierarchy, even at cardinals satisfying strong forms of reflection and compactness, and it fails only where it must, namely at $\Pi^1_\xi$-indescribable cardinals.

%the theorem we be viewed as the strongest possible demonstration  of incompactness, which occurs in the least set-theoretic universe, $L$, modulo the existence of indescribable cardinals.
\end{abstract}

\maketitle

\tableofcontents

\section{Introduction}\label{section_introduction}
Compactness is a fundamental notion in mathematics. It takes different forms, but in general, compactness refers to the quality of a mathematical object $A$ (a structure, a topological space, a cardinal number, etc.) by which if the sub-objects of $A$ of cardinality smaller than the cardinality of $A$ (or, e.g., just the finite ones) satisfy a certain property, then $A$ also satisfies it. Typical examples are the compactness of first-order logic: a first-order theory $T$ has a model if and only if every finite subset of $T$ has a model; or the compactness of a topological space: if no finite subset of a set $\mathcal{C}$ of open subsets of $X$ covers the space, then $\mathcal{C}$ does not cover it either.
A dual notion to compactness is that of \emph{reflection}, namely if $A$ has a given property, then some small sub-object of $A$ also has the property. Thus, $A$ is compact with respect to some property  $P$ if and only if $A$ reflects the property not-$P$. 
Now, it is a well-known fact that strong reflection properties (dually, strong forms of compactness) are a consequence of the existence of large cardinals. For example, a celebrated result of Magidor \cite{Mag} shows that if $\kappa$ is a supercompact cardinal then every second-order property of a structure $A$ in a language of size less than $\kappa$ reflects to a substructure of cardinality less than $\kappa$; in fact, the least supercompact cardinal is the least cardinal with this property. Further examples are given in \cite{BM2} for strongly compact cardinals: if $\kappa$ is strongly compact, then for every graph that is not countably chromatic there exists a subgraph of cardinality less than $\kappa$ that is not countably chromatic. Even much weaker large cardinals, such as weakly-compact cardinals, imply strong forms of compactness, as we shall shortly see. In fact, weakly compact cardinals owe their name to a compactness property: an inaccessible cardinal $\kappa$ is weakly compact if every theory of size $\kappa$ in the infinitary logic $\mathcal{L}_{\kappa,\kappa}$, all of whose subsets of size less than $\kappa$ has a model, has a model. Strongly compact cardinals are defined by the same property for theories of arbitrary size \cite{Kan:THI}.
 
In this article we are concerned with incompactness, and more precisely with the dividing line between compactness and incompactness. We shall work in G\"odel's constructible universe, $L$, which is the smallest transitive model of $\ZFC$ containing all of the ordinals. It is well-known that $L$ is a rich source of counterexamples to compactness. Prominent instances are the non-reflection of stationary subsets, or the existence of $\kappa$-Suslin trees, i.e., trees of size $\kappa$ with no chains or antichains of size $\kappa$, on all regular uncountable cardinals that are not weakly compact \cite{Je:FS}. However, since weakly-compact cardinals, or the stronger indescribable cardinals, may actually exist in $L$, some compactness properties on those cardinals, like the reflection of stationary subsets or the existence of Suslin trees on them, cannot be avoided. Thus, in $L$, the dividing line between compactness and incompactness for these two properties is exactly weak compactness.

%But, in $L$, weak compactness is the only obstruction to these two forms of compactness: Jensen \cite{Je:FS} showed that, in $L$, every regular uncountable cardinal that is not weakly copmact carries a $\kappa$-Suslin tree and a stationary subset that does not reflect (see Theorem \ref{theorem_jensen}).

%====================

In his seminal paper on the fine structure of the constructible universe, Jensen \cite{Je:FS} proved that, in $L$, a regular uncountable cardinal $\kappa$ is weakly compact if and only if every stationary subset of $\kappa$ reflects, meaning that whenever $S\subseteq\kappa$ is stationary in $\kappa$ there is an $\alpha<\kappa$, with uncountable cofinality, such that $S\cap\alpha$ is stationary in $\alpha$. The forward direction is straightforward, given that the weak compactness of a cardinal is equivalent to its $\Pi^1_1$-indescribability, and being stationary is a $\Pi^1_1$ property. For the reverse direction, Jensen proved something more, namely that, in $L$, each regular non-weakly compact cardinal carries a certain kind of \emph{square sequence} which prevents some stationary subset of $\kappa$ from reflecting. Since weak compactness can be viewed as the first level of a transfinite hierarchy of indescribability hypotheses (namely, $\Pi^1_\xi$-indescribable cardinals), it is natural to wonder whether Jensen's results on weak compactness, stationary reflection and square sequences in $L$ can be generalized to higher indescribability. Previous work in this direction by the first author and coauthors \cite{MR3894041, BMS:15}, as well as by Brickhill and Welch \cite{BrWe, Br:Thesis}, establishes, in $L$, characterizations of $\Pi^1_\xi$-indescribable cardinals $\kappa$, for $\xi<\kappa$, in terms of transfinitely iterated stationary reflection principles; Brickhill and Welch obtained theirs by generalizing Jensen's square sequences to sequences we call \emph{hypersquares}.

In this article we introduce certain diagonal square sequences that allow for a further extension of these results to include characterizations, in $L$, of $\Pi^1_\xi$-indescribable cardinals $\kappa$, where $\kappa\leq \xi<\kappa^+$, which were studied in \cite{MR4693983}. Together with the results of Brickhill and Welch, this shows that the situation at weak compactness persists along the whole transfinite indescribability hierarchy: in $L$, for every $\xi<\kappa^+$, a corresponding form of incompactness, witnessed by hypersquares, holds at $\kappa$ unless it is ruled out by the $\Pi^1_\xi$-indescribability of $\kappa$. The hypersquares at level $\xi$ exist at every cardinal that is $\Pi^1_\zeta$-indescribable for all $\zeta<\xi$ but not $\Pi^1_\xi$-indescribable, and so, when $\xi\geq 2$, they are compatible with weak compactness. Thus, as $\xi$ increases, hypersquares are incompactness principles that are compatible with increasingly strong forms of compactness.

\medskip

Let us now describe these results in more detail, beginning with Jensen's theorem, before stating our main results precisely. Working in $L$, and assuming that a regular uncountable cardinal $\kappa$ is not weakly compact and $A$ is a stationary subset of $\kappa$, Jensen showed that there is a nonreflecting stationary subset of $A$ whose non-reflection is witnessed by a coherent sequence of club subsets of limit ordinals less than $\kappa$. More precisely, letting $\LIM_\kappa$ be the set of limit ordinals smaller than $\kappa$, Jensen proved the following theorem:

\begin{theorem}[\cite{Je:FS}]\label{theorem_jensen}
    Assume $V=L$. Let $\kappa$ be an uncountable regular cardinal that is not weakly compact. For every stationary subset $A$ of $\kappa$ there exists a stationary $E_A\subseteq A$ and a sequence $\vec{C}=\langle C_\alpha :\alpha \in \LIM_\kappa\rangle$ such that the following properties hold.
    \begin{enumerate}
        \item For all $\alpha\in\LIM_\kappa$, $C_\alpha$ is a closed unbounded (i.e., club) subset of $\alpha$.
        \item For all $\alpha\in\LIM_\kappa$, if $\beta<\alpha$ and $\beta$ is a limit point of $C_\alpha$ then $C_\beta =C_\alpha \cap \beta$.
        \item $\vec{C}$ \emph{avoids} $E_A$, i.e., for all $\alpha\in\LIM_\kappa$ if $\beta<\alpha$ is a limit point of $C_\alpha$ then $\beta\notin E_A$.
    \end{enumerate}
\end{theorem}

\begin{corollary}[\cite{Je:FS}]
\label{corollary_wc_equiv_to_stat_refl}
Assume $V=L$. A regular uncountable cardinal $\kappa$ is weakly compact if and only if every stationary subset $S$ of $\kappa$ reflects.
\end{corollary}

A sequence $\vec{C}=\langle C_\alpha :\alpha \in \LIM_\kappa\rangle$ satisfying (1) and (2) as in Theorem \ref{theorem_jensen} is called a \emph{coherent sequence on $\kappa$}, and we refer to a sequence satisfying (1)-(3) as a \emph{square sequence on $\kappa$ avoiding $E_A$}. As in Jensen's proof, the sets $C_\alpha$ in all the square sequences considered in this paper are obtained from \emph{traces}, i.e., sets of ordinals $\beta<\alpha$ at which the transitive collapse of a Skolem hull of  a level of $L$ sends $\alpha$ to $\beta$ (see Sections \ref{section_traces_filtrations} and \ref{section_diagonal_traces_filtrations}), although the definitions of the particular traces we use become more complicated for larger $\xi$. 

\medskip
The first author, Magidor and Sakai \cite{BMS:15} introduced an iterated form of stationary reflection, called $n$-stationarity, and generalized Corollary \ref{corollary_wc_equiv_to_stat_refl} by proving that, in $L$, a cardinal $\kappa$ is $\Pi^1_n$-indescribable if and only if it is $(n+1)$-stationary. Subsequently, the first author \cite{MR3894041}, and independently Brickhill and Welch \cite{BrWe, Br:Thesis}, introduced  transfinite notions of indescribability as well as transfinitely iterated versions of stationary reflection, called $\xi$-stationarity and proved that, in $L$, for a cardinal $\kappa$ and an ordinal $\xi<\kappa$, $\kappa$ is $\Pi^1_\xi$-indescribable if and only if it is $(\xi+1)$-stationary. Although the first author's proof avoided the use of square-like sequences, Brickhill and Welch's proof resembled the form of Jensen's original argument. 

While Jensen's squares are sequences of clubs $C_\alpha$ in $\alpha$ with certain properties, the generalized square sequences that appear in the next theorem of Brickhill and Welch in \cite{BrWe} are sequences of pairs $(C_\alpha,\eta_\alpha)$, where each $\eta_\alpha$ is an ordinal less than $\alpha$ and $C_\alpha$ is an $\eta_\alpha$-club, which entails that $C_\alpha$ is a member of the natural filter base for the filter dual to the non-$\eta_\alpha$-stationary ideal when it is nontrivial. The notions of $\eta_\alpha$-club and $\eta_\alpha$-stationary set, as given  in \cite{BrWe}, will be defined in section \ref{section_hyperstat_and_indesc} below.
%
%For the reader's convenience, let us state the definitions for the first few levels of $\xi$-stationary sets and $\xi$-clubs before phrasing the next definition and theorem. Suppose $S,C\subseteq\kappa$.
%\begin{itemize}
    %\item $S$ is \emph{$0$-stationary in $\kappa$} if it is unbounded in $\kappa$.
    %\item $S$ is \emph{$1$-stationary in $\kappa$} if it is stationary in $\kappa$.
    %\item $S$ is \emph{$2$-stationary in $\kappa$} if whenever $T\subseteq\kappa$ is stationary in $\kappa$ there is an $\alpha\in S$ such that $T\cap\alpha$ is stationary in $\alpha$.
    %\item $C$ is \emph{$0$-club in $\kappa$} if it is club in $\kappa$.
    %\item $C$ is \emph{$1$-club in $\kappa$} if it is stationary in $\kappa$ and, for $\alpha<\kappa$, whenever $C\cap\alpha$ is stationary in $\alpha$ we have $\alpha\in C$.
    %\item $C$ is \emph{$2$-club in $\kappa$ if it is $2$-stationary in $\kappa$ and, for $\alpha<\kappa$,  whenever $C\cap\alpha$ is $2$-stationary in $\alpha$ we have $\alpha\in C$.}
%\end{itemize}

\begin{definition}[{\cite[Definition 3.31]{BrWe}}]
\label{definition_hypersquare}
Let $0< \xi<\kappa$ be ordinals. A \emph{$\square^{<\xi}_\kappa$-sequence} on $\Gamma \subseteq \LIM_\kappa$ is a sequence $\<(C_\alpha,\eta_\alpha)\st \alpha\in\Gamma\>$ such that for each $\alpha\in \Gamma$:
\begin{enumerate}
    \item $\eta_\alpha<\xi$ and $C_\alpha$ is $\eta_\alpha$-club in $\alpha$ and
    \item whenever $\beta<\alpha$ and $C_\alpha$ is $\eta_\alpha$-stationary in $\beta$, we have $\beta\in \Gamma$ with $\eta_\beta=\eta_\alpha$ and $C_\beta=C_\alpha\cap\beta$.
\end{enumerate}
We say that a $\square^{<\xi}_\kappa$-sequence $\<(C_\alpha,\eta_\alpha)\st \alpha\in\Gamma \>$ \emph{avoids} $E\subseteq\kappa$ if for all $\alpha \in \Gamma$, whenever $\beta<\alpha$ and $C_\alpha$ is $\eta_\alpha$-stationary in $\beta$ we have $\beta\notin E$.
\end{definition}

Notice that in the case $\xi=1$, a $\square^{<1}_\kappa$-sequence on $\Gamma$ is just a coherent sequence on $\Gamma$, and the notion of avoiding a set coincides with the one in Theorem \ref{theorem_jensen}.

\begin{restatable}[{Brickhill and Welch, \cite[Theorem 3.32]{BrWe}}]{theorem}{retateBWhypersquares}
\label{theorem_BW_hypersquares}
Assume $V=L$. Suppose $\kappa$ is a cardinal and $\xi <\kappa$. If $\kappa$ is $\Pi^1_\zeta$-indescribable for every $\zeta <\xi$ but not $\Pi^1_\xi$-indescribable, then for every set $A\subseteq \kappa$, which is $\xi$-stationary in $\kappa$, there exists $E_A\subseteq A$, which is also $\xi$-stationary in $\kappa$, and there exists a $\square_\kappa^{<\xi}$-sequence $\vec{C}=\<(C_\alpha,\eta_\alpha)\st\alpha\in\LIM_\kappa\>$ that avoids $E_A$.
Consequently, if $\kappa$ is $(\xi +1)$-stationary then $\kappa$ is $\Pi^1_\xi$-indescribable.
\end{restatable}

%\begin{theorem} \cite[Theorem 3.32]{BrWe} \label{theorem_BW_hypersquares} $(V=L)$ Suppose $\kappa$ is a cardinal and $\xi <\kappa$. If $\kappa$ is $\Pi^1_\zeta$-indescribable for every $\zeta <\xi$ but not $\Pi^1_\xi$-indescribable, then for every set $A\subseteq \kappa$, which is $\xi$-stationary in $\kappa$, there exists $E_A\subseteq A$, which is also $\xi$-stationary in $\kappa$, and there is a $\square_\kappa^{<\xi}$-sequence $\vec{C}=\<(C_\alpha,\eta_\alpha)\st\alpha\in\LIM_\kappa\>$ that avoids $E_A$. Consequently, if $\kappa$ is $(\xi +1)$-stationary then $\kappa$ is $\Pi^1_\xi$-indescribable.\end{theorem}

As shown by Brickhill and Welch \cite[Theorem 3.32]{BrWe}, the existence of a $\square_\kappa^{<\xi}$-sequence avoiding $E_A$ implies that no proper initial segment of $E_A$ is $\xi$-stationary. So, it follows as a corollary of Theorem \ref{theorem_BW_hypersquares} that, in $L$, $\kappa$ is $\Pi^1_\xi$-indescribable if and only if it is $(\xi+1)$-stationary, a result first established in \cite{MR3894041}.

%Let us note that, similarly as in the original result of Jensen (Theorem \ref{theorem_jensen}), and as we will see below, the $\eta_\alpha$-clubs $C_\alpha$ appearing in the $\square^{<\xi}_\kappa$-sequence of Theorem \ref{theorem_BW_hypersquares} can also be defined using \emph{$\Pi^1_{\eta_\alpha}$-traces}, which now  are sets of the form \[\trace^{\eta_\alpha}(L_{\nu_\alpha},p_\alpha,\alpha)\] where $\nu_\alpha>\alpha$ is a limit ordinal, $p_\alpha\in L_{\nu_\alpha}^{<\omega}$ is a  parameter and $\beta\in \trace^{\eta_\alpha}(L_{\nu_\alpha},p_\alpha,\alpha)$ implies that the transitive collapse $\pi:L_{\nu_\alpha}\{p_\alpha\cup\beta\cup\{\alpha\}\}\to L_{\bar\nu_\beta}$ of the Skolem hull of $\{p_\alpha\cup\beta\cup\{\alpha\}\}$ in $L_{\nu_\alpha}$  satisfies $\pi(\alpha)=\beta$ and $L_{\bar\nu_\beta}$ is $\Pi^1_{\eta_\alpha}$-correct at $\beta$.

%In the context of studying certain large cardinal hierarchies, Sharpe and Welch \cite{MR2817562} introduced a diagonal notion of $\Pi^1_\xi$-indescribability of a cardinal $\kappa$, for $\xi<\kappa^+$, formulated in terms of games.

\medskip
The results and definitions discussed up to this point concern $\Pi^1_\xi$-indescribable cardinals $\kappa$, sets that are $\xi$-stationary in $\kappa$, and $\square^{<\xi}_\kappa$-sequences for $\xi<\kappa$. For $\xi\geq\kappa$, $\Pi^1_\xi$-sentences are transfinite with length at least $\kappa$, and there are many such sentences true about $\kappa$ that do not reflect to any $\alpha<\kappa$. However, using canonical functions, the second author \cite{MR4693983} introduced a diagonal version of indescribability, formulated in such a way that when $\kappa$ has certain large cardinal properties, for all $\xi<\kappa^+$ and for every $\Pi^1_\xi$-sentence $\varphi$ that is true about $\kappa$, there is a $\alpha<\kappa$ such that a canonically defined restricted sentence $\varphi\res^\kappa_\alpha$ is true about $\alpha$. The second author \cite[Section 6]{MR4693983} also introduced a diagonal version of iterated stationarity, which allows, under certain conditions, for sets $S\subseteq\kappa$ to be $\xi$-stationary for all $\xi<\kappa^+$  (see Definition \ref{definition_diagonal_xi_stationary}, Definition \ref{definition_diagonal_xi_s_stationary} and Section \ref{section_diagonal_hyperstationarity}). For example, every measurable cardinal $\kappa$ is $\Pi^1_\xi$-indescribable, and thus also $(\xi+1)$-stationary for all $\xi<\kappa^+$ \cite{MR4693983}, and below any subtle cardinal $\kappa$ there are many cardinals $\alpha$ which are $\Pi^1_\xi$-indescribable and $(\xi+1)$-stationary for all $\xi<\alpha^+$ \cite{MR4594301}. In the following result, the sets $C_\alpha$ appearing in the hypersquare are $\eta_\alpha$-club subsets of $\alpha$ (as defined in \ref{def_xi_club} below) where, given that $f^\kappa_\xi:\kappa\to\kappa$ is the $\xi$-th canonical function at $\kappa$, we have $\eta_\alpha<f^\kappa_\xi(\alpha)<\alpha^+$. In contrast to the case $\xi<\kappa$,
however, arguments and definitions that previously worked for all $\alpha<\kappa$
often hold only for club-many $\alpha<\kappa$. For this reason, the
hypersquares obtained in the case $\kappa\leq\xi<\kappa^+$ involve
additional club sets.

\begin{definition}
\label{definition_diagonal_hypersquare}
Let $0< \xi<\kappa^+$ be ordinals. A \emph{$\square^{<\xi}_\kappa$-sequence} on $\Gamma \subseteq \LIM_\kappa$ is a sequence $\<(C_\alpha,\eta_\alpha)\st \alpha\in\Gamma\>$ such that for all $\alpha\in\Gamma$, the following properties hold.
\begin{enumerate}
    \item The ordinal $\eta_\alpha$ is less than $f^\kappa_\xi(\alpha)$ and $C_\alpha$ is a $\eta_\alpha$-club in $\alpha$.
    \item There is a club $C_\alpha^\cohere$ in $\alpha$ such that whenever $\beta\in C_\alpha^\cohere$ and $C_\alpha\cap\beta$ is $f^\alpha_{\eta_\alpha}(\beta)$-stationary in $\beta$, we have $\beta\in \Gamma$ with $\eta_\beta=f^\alpha_{\eta_\alpha}(\beta)$ and $C_\beta=C_\alpha\cap \beta$.
\end{enumerate}
We say that a $\square^{<\xi}_\kappa$-sequence $\<(C_\alpha,\eta_\alpha)\st \alpha\in\Gamma \>$ \emph{avoids} $E\subseteq\kappa$ if for all $\alpha\in\Gamma$, there is a club $C_\alpha^\avoid$ such that whenever $\beta\in C_\alpha^\avoid$ and $C_\alpha$ is $f^\alpha_{\eta_\alpha}(\beta)$-stationary in $\beta$, then $\beta\notin E$.
\end{definition}

We shall refer in general to square sequences $\square^{<\xi}_\kappa$, for $\xi <\kappa^+$, as \emph{hypersquare sequences}, or simply as \emph{hypersquares}.

Our main result is the following theorem, which extends the results of Jensen and Brickhill--Welch on the existence of square and hypersquare sequences on regular uncountable cardinals $\kappa$ that avoid some $\xi$-stationary subset of any $\xi$-stationary subset of $\kappa$ to all $\xi<\kappa^+$, provided that $\kappa$ is not $\Pi^1_\xi$-indescribable. This is a necessary requirement since every $\Pi^1_\xi$-indescribable cardinal is $(\xi+1)$-stationary \cite[Proposition 6.18]{MR4693983}, whereas the existence of such a hypersquare implies that $\kappa$ is not $(\xi+1)$-stationary. Thus, in $L$, the incompactness witnessed by hypersquares fails only where it must, namely at $\Pi^1_\xi$-indescribable cardinals (see Corollary \ref{corollary_characterization} below).

%is the ultimate generalisation of the results of Jensen and Brickhill-Welch  with respect to the existence of square and hypersquare sequences on regular cardinals $\kappa$ that avoid some $\xi$-stationary subset of any $\xi$-stationary subset of $\kappa$, for each $\xi < \kappa^+$, provided that $\kappa$ is not $\Pi^1_\xi$-indescribable, which is a necessary requirement. Thus, it may be argued that the theorem is the strongest possible demonstration  of incompactness, which occurs in the least set-theoretic universe, $L$, modulo the existence of indescribable cardinals.

\begin{restatable}{theorem}{retateDiagonalHypersquareTheorem}
\label{theorem_diagonal_squares}
Assume $V=L$. Suppose $\kappa$ is a regular uncountable cardinal and $0<\xi<\kappa^+$. If $\kappa$ is $\Pi^1_\zeta$-indescribable for all $\zeta<\xi$ but not $\Pi^1_\xi$-indescribable, then for every set $A\subseteq\kappa$ which is $\xi$-stationary in $\kappa$, there exists $E\subseteq A$ which is also $\xi$-stationary in $\kappa$ and a $\square_\kappa^{<\xi}$-sequence $\vec{C}=\langle (C_\alpha,\eta_\alpha)\mid \alpha\in \LIM_\kappa\rangle$ that avoids $E$. Consequently, if $\kappa$ is $(\xi+1)$-stationary, then $\kappa$ is $\Pi^1_\xi$-indescribable.
\end{restatable}

Theorem \ref{theorem_diagonal_squares} has the following consequences. Item (1) below follows from Theorem \ref{theorem_diagonal_squares} together with Proposition \ref{indesc_implies_hyperstat_diagonal} (proved in \cite[Proposition 6.18]{MR4693983}), by induction on $\xi$. Item (2) shows that the hypothesis in Theorem \ref{theorem_diagonal_squares} that $\kappa$ is $\Pi^1_\zeta$-indescribable for all $\zeta<\xi$ can be dropped. Indeed, for $\xi=1$, (2) is Theorem \ref{theorem_jensen}. If $\xi\geq 2$ and $\kappa$ is not $\Pi^1_\zeta$-indescribable for some $\zeta$ with $1\leq \zeta<\xi$, then $\kappa$ is not $(\zeta+1)$-stationary by (1), so no subset of $\kappa$ is $\xi$-stationary in $\kappa$, and (2) holds vacuously. 

\begin{corollary}\label{corollary_characterization}
Assume $V=L$. Suppose $\kappa$ is a regular uncountable cardinal and $0<\xi<\kappa^+$.
\begin{enumerate}
\item $\kappa$ is $\Pi^1_\xi$-indescribable if and only if $\kappa$ is $(\xi+1)$-stationary.
\item If $\kappa$ is not $\Pi^1_\xi$-indescribable, then for every set $A\subseteq\kappa$ which is $\xi$-stationary in $\kappa$, there exists $E\subseteq A$ which is also $\xi$-stationary in $\kappa$ and a $\square^{<\xi}_\kappa$-sequence $\vec{C}=\<(C_\alpha,\eta_\alpha)\st\alpha\in\LIM_\kappa\>$ that avoids $E$.
\end{enumerate}
\end{corollary}

Corollary \ref{corollary_characterization}(1) extends the characterization of indescribability in $L$ from \cite{MR3894041, BMS:15, BrWe} to all $\xi<\kappa^+$, as anticipated in \cite{MR4693983}.

Let us note that Theorem \ref{theorem_diagonal_squares} and Corollary \ref{corollary_characterization} are not trivial because it is consistent, relative to large cardinals, that there is a cardinal $\kappa$ in $L$ and an ordinal $\xi$ with $\kappa\leq\xi<\kappa^+$ such that $\kappa$ is $\Pi^1_\xi$-indescribable. Indeed, if $\kappa$ is a subtle cardinal, then $\kappa$ is subtle in $L$ and by \cite[Corollary 3.5]{MR4594301}, in $L$ there are many cardinals $\alpha<\kappa$ such that $\alpha$ is $\Pi^1_\eta$-indescribable for all $\eta<\alpha^+$.

%Let us note that the sets $C_\alpha$ that make up the $\square^{<\xi}_\kappa$-sequence in Theorem \ref{theorem_diagonal_squares}, where $\eta_\alpha<f^\kappa_\xi(\alpha)<\alpha^+$, can now be defined using certain \emph{diagonal traces} of the form \[\trace^{\eta_\alpha}(L_{\nu_\alpha},p_\alpha,\alpha) \] where $\nu_\alpha>\alpha$ is a limit ordinal, $p_\alpha\in L_{\nu_\alpha}^{<\omega}$ is a parameter and $\beta\in \trace^{\eta_\alpha}(L_{\nu_\alpha},p_\alpha,\alpha)$ implies that the transitive collapse $\pi:L_{\nu_\alpha}\{p_\alpha\cup\beta\cup\{\alpha\}\}\to L_{\bar\nu_\beta}$ satisfies $\pi(\alpha)=\beta$ and $L_{\bar\nu_\beta}$ is $\Pi^1_{f^\alpha_{\eta_\alpha}(\beta)}\cap L_{\bar\nu_\beta}$-correct at $\beta$. Furthermore, to tackle the proof of Theorem \ref{theorem_diagonal_squares}, we define the diagonal trace in such a way that $\beta\in \trace^{\eta_\alpha}(L_{\nu_\alpha},p_\alpha,\alpha)$ implies that $\pi(\varphi)=\varphi\res^\alpha_\beta$ for all $\Pi^1_{\eta_\alpha}$-sentences $\varphi$ in the domain of $\pi$.

\medskip

We give an outline of the remainder of the paper. In Section \ref{section_hypersquares}, we give a new proof of Theorem \ref{theorem_BW_hypersquares} using the notion of $\Pi^1_\xi$-indescribability introduced by the first author in terms of reflection of $\Pi^1_\xi$-sentences, rather than the notion used in \cite{BrWe}, which is formulated in terms of games. In Section \ref{section_hyperstat_and_indesc}, we compare the notions of $\xi$-stationarity introduced in \cite{MR3894041} and \cite{BrWe}, review relevant definitions and results involving $\Pi^1_\xi$-indescribability from \cite{MR3894041}, and review the proof from \cite{BrWe} that the existence of certain $\square_\kappa^{<\xi}$-sequences avoiding $\xi$-stationary sets implies that $\kappa$ is not $(\xi+1)$-stationary. Section \ref{section_traces_filtrations} reviews results from \cite{BrWe} involving $\Pi^1_\xi$-traces, which allow for the construction of hypersquares. Finally, in Section \ref{section_existence_hypersquares}, we give a new proof of Brickhill and Welch's Theorem \ref{theorem_BW_hypersquares}.

In Section \ref{section_diagonal_hypersquares}, we develop the machinery required to prove Theorem \ref{theorem_diagonal_squares}; that is, we generalize the results of Section \ref{section_hypersquares} from the case $\xi<\kappa$ to various diagonal versions that handle the case $\kappa\leq\xi<\kappa^+$. Section \ref{section_canonical_functions} reviews basic properties of canonical functions, while in Section \ref{section_diagonal_hyperstationarity} we prove basic properties of diagonal hyperstationary sets. Section \ref{section_diagonal_indescribability} reviews the definition and basic properties of diagonal indescribability. In Section \ref{section_diagonal_traces_filtrations}, we introduce diagonal traces, which allow us to define the $C_\alpha$'s appearing in Theorem \ref{theorem_diagonal_squares}. Section \ref{section_coherence_diagonal_traces} establishes a coherence property of diagonal traces that yields the coherence of the $C_\alpha$'s needed for the proof of Theorem \ref{theorem_diagonal_squares}, which is given in Section \ref{section_existence_diagonal_hypersquares}.

\section{Hypersquares in $L$}\label{section_hypersquares}

\subsection{Hyperstationarity and indescribability}\label{section_hyperstat_and_indesc}

Various notions of transfinitely iterated stationary reflection and their relation to certain transfinite indescribability hypotheses were first studied in \cite{MR3894041, BMS:15}, and independently in \cite{BrWe, Br:Thesis}. In order for the iterated forms of stationarity to lead to a proper ideal, notions of simultaneous reflection play a role, and the main difference in the presentations of \cite{MR3894041} and \cite{BrWe} is how simultaneous reflection is handled. In this section we review these definitions and basic results, and show that two notions of iterated simultaneous stationary reflection  \cite{MR3894041} and \cite{BrWe} are equivalent.

Let us begin with a definition.

\begin{definition}[\cite{MR3894041}]
\label{definition_xi_stationary}
A set  $A$ of ordinals is \emph{0-stationary in an ordinal $\alpha$} if  and only if $A$ is unbounded in $\alpha$. 
For an ordinal $\xi>0$,  $A$ is \emph{$\xi$-stationary in $\alpha$} if and only if for  every $\zeta<\xi$, every set $S$ of ordinals that is $\zeta$-stationary  in $\alpha$ \emph{$\zeta$-reflects} to some $\beta \in A\cap \alpha$, i.e., $S$ is $\zeta$-stationary in $\beta$. We say that $\alpha$ is \emph{$\xi$-reflecting} if it is $\xi$-stationary in $\alpha$. 
\end{definition}

Note that $A$ is 1-stationary in $\alpha$ if and only if $A\cap \alpha$ is stationary in $\alpha$. Clearly, if $A$ is $\xi$-stationary in $\alpha$, then $A$ is also $\zeta$-stationary in $\alpha$, for all $\zeta<\xi$. And if $\xi$ is a limit ordinal, then $A$ is $\xi$-stationary in $\alpha$ if and only if $A$ is $\zeta$-stationary in $\alpha$, for all $\zeta <\xi$.
Notice also that every limit ordinal $\alpha$ is $0$-reflecting, and $\alpha$ is $1$-reflecting if and only if it has uncountable cofinality. Moreover, $\alpha$ is $2$-reflecting if and only if it reflects all its stationary subsets.

\begin{proposition}
\label{propcof}
No limit ordinal $\alpha$ is  $({\rm cf}(\alpha) +1)$-reflecting. 
\end{proposition}

\begin{proof}
Suppose, to the contrary, that $\alpha$ is the least such ordinal. Let $C\subseteq \alpha$ be club and of order-type ${\rm cf}(\alpha)$. Then there is $\beta \in C$ such that $\alpha \cap \beta =\beta$ is ${\rm cf}(\alpha)$-stationary in $\beta$. In particular, $\beta$ is $(\beta +1)$-reflecting, contradicting the minimality of $\alpha$. 
\end{proof}

\begin{definition}\cite{MR3894041}
\label{definition_xi_s_stationary}
A set $A$ of ordinals is \emph{0-simultaneously-stationary in $\alpha$} ($\, 0$-s-stationary in $\alpha$, for short), if  and only if $A$ is unbounded in $\alpha$. 
For $\xi>0$,  $A$ is \emph{$\xi$-simultaneously-stationary in $\alpha$} ($\,\xi$-s-stationary in $\alpha$, for short) if and only if for  every $\zeta<\xi$, every pair  $S$ and $T$ of sets  that are $\zeta$-s-stationary  in $\alpha$ \emph{simultaneously $\zeta$-s-reflect}  to some $\beta \in A$, i.e., $S$ and $T$ are both $\zeta$-s-stationary in $\beta$. We say that $\alpha$ is \emph{$\xi$-s-reflecting} if it is $\xi$-s-stationary in $\alpha$. 

\end{definition}

Clearly, if $A$ is $\xi$-s-stationary in $\alpha$, then $A$ is also $\zeta$-s-stationary in $\alpha$, for all $\zeta<\xi$. And if $\xi$ is a limit ordinal, then $A$ is $\xi$-s-stationary in $\alpha$ if and only if $A$ is $\zeta$-s-stationary in $\alpha$, for all $\zeta <\xi$. 
For $\xi \leq 1$, $A$ is $\xi$-s-stationary in $\alpha$ if and only if $A$ is $\xi$-stationary in $\alpha$. However, the existence of a $2$-s-reflecting cardinal  has higher consistency strength than the existence of a $2$-reflecting cardinal, by results of  Magidor \cite{Mag:RSS} and Mekler-Shelah \cite{MS:SR}.

\medskip

Let us introduce some notation.

\begin{definition}
\label{firstdef_d}
Suppose $\xi<\alpha$ are ordinals and $A$ is a set of ordinals. Let
\begin{enumerate}
\item $\dd_\xi(A)= \{ \alpha : A$ is $\xi$-s-stationary in $\alpha\}$
\item $\NS^\xi_\alpha =\{ X\subseteq \alpha: X$ is not $\xi$-s-stationary in $\alpha\}$ and
\item $\FF^\xi_\alpha :=\{ \kappa - X:X\in \NS^\xi_\alpha\}$.
\end{enumerate}
\end{definition}

Observe that if $\alpha$ has uncountable cofinality, then $\NS^1_\alpha$ is the ideal  of non-stationary subsets of $\alpha$ and $\FF^1_\alpha$ is the club filter over $\alpha$. Also note that  $\zeta\leq \xi$ implies  $\NS^\zeta_\alpha \subseteq \NS^\xi_\alpha$, hence also  $\FF^\zeta_\alpha \subseteq \FF^\xi_\alpha$. Further, note that   $A\subseteq \alpha$ belongs to  $\FF^\xi_\alpha$ if and only if  for some $\zeta<\xi$ and  some $\zeta$-s-stationary sets $S, T \subseteq \alpha$, the set $\dd_\zeta (S)\cap \dd_\zeta (T) \cap \alpha$ is contained in $A$. In particular, if $S\subseteq \alpha$ is $\zeta$-s-stationary in $\alpha$, with $\zeta <\xi$, then $\dd_\zeta (S)\cap \alpha \in \FF^\xi_\alpha$.

\begin{theorem}[\cite{MR3894041}]
\label{propideal}
For every $\xi$,  an ordinal $\alpha$ is $\xi$-s-reflecting if and only if $\NS^{\xi}_\alpha$ is a proper ideal, hence  if and only if $\FF^{\xi}_\alpha$ is a proper filter. 
\end{theorem}

Let us observe that, for $\xi <\kappa$, the existence of a  $\square^{<\xi}_\kappa$-sequence on $d_\xi(\kappa)\cap \kappa$ that avoids a $\xi$-s-stationary set $E\subseteq \kappa$  implies that $E$ does not $\xi$-s-reflect, i.e., $E\cap \alpha$ is not $\xi$-s-stationary in $\alpha$, for all $\alpha <\kappa$.

\begin{proposition}\cite{BrWe}
\label{non-stat}
For every $\xi <\kappa$, if there is a $\square^{<\xi}_\kappa$-sequence on $d_\xi(\kappa)\cap \kappa$ avoiding a $\xi$-s-stationary subset $E$ of $\kappa$ then $d_\xi(E)\cap \kappa =\emptyset$, that is, for every $\alpha<\kappa$ the set $E\cap\alpha$ is not $\xi$-s-stationary in $\alpha$.
\end{proposition}

\begin{proof}
Suppose $S=\<(C_\alpha,\eta_\alpha)\st\alpha\in d_\xi(\kappa)\cap \kappa \>$ is a $\square^{<\xi}_\kappa$-sequence  avoiding $E$. Assume, aiming for a contradiction, that there is an $\alpha<\kappa$ such that $E\cap\alpha$ is $\xi$-s-stationary in $\alpha$. Then $\alpha\in d_\xi(\kappa)$.  Since $S$ avoids $E$ we have $E\cap\alpha\cap d_{\eta_\alpha}(C_\alpha)=\emptyset$. But since $\eta_\alpha<\xi$ we see that $\alpha$ is $(\eta_\alpha+1)$-s-reflecting, which implies that $d_{\eta_\alpha}(C_\alpha)$ is $\eta_\alpha$-club in $\alpha$, and therefore must intersect $E\cap \alpha$.
\end{proof}

\medskip

Recall that the weak compactness, or equivalently the $\Pi^1_1$-indescribability of $\kappa$ implies that $\kappa$ is $2$-s-reflecting (i.e. for every pair $S,T$ of stationary sets in $\kappa$, there is an $\alpha<\kappa$ such that $S\cap \alpha$ and $T\cap\alpha$ are both stationary in $\alpha$). This is because the stationarity of a set $S\subseteq\kappa$ is expressible by a $\Pi^1_1$-sentence over the structure $\<\kappa,\in,S\>$. Similarly, the $n$-s-stationarity of $S$ in $\kappa$ is expressible by a $\Pi^1_n$-sentence over $\<\kappa,\in,S\>$, and hence the $\Pi^1_n$-indescribability of $\kappa$ implies that $\kappa$ is $(n+1)$-s-reflecting. More generally, this can be extended to $\xi$-stationarity using transfinite formulas.

\begin{definition}\label{definition_pi1xi_over}
We define the notions of \emph{$\Pi^1_\xi$- and $\Sigma^1_\xi$-formulas}  by transfinite recursion on $\xi$ as follows. 
\begin{enumerate}
\item A formula $\varphi$ is $\Pi^1_0$, or equivalently $\Sigma^1_0$  if it is a first order formula in the language of set theory, however we allow for free  first and  second order variables. %, with any (finite) number of first-order quantifiers, no second-order quantifiers, and (finitely many) parameters from $V_\kappa\cup \mathcal P(V_\kappa)$.
\item A formula $\varphi$ is $\Pi^1_{\xi+1}$ if it is of the form $\forall X_{k_1}\cdots\forall X_{k_m}\psi$ where $\psi$ is $\Sigma^1_\xi$  and $m\in\omega$. Similarly, $\varphi$ is $\Sigma^1_{\xi+1}$  if it is of the form $\exists X_{k_1}\cdots\exists X_{k_m}\psi$ where $\psi$ is $\Pi^1_\xi$   and $m\in\omega$.\footnote{We follow the convention that uppercase letters represent second order variables, while lower case letters represent first order variables. Thus, in the above, all quantifiers displayed are understood to be second order quantifiers.}
%Note that in both of the preceeding cases, $\psi(X_1,\ldots,X_m)$ may have additional undisplayed first and second-order free variables and parameters.
\item When $\xi$ is a limit ordinal, a formula $\varphi$, with finitely many second-order free variables   is $\Pi^1_\xi$   if it is of the form
$\bigwedge_{\zeta<\xi}\varphi_\zeta$
where $\varphi_\zeta$ is $\Pi^1_\zeta$  for all $\zeta<\xi$. Similarly, $\varphi$ is $\Sigma^1_\xi$   if it is of the form 
$\bigvee_{\zeta<\xi}\varphi_\zeta$
where $\varphi_\zeta$ is $\Sigma^1_\zeta$   for all $\zeta<\xi$.
\end{enumerate}
We define \emph{$\Pi^1_\xi$-sentences over a set $M$} to be $\Pi^1_\xi$-formulas  with no free variables, but with elements and subsets of $M$ as first and second order parameters, respectively. Similarly for $\Sigma^1_\xi$-sentences.
\end{definition}

\begin{definition}[\cite{MR3894041}]\label{definition_indescribability}
Suppose $\kappa$ is a cardinal and $\xi<\kappa$ is an ordinal. A set $S\subseteq\kappa$ is called \emph{$\Pi^1_\xi$-indescribable in $\kappa$} if for all $\Pi^1_\xi$-sentences $\varphi(A_1,\ldots,A_m)$  over $V_\kappa$, with all second-order parameters displayed, we have $V_\kappa\models\varphi$ implies there is an $\alpha\in S$ with $V_\alpha\models \varphi(A_1\cap\alpha,\ldots,A_m\cap\alpha)$.\footnote{It should be understood that parameters are interpreted in the usual way.}
\end{definition}

As shown by the first author, a fairly straight-forward expressibility result, stating that the $\zeta$-stationarity in $\kappa$ of a set $S\subseteq\kappa$ is expressible by a $\Pi^1_\zeta$-sentence in the structure $(V_\kappa,\in,S)$, yields the following.

\begin{proposition}
\label{indesc_implies_hyperstat}
    Suppose $\kappa$ is a cardinal and $\xi<\kappa$. If $S$ is $\Pi^1_\xi$-indescribable in $\kappa$ then it is $(\xi+1)$-s-stationary.
\end{proposition}

The following generalization of Corollary \ref{corollary_wc_equiv_to_stat_refl} follows from \cite[Proposition 4.3 and Theorem 5.1]{MR3894041}:
\begin{theorem}
\label{theorem_reflection_and_indescribability}
Assume $V=L$. Let $\kappa$ be a regular cardinal and let $0<\xi<\kappa$. Then $\kappa$ is $\Pi^1_\xi$-indescribable if and only if it is $(\xi+1)$-s-reflecting, if and only if it is $(\xi +1)$-reflecting. More generally, 
the  following are equivalent for any $S\subseteq \kappa$: 
\begin{enumerate}
    \item $S$ is $\Pi^1_\xi$-indescribable in $\kappa$.
    \item $S$ is $(\xi+1)$-s-stationary in $\kappa$.
    \item $S$ is $(\xi+1)$-stationary in $\kappa$.
\end{enumerate}
Therefore, for every $\xi <\kappa$, $S$ is $\xi$-stationary in $\kappa$ if and only if $S$ is $\xi$-s-stationary in $\kappa$.
\end{theorem}

We define next the notion of $\xi$-club, which we will show is equivalent to the one first given in \cite{Br:Thesis} (see Definition \ref{def_Brickhill} below).

\begin{definition}
\label{def_xi_club}
A set $C\subseteq \kappa$ to be  \emph{$\xi$-club} in  $\kappa$ if and only if $C$ is $\xi$-s-stationary in $\kappa$ and $d_\xi(C)\cap \kappa \subseteq C$. 
\end{definition}

Note that $C\subseteq \kappa$ is club if and only if it is $0$-club. Also note that if $C$ is a $\xi$-s-stationary subset of $\kappa$ that does not $\xi$-s-reflect, i.e., $d_\xi(C)=\emptyset$, then $C$ is a $\xi$-club.

\begin{proposition}
Assume $\kappa$ is $\xi$-s-reflecting. Then  $C\in \FF^{\xi}_\kappa$ if and only if $C$ contains  a $\zeta$-club in  $\kappa$, for some $\zeta <\xi$.  
\end{proposition}

\begin{proof}
 If  $C\in \FF^{\xi }_\kappa$, then there exist $\zeta <\xi$ and $\zeta$-s-stationary subsets $S$ and $T$ of $\kappa$ such that $d_\zeta (S)\cap d_\zeta (T)\subseteq C$.  Let $D:= d_\zeta (S)\cap d_\zeta (T)$. Then $D$ is $\zeta$-s-stationary in $\kappa$ and $d_\zeta (D)\cap \kappa \subseteq D$. Thus, $D$ is a $\zeta$-club contained in $C$.

 Conversely, suppose $D\subseteq C$, where $D$ is $\zeta$-club in $\kappa$, some $\zeta <\xi$. Then $D$ is $\zeta$-s-stationary in $\kappa$ and $d_\zeta(D)\cap \kappa \subseteq D \subseteq C$, hence $C\in \FF^{\xi }_\kappa$. 
\end{proof}

In view of the proposition above, we may refer to $\FF^{\xi}_\kappa$ as the \emph{$<\xi$-club filter}. The following lemma, which we state for further reference,  easily follows:

\begin{lemma}\label{lemma2.12}
Assume $\kappa$ is $\xi$-s-reflecting. A set $S\subseteq \kappa$ is $\xi$-stationary iff $S\cap C$ is $\xi$-stationary, for every $\zeta$-club $C\subseteq \kappa$ with $\zeta <\xi$.
\end{lemma}

\medskip

We will next establish the equivalence of the notion of $\xi$-s-stationary set and $\xi$-club defined above to the  corresponding notions defined in \cite{BrWe, Br:Thesis}.

In her doctoral thesis,  Brickhill \cite{Br:Thesis} defines simultaneously the notions of $\xi$-stationary  and $\xi$-club sets of ordinals, as well as  the notion of $\xi$-reflecting ordinal. As shown below (Proposition \ref{proposition_equivstat})  Brickhill's notion  of $\xi$-stationarity  is equivalent to our notion of $\xi$-s-stationarity. For clarity, we shall use the notation B-$\xi$-stationary  (where $B$ is for Brickhill) to distinguish her notion from ours.

\begin{definition}[\cite{Br:Thesis}]
\label{def_Brickhill}
If $\kappa$ is an ordinal and $S,C$ are sets of ordinals, then 
$S$ is \emph{B-$0$-stationary in $\kappa$} if and only if $S$ is unbounded in $\kappa$.

$C$ is \emph{B-$\xi$-stationary-closed} if and only if for any $\alpha$ such that $C$ is 
B-$\xi$-stationary in $\alpha$, we have $\alpha \in C$. 

$C$ is \emph{B-$\xi$-club in $\kappa$}  if and only if $C$ is 
B-$\xi$-stationary-closed below $\kappa$  and 
B-$\xi$-stationary in $\kappa$. 

$\kappa$ is 
\emph{B-$\xi$-reflecting} if and only if for any $A, B\subseteq \kappa$ with $A$ and $B$ 
B-$\xi$-stationary in $\kappa$ there is some $\alpha < \kappa$ such that $A$ and $B$ are 
B-$\xi$-stationary in $\alpha$.

$S$ is \emph{B-$\xi$-stationary in $\kappa$} if and only if for all $\zeta < \xi$ 
 we have that $\kappa$ is B-$\zeta$-reflecting and for every
$C$ which is B-$\zeta$-club in $\kappa$, $S \cap C \ne \emptyset$.
\end{definition}

\begin{proposition}
\label{proposition_equivstat}
A set $S$ is $B$-$\xi$-stationary in $\kappa$ if and only if it is $\xi$-s-stationary in $\kappa$.
\end{proposition}

\begin{proof}
We proceed by induction on $\xi$. The equivalence is clear for $\xi=0$ or $\xi$  a limit ordinal.
For the successor case, if $S$ is B-$(\xi +1)$-stationary in $\kappa$, then $\kappa$ is B-$\xi$-reflecting, hence (using the inductive hypothesis) also $(\xi +1)$-s-reflecting.
For the converse implication, suppose $S$ is $(\xi +1)$-s-stationary in $\kappa$. Then $\kappa$ is $(\xi +1)$-s-reflecting, hence B-$\xi$-reflecting. Now let $C$ be a B-$\xi$-club. As $C$ is B-$\xi$-stationary in $\kappa$, it is $\xi$-s-stationary in $\kappa$, by the inductive hypothesis. Hence, $S\cap \dd_\xi(C)\ne \emptyset$. But $\dd_\xi (C)\subseteq C$.
\end{proof}

\subsection{Traces and filtrations}
\label{section_traces_filtrations}

In this section we define the $\Pi^1_\xi$-traces that will be used to construct the $C_\alpha$'s in the hypersquare of Theorem \ref{theorem_BW_hypersquares}. The only difference between the definitions in this section and those of \cite{BrWe, Br:Thesis} is that we use the notion of $\Pi^1_\xi$-formula introduced in \cite{MR3894041} (see Definition \ref{definition_pi1xi_over}), rather than the game-theoretic notion used in \cite{BrWe, Br:Thesis}. We also state some of the basic properties of $\Pi^1_\xi$-traces (see Lemma \ref{lemma_basic_properties_of_traces} through Lemma \ref{lemma_generates_all_of_L_nu}). Since proofs of these results are similar to those of \cite{BrWe, Br:Thesis}, and we give detailed proofs of corresponding results in the more difficult diagonal case in Section \ref{section_diagonal_traces_filtrations}, we omit proofs in the current section.

\begin{definition}
For a transitive set $N$ together with a well-ordering of $N$, and for $A\subseteq N$, let $N\{A\}$ be the Skolem hull of $A$ in $N$ using the Skolem functions defined from the  well-ordering of $N$.
\end{definition}

In what follows, whenever we take Skolem hulls of the form  $L_\nu\{A\}$, for some $A\subseteq L_\nu$, we always do it using the canonical well-ordering of $L$. Let us recall a well-known fact (see \cite[Lemma 5.3]{MR750828}) regarding Skolem hulls and levels of the constructible hierarchy.

\begin{lemma}\label{lemma_skolem_hull}
Let $\nu$ be a limit ordinal, $A\subseteq L_\nu$ and let $L_\nu\{A\}$ be the Skolem hull of $A$ in $L_\nu$. Then $a\in L_\nu\{A\}$ if and only if $a$ is definable in $L_\nu$ using parameters from $A$, meaning that there is a first-order formula $\varphi(x,x_1,\ldots,x_n)$ and there are parameters $a_1,\ldots,a_n\in A$ such that $a$ is the unique element of $L_\nu$ such that $$L_\nu\models\varphi(a,a_1,\ldots,a_n).$$
\end{lemma}

\begin{definition}
\label{defcorrect}
Suppose   $\xi<\alpha$ be ordinals and let $\Gamma$ be a collection of $\Pi^1_\xi$-formulas.
\begin{enumerate}
    \item  We say that a structure $\<M,\in\>$ is \emph{$\Gamma$-correct at $\alpha$} if $\alpha\in M$ and for all $\varphi (X_1,\ldots ,X_m)\in \Gamma$ with all free second-order variables displayed, and all $A_1,\ldots ,A_m\in \mathcal{P}(\alpha)\cap M$, we have $$\<M,\in\>\models\varphi (A_1,\ldots ,A_m)\quad \mbox{ if and only if }\quad \<V,\in\>\models \varphi (A_1,\ldots ,A_m).$$
    \item Let $M$ be a transitive set, let $p\in M^{<\omega}$, and suppose $\alpha\in M$ and $\alpha\subseteq M$. 
    \begin{enumerate}
        \item The \emph{trace of $M,p$ on $\alpha$} is the set $\trace(M,p,\alpha)$ consisting of all $\beta<\alpha$ such that if $\pi:M\{p\cup\beta\cup\{\alpha\}\}\to N$ is the transitive collapse then $\pi(\alpha)=\beta$ (i.e. $M\{p\cup\alpha\cup\{\alpha\}\}\cap\alpha=\beta$ ).
%\[\trace(M,p,\alpha)=\{\beta<\alpha\st M\{p\cup\beta\cup\{\alpha\}\}\cap\alpha=\beta\}\]
        \item The \emph{filtration of $M,p$ on $\alpha$} is the sequence 
        \[\<M\{p\cup\beta\cup\{\alpha\}\}\st\beta\in\trace(M,p,\alpha)\>.\]
        \item The \emph{$\Gamma$-trace of $M,p$ on $\alpha$} is the set $\trace^\xi(M,p,\alpha)$  consisting of all $\beta\in\trace(M,p,\alpha)$ such that if $\pi:M\{p\cup\beta\cup\{\alpha\}\}\to N$ is the transitive collapse, then $N$ is $\Gamma$-correct at $\beta=\pi(\alpha)$.
        \end{enumerate}
\end{enumerate}
\end{definition}

The following three lemmas appear as Lemma 3.8, 3.9 and 3.10, respectively, in \cite{BrWe}.

\begin{lemma}\label{lemma_basic_properties_of_traces}
\textup{($V=L$)} Suppose $\alpha$ is a limit ordinal, $\xi<\alpha$, $\mu<\nu$ are limit ordinals greater than $\alpha$, $p\in L_\nu^{<\omega}$, $q\in L_\mu^{<\omega}$, and $L_\nu=L_\nu\{p \cup(\xi+1)\}$.
\begin{enumerate}
    \item There is an ordinal $\beta_0<\alpha$ such that $L_\mu\{q\cup\beta\cup\{\alpha\}\}\subseteq L_\nu\{p\cup\beta\cup\{\alpha\}\}$, for all $\beta\in\alpha\setminus\beta_0$, and $\trace(L_\nu,p,\alpha)\setminus\beta_0\subseteq\trace(L_\mu,q,\alpha)$.
    \item If, in addition, $L_\nu$ and $L_\mu$ are $\Pi^1_\xi$-correct at $\alpha$, then $\trace^\xi(L_\nu,p,\alpha)\subseteq\trace^\xi(L_\mu,q,\alpha)$.
\end{enumerate}
\end{lemma}

\begin{lemma}\label{lemma_coherence_of_pi1xi_traces}
$(V=L)$ Suppose $\alpha<\mu$ are limit ordinals, $\xi<\alpha$, and $p\in L_\mu^{<\omega}$. If $\beta\in\trace (L_\mu,p,\alpha)$ and $\pi:L_\mu\{p\cup\beta\cup\{\alpha\}\}\to L_{\bar\mu}$ is the transitive collapse, then
\[\trace(L_{\bar\mu},\pi(p),\beta)=\trace(L_\mu,p,\alpha)\cap\beta,\]
and furthermore,
\[\trace^\xi(L_{\bar\mu},\pi(p),\beta)=\trace^\xi(L_\mu,p,\alpha)\cap\beta.\]
\end{lemma}

\begin{lemma}\label{lemma_generates_all_of_L_nu}
$(V=L)$ Suppose $\alpha$ is a limit ordinal, $\xi<\alpha$, $p$ is a finite collection of subsets of $\alpha$ and $\nu$ is the least limit ordinal greater than $\alpha$ such that $p\in L_\nu$ and $L_\nu$ is $\Pi^1_\xi$-correct at $\alpha$. Then the following hold.
\begin{enumerate}
\item $L_\nu=L_\nu\{p\cup(\xi+1)\}$
\item If $\trace^\xi(L_\nu,p,\alpha)$ is unbounded in $\alpha$ then 
\[L_\nu=\bigcup_{\beta\in\trace^\xi(L_\nu,p,\alpha)}L_\nu\{p\cup \beta\cup\{\alpha\}\}.\]
\end{enumerate}
\end{lemma}

\subsection{The existence of hypersquares}
\label{section_existence_hypersquares}

We shall  give a new proof of the Brickhill-Welch theorem on the existence of hypersquares in $L$ (Theorem \ref{theorem_BW_hypersquares}) using the notions of $\Pi^1_\xi$-indescribability, as defined in \cite{MR3894041} (Definition \ref{definition_indescribability} above), and $\xi$-stationarity (Definition \ref{definition_xi_stationary}). Then in section \ref{section_diagonal_hypersquares} we will extend the result for the \emph{diagonal} notions of $\Pi^1_\xi$-indescribability and $\xi$-stationarity for $\xi <\kappa^+$, yielding the existence of \emph{diagonal hypersquares} in $L$ (Theorem \ref{theorem_diagonal_squares}).

\begin{remark}
In the sequel we shall be working in the constructible universe, $L$. Now, in $L$ the notions of $\xi$-s-stationary and $\xi$-stationary coincide (see Theorem \ref{theorem_reflection_and_indescribability}). Therefore,  whenever we assume $V=L$ we shall use the same notation from Definition \ref{firstdef_d} to denote the following sets:

\begin{definition}
Suppose $\xi<\alpha$ are ordinals and $A$ is a set of ordinals. Let
\begin{enumerate}
\item $\dd_\xi(A)= \{ \alpha : A$ is $\xi$-stationary in $\alpha\}$.
\item $\NS^\xi_\alpha =\{ X\subseteq \alpha: X$ is not $\xi$-stationary in $\alpha\}$ and
\item $\FF^\xi_\alpha :=\{ \kappa - X:X\in \NS^\xi_\alpha\}$.
\end{enumerate}
\end{definition}
\end{remark}

%\medskip

Let $\REG$  denote the class of regular cardinals. Also, given a cardinal $\kappa$, let $\REG_\kappa$  denote the set $\REG \cap \kappa$.

The rest of this section will be devoted to giving a proof Theorem \ref{theorem_BW_hypersquares} and Theorem \ref{theorem_traces_contain_xi_clubs} by simultaneous transfinite induction. We only provide a proof of Theorem \ref{theorem_BW_hypersquares} since the proof of Theorem \ref{theorem_traces_contain_xi_clubs} is similar to that of \cite[Lemma 3.29]{BrWe}, and we will give in section \ref{section_diagonal_hypersquares} a detailed proof of the more difficult diagonal version of both Theorem \ref{theorem_BW_hypersquares} and Theorem \ref{theorem_traces_contain_xi_clubs}. The initial case of Theorem \ref{theorem_BW_hypersquares}, namely for $\xi=1$, is a result  due to Jensen \cite{Je:FS}.

\begin{theorem}[{Brickhill and Welch, \cite[Lemma 3.29]{BrWe}}] \label{theorem_traces_contain_xi_clubs}$(V=L)$ Suppose  $0<\xi<\kappa$. If $\kappa$ is $\Pi^1_\xi$-indescribable and $\nu>\kappa$ is a limit ordinal such that $L_\nu$ is $\Pi^1_\xi$-correct at $\kappa$ and $p\in L_\nu^{<\omega}$, then $\trace^\xi(L_\nu,p,\kappa)$ is $\xi$-club in $\kappa$.
\end{theorem}

\retateBWhypersquares*

\begin{proof}[Proof of Theorem \ref{theorem_BW_hypersquares}]

We proceed by induction on $\xi$.     We shall only give a proof in the case $\xi$ is a limit ordinal, as the proof for the case where $\xi $ is a successor ordinal is essentially the same, and a bit simpler. So assume  the theorem holds for every $0<\zeta <\xi$.

Fix a $\xi$-stationary $A\subseteq \kappa$. We will first define a $\square^{<\xi}_\kappa$-sequence $$\tilde S=\<(C_\alpha ,\eta_\alpha)\st\alpha\in  \REG_\kappa \>.$$ Then we will define a $\xi$-stationary set $E_A\subseteq A$ and will show that $\tilde{S}$ avoids $E_A$. Finally, we will extend $\widetilde{S}$ to all $\alpha \in \LIM_\kappa$, while still avoiding $E_A$.

Since $\kappa$ is not $\Pi^1_\xi$-indescribable, there is some $B\subseteq \kappa$ and some $\Pi^1_\xi$ sentence $\varphi(B) =\bigwedge_{\zeta<\xi}\varphi_\zeta (B)$, with $B$ as the only  parameter,  such that $\langle \kappa,\in \rangle \models\varphi(B)$  and for all $\alpha<\kappa$ it holds that $\langle \alpha,\in \rangle\models\lnot\varphi(B\cap \alpha)$.

For each $\alpha \in\REG_\kappa$, let  $\bar\zeta_\alpha$ be the least ordinal such that $\langle \alpha ,\in \rangle\models \neg \bar\varphi_{\bar\zeta_\alpha}  (B\cap \alpha)$, where $\bar\varphi_{\bar\zeta_\alpha}$ is the $\bar\zeta_\alpha$-th conjunct in some sub-formula $\bar\varphi$ of $\varphi$. Thus, $\bar\varphi_{\bar\zeta_\alpha}$ is a $\Pi^1_{\bar\zeta_\alpha}$ formula, with $\bar\zeta_\alpha$ being a successor ordinal, or else $\bar{\zeta}_\alpha=0$. If $\bar{\zeta}_\alpha$ is a successor ordinal, let $\zeta_\alpha$ be such that $\bar\zeta_\alpha =\zeta_\alpha +1$. Then we may assume $\bar\varphi_{\bar\zeta_\alpha}$ is of the form $\forall X\psi_{\zeta_\alpha}$, with $\psi_{\zeta_\alpha}$ being a $\Sigma^1_{\zeta_\alpha}$ formula. 
Since we have \[\langle \alpha,\in\rangle\models \exists X\lnot\psi_{\zeta_\alpha}(X,B\cap\alpha),\] 
we let $Y_\alpha\subseteq\alpha$ be the $<_L$-least subset of $\alpha$ satisfying \[\langle \alpha,\in\rangle \models \lnot\psi_{\zeta_\alpha}(Y_\alpha,B\cap\alpha).\] 
If $\bar{\zeta}_\alpha=0$, then let $\zeta_\alpha =0$ and $Y_\alpha =\emptyset$.

Let $\bar\eta_\alpha$ be maximal such that $A\cap\alpha$ is $\bar\eta_\alpha$-stationary in $\alpha$ (and $0$ if $A\cap\alpha$ is bounded in $\alpha$), and let $D_\alpha$ be the $<_L$-least $\bar\eta_\alpha$-stationary subset of $\alpha$ such that $d_{\bar{\eta}_\alpha}(D_\alpha)\cap A\cap \alpha=\emptyset$. 

\medskip
We define $\eta_\alpha<\xi$ and $X_\alpha \subseteq \alpha$ in cases as follows:

\begin{itemize} 
\item \textbf{Case (i)}: Suppose $A\cap \alpha$ is $\zeta_\alpha$-stationary in $\alpha$ (so $\zeta_\alpha\leq \bar\eta_\alpha$), and if $\zeta_\alpha = \bar{\eta}_\alpha$, then $Y_\alpha <_L D_\alpha$. In this case we let $\eta_\alpha= \max(\zeta_\alpha,1)$ and $X_\alpha=Y_\alpha$. 
\item \textbf{Case (ii)}: Suppose $\alpha$ is not in Case (i). Then either $A\cap \alpha$ is $\zeta_\alpha$-stationary in $\alpha$, $\zeta_\alpha =\bar{\eta}_\alpha$, and $Y_\alpha \not <_L D_\alpha$, or $A\cap \alpha$ is not $\zeta_\alpha$-stationary in $\alpha$ (so $\zeta_\alpha > \bar\eta_\alpha$ or $A$ is bounded in $\alpha$ and $\zeta_\alpha=\bar\eta_\alpha=0$). In this case  we let $\eta_\alpha = \max(\bar\eta_\alpha, 1)$ and $X_\alpha =D_\alpha$. 
\end{itemize}

Notice that in both cases  $A\cap\alpha$ is $\eta_\alpha$-stationary in $\alpha$, unless $A$ is bounded in $\alpha$ and $\eta_\alpha=0$.

For every $\alpha\in \REG_\kappa$, let $\nu_\alpha$ be the least   ordinal greater than $\alpha$ such that $L_{\nu_\alpha}$ is $\Pi^1_{\eta_\alpha}$-correct at $\alpha$ and contains $p_\alpha:=\{X_\alpha, A\cap \alpha, B\cap\alpha\}$.

Let $C_{\aleph_0}=\aleph_0$. For $\alpha>\aleph_0$ regular we define $C_\alpha$ as follows:   
\begin{itemize}
    \item Suppose that $\trace^{\eta_\alpha}(L_{\nu_\alpha},p_\alpha,\alpha)\cap A$ is  $\eta_\alpha$-stationary in $\alpha$. 
    \begin{itemize}
        \item
    If $\trace^{\eta_\alpha}(L_{\nu_\alpha},p_\alpha,\alpha)$ is  $\eta_\alpha$-club  in $\alpha$ and $d_{\eta_\alpha}(\trace^{\eta_\alpha}(L_{\nu_\alpha},p_\alpha,\alpha)\cap A)$ is $\eta_\alpha$-stationary in $\alpha$, then let $$C_\alpha = d_{\eta_\alpha}(\trace^{\eta_\alpha}(L_{\nu_\alpha},p_\alpha,\alpha)\cap A).$$   
    \item Otherwise, by the induction hypothesis on Theorem \ref{theorem_traces_contain_xi_clubs} and Lemma \ref{lemma2.12}, $\alpha$ is not $(\eta_\alpha +1)$-stationary. Since $\alpha$ is $\eta_\alpha$-stationary, let $S$ be the $<_L$-least  $\eta_\alpha$-stationary subset of $\alpha$ such that $d_{\eta_\alpha}(S)\cap \alpha=\emptyset$, and put $C_\alpha =S$. 
    \end{itemize}
       
        \item Suppose $\trace^{\eta_\alpha}(L_{\nu_\alpha},p_\alpha,\alpha)\cap A$ is not  $\eta_\alpha$-stationary  in $\alpha$. 
Let $$t_\alpha=p_\alpha\cup \{\trace^{\eta_\alpha}(L_{\nu_\alpha},p_\alpha,\alpha)\}$$ and let $\rho_\alpha$ be the least limit ordinal greater than or equal to $\nu_\alpha$ such that $t_\alpha\in L_{\rho_\alpha}$ and $L_{\rho_\alpha}$ is $\Pi^1_{\eta_\alpha}$-correct at $\alpha$. Let $K_\alpha\in L_{\rho_\alpha}$ be the $<_L$-least $\eta$-club subset of $\alpha$, where $\eta<\eta_\alpha$, such that $\trace^{\eta_\alpha}(L_{\nu_\alpha},p_\alpha,\alpha)\cap A \cap K_\alpha =\emptyset$. 
\begin{itemize}
    \item If  $\trace^{\eta_\alpha}(L_{\nu_\alpha},p_\alpha,\alpha)$ and  $\trace^{\eta_\alpha}(L_{\rho_\alpha}, t_\alpha,\alpha)\cap K_\alpha$ are $\eta_\alpha$-club
in $\alpha$, and $d_{\eta_\alpha}(\trace^{\eta_\alpha}(L_{\rho_\alpha}, t_\alpha,\alpha)\cap K_\alpha)$ is $\eta_\alpha$-stationary in $\alpha$, define $$C_\alpha=d_{\eta_\alpha}(\trace^{\eta_\alpha}(L_{\rho_\alpha}, t_\alpha,\alpha)\cap K_\alpha).$$
\item Otherwise,  by the induction hypothesis on Theorem \ref{theorem_traces_contain_xi_clubs} and Lemma \ref{lemma2.12}, $\alpha$ is not $(\eta_\alpha +1)$-stationary. Since $\alpha$ is $\eta_\alpha$-stationary, let $S$ be the $<_L$-least  $\eta_\alpha$-stationary subset of $\alpha$ such that $d_{\eta_\alpha}(S)\cap \alpha=\emptyset$, and put $C_\alpha =S$. 
\end{itemize}

\end{itemize}

\begin{claim}\label{claim_preliminary_square}
    $\tilde S = \<(C_\alpha,\eta_\alpha)\st\alpha\in \REG_\kappa\>$ is a $\square^{<\xi}_\kappa$-sequence.
\end{claim}

\begin{proof}

Clearly, each $C_\alpha$ is $\eta_\alpha$-club in $\alpha$. Let us check the coherence property. Let $\alpha <\kappa$ be regular. If $d_{\eta_\alpha}(C_\alpha)\cap \alpha=\emptyset$, then the coherence property is trivial. So, suppose $\beta\in d_{\eta_\alpha}(C_\alpha)\cap \alpha$. We will show that $\beta\in\trace^{\eta_\alpha}(L_{\nu_\alpha},p_\alpha,\alpha)$, $\beta$ is regular, $\eta_\beta =\eta_\alpha$, and $C_\beta =C_\alpha \cap \beta$. 

\medskip

To show that $\beta\in\trace^{\eta_\alpha}(L_{\nu_\alpha},p_\alpha,\alpha)$, suppose first that $C_\alpha=d_{\eta_\alpha}(\trace^{\eta_\alpha}(L_{\nu_\alpha},p_\alpha,\alpha)\cap A)$. Then   $\trace^{\eta_\alpha}(L_{\nu_\alpha},p_\alpha,\alpha)$ is an $\eta_\alpha$-club subset of $\alpha$ and is $\eta_\alpha$-stationary in $\beta$, and so $\beta\in\trace^{\eta_\alpha}(L_{\nu_\alpha},p_\alpha,\alpha)$. Now suppose $C_\alpha=d_{\eta_\alpha}(\trace^{\eta_\alpha}(L_{\rho_\alpha},t_\alpha,\alpha)\cap K_\alpha)$. Then $\trace^{\eta_\alpha}(L_{\rho_\alpha},t_\alpha,\alpha)\cap K_\alpha$ is an $\eta_\alpha$-club subset of $\alpha$ and is $\eta_\alpha$-stationary in $\beta$, hence  $\beta\in\trace^{\eta_\alpha}(L_{\rho_\alpha},t_\alpha,\alpha)$. Let    
\begin{align*}\pi^*:L_{\rho_\alpha}\{t_\alpha \cup\beta \cup\{\alpha\}\}\to L_{\bar\rho_\beta}\end{align*}
be the transitive collapse. Then $\pi^\ast(\alpha)=\beta$ and $L_{\bar{\rho}_\beta}$ is $\Pi^1_{\eta_\alpha}$-correct at $\beta$. By the definition of $C_\alpha$, the set $\trace^{\eta_\alpha}(L_{\nu_\alpha},p_\alpha,\alpha)\in t_\alpha$ is $\eta_\alpha$-club in $\alpha$. Since the fact that $\trace^{\eta_\alpha}(L_{\nu_\alpha},p_\alpha,\alpha)$ is $\eta_\alpha$-stationary in $\alpha$ can be expressed by a $\Pi^1_{\eta_\alpha}$-sentence over the structure $\<\alpha,\in\>$, it follows by correctness and elementarity that $\pi\left(\trace^{\eta_\alpha}(L_{\nu_\alpha},p_\alpha,\alpha\right)=\trace^{\eta_\alpha}(L_{\nu_\alpha},p_\alpha,\alpha)\cap\beta$ is $\eta_\alpha$-stationary in $\beta$, and thus $\beta\in \trace^{\eta_\alpha}(L_{\nu_\alpha},p_\alpha,\alpha)$.

\medskip

To show that $\beta$ is regular, let $$\pi: L_{\nu_\alpha}\{p_\alpha\cup\beta\cup\{\alpha\}\to L_{\bar\nu_\beta}$$ be the transitive collapse. Then $\pi(\alpha)=\beta$ and, since $\beta\in \trace^{\eta_\alpha}(L_{\nu_\alpha},p_\alpha,\alpha)$, $L_{\bar\nu_\beta}$ is $\Pi^1_{\eta_\alpha}$-correct at $\beta$. 
 The regularity of $\alpha$ can be expressed by a $\Pi_1^1$ sentence over $\langle \alpha, \in\rangle$. Thus, since $\alpha \in L_{\nu_\alpha}$, and $\eta_\alpha \geq 1$, by the $\Pi^1_{\eta_\alpha}$-correctness of $L_{\nu_\alpha}$ and $L_{\bar\nu_\beta}$, and the elementarity of $\pi$, it follows that $\langle \beta, \in \rangle  =\langle \pi(\alpha), \in \rangle$ satisfies the same $\Pi^1_1$  sentence, and hence $\beta$ is regular.

Before proving the coherence property, we will show that $\alpha$ and $\beta$ must fall into the same case (Case (i) or Case (ii) above), $\pi(X_\alpha)=X_\beta$ and $\eta_\alpha=\eta_\beta$.

Suppose first that Case (i) applies to $\alpha$, hence $\eta_\alpha=\zeta_\alpha$. Let us  show first that  $\zeta_\beta=\zeta_\alpha$.  We shall assume that $\bar{\zeta}_\alpha\ne 0$, since the case $\bar{\zeta}_\alpha=0$ can be dealt with in a similar manner, and is simpler. Note that since $$\langle \alpha ,\in\rangle \models \neg \psi_{\zeta_\alpha}(Y_\alpha,B\cap \alpha),$$ $L_{\nu_\alpha}$ is $\Pi^1_{\eta_\alpha}$-correct  at $\alpha$ and $Y_\alpha\in L_{\nu_\alpha}$, we have that
 $$L_{\nu_\alpha}\models `` \langle \alpha ,\in\rangle \models \neg \psi_{\zeta_\alpha}(Y_\alpha,B\cap \alpha)".$$
 Since we can view $``\langle \alpha ,\in\rangle \models  \neg \psi_{\zeta_\alpha}(Y_\alpha ,B\cap \alpha)"$ as an infinitary first-order statement whose quantifiers range over subsets of $\alpha$, with parameters $\alpha$, $B\cap \alpha$ and $Y_\alpha$ in $L_{\nu_\alpha}$,  by elementarity it follows that
 $$L_{\bar\nu_\beta}\models `` \langle \beta ,\in\rangle \models \neg \psi_{\zeta_\alpha}(\pi(Y_\alpha),B\cap \beta)",$$
 and since $L_{\bar\nu_\beta}$ is 
 $\Pi^1_{\eta_\alpha}$-correct at $\beta$,
 this yields 
 $$\langle \beta ,\in\rangle \models \neg \psi_{\zeta_\alpha}(\pi(Y_\alpha),B\cap \beta),$$
 and hence
 \[\<\beta,\in\>\models\lnot\forall X\psi_{\zeta_\alpha}(X,B\cap\beta).\]
  By minimality of $\zeta_\beta$, this implies that $\zeta_\beta\leq \zeta_\alpha$. But then we must have  $\zeta_\beta\not<\zeta_\alpha$, because otherwise,  again by $\Pi^1_{\eta_\alpha}$-correctness and elementarity, we would obtain $$\langle \alpha,\in\rangle \models\exists X\lnot\psi_{\zeta_\beta}(X,B\cap\alpha),$$ in contradiction to the minimality of $\zeta_\alpha$. Thus, $\zeta_\alpha=\zeta_\beta$. 

Next, let us see that   $\pi(Y_\alpha)=Y_\alpha\cap\beta=Y_\beta$. If $\bar{\zeta}_\alpha =0$, then also $\bar{\zeta}_\beta=0$, and $Y_\alpha =Y_\beta =\emptyset$. So suppose $\bar{\zeta}_\alpha \ne 0$. Since $Y_\alpha$ is the $<_L$-least witness to $$\langle \alpha,\in\rangle\models\exists X\lnot\psi_{\zeta_\alpha}(X,B\cap\alpha),$$ and $\zeta_\alpha =\zeta_\beta$, it follows  that $\pi(Y_\alpha)=Y_\alpha\cap\beta$ is the $<_L$-least witness to $$\langle \beta,\in\rangle \models\exists X\lnot\psi_{\zeta_\beta}(X,B\cap\beta)$$ and hence $Y_\alpha\cap\beta=Y_\beta$.

Let us show that $\beta$ is in Case (i) and $\eta_\beta=\eta_\alpha$. Since $\alpha$ is in Case (i), $A\cap\alpha$ is $\zeta_\alpha$-stationary in $\alpha$, and so by $\Pi^1_{\eta_\alpha}$-correctness and elementarity it follows that $A\cap\beta$ is $\zeta_\alpha$-stationary in $\beta$. Since $\zeta_\alpha = \zeta_\beta$, this implies that $A\cap\beta$ is $\zeta_\beta$-stationary in $\beta$. Now suppose that   $\zeta_\beta =\bar{\eta}_\beta$ and let us show that $Y_\beta <_L D_\beta$.  Otherwise, $D_\beta \leq_L Y_\beta$, and so $D_\beta \in L_{\bar{\nu}_\beta}$. Since $L_{\bar{\nu}_\beta}$ is $\Pi^1_{\eta_\alpha}$-correct about $\beta$, and $D_\beta$ is the $<_L$-least $\bar{\eta}_\beta$-stationary subset of $\beta$ such that $d_{\bar{\eta}_\beta}(D_\beta)\cap A\cap \beta =\emptyset$, it follows that $\eta_\alpha <\bar{\eta}_\beta$, for otherwise, by correctness and elementarity, $\pi^{-1}(D_\beta)$ would witness that $A\cap \alpha$ is not $\bar{\eta}_\beta$-stationary in $\alpha$. But this contradicts the fact that $\zeta_\alpha =\zeta_\beta =\bar{\eta}_\beta$. Therefore $\beta$ is in Case (i), and hence $\eta_\beta=\zeta_\beta=\zeta_\alpha=\eta_\alpha$.

Suppose now that Case (ii) applies to $\alpha$, so $\eta_\alpha=\bar\eta_\alpha$ and $X_\alpha=D_\alpha$. Let us assume that $\bar\eta_\alpha\neq 0$, since the case where $\bar\eta_\alpha=0$ is similar but easier. Note that,  by correctness and elementarity, $\pi(A)=A\cap\beta$ is $\eta_\alpha$-stationary in $\beta$, and  $\pi(D_\alpha)=D_\alpha\cap\beta$ is  the $<_L$-least $\eta_\alpha$-stationary subset of $\beta$ such that $d_{\eta_\alpha}(\pi(D_\alpha)) \cap A\cap \beta =\emptyset$.  Hence, $\bar{\eta}_\beta = \bar{\eta}_\alpha =\eta_\alpha\leq\zeta_\alpha,$ and moreover, by $<_L$-minimality, $\pi(X_\alpha)=\pi(D_\alpha)=D_\beta$. For the sake of contradiction, suppose that $\beta$ is in Case (i), and hence $\eta_\beta=\zeta_\beta\leq\bar\eta_\beta$.

To show that $\beta$ is also in Case (ii), suppose for a contradiction it is in Case (i).    Then $\eta_\beta= \zeta_\beta \leq \bar{\eta}_\beta$. Suppose first that $\zeta_\beta <\bar\eta_\beta$. Then $\bar\zeta_\beta =\zeta_\beta +1 \leq \eta_\alpha$, and since
$$\langle \beta ,\in \rangle \models \neg \forall X \psi_{\zeta_\beta}(X,B\cap \beta),$$ it follows by $\Pi^1_{\eta_\alpha}$-correctness and elementarity that
$$\langle \alpha ,\in\rangle \models \neg \forall X \psi_{\zeta_\beta}(X, B\cap \alpha)$$
which contradicts the minimality of $\bar\zeta_\alpha$.
 On the other hand, suppose $\zeta_\beta = \bar{\eta}_\beta$. Since $\beta$ is in Case (i),  it follows that  $Y_\beta <_L D_\beta$, and since $D_\beta \in L_{\bar\nu_\beta}$, we also have $Y_\beta \in L_{\bar\nu_\beta}$. 
Now we have
$$\langle \beta ,\in \rangle \models \neg  \psi_{\zeta_\beta}(Y_\beta,B\cap \beta),$$ and so by $\Pi^1_{\eta_\alpha}$-correctness and elementarity, 
\begin{align}
    \langle \alpha ,\in\rangle \models \neg  \psi_{\zeta_\beta}(\pi^{-1}(Y_\beta), B\cap \alpha).\label{equation_case_ii_contradiction}
\end{align}
Recall that $\zeta_\beta = \bar\eta_\beta =\bar\eta_\alpha=\eta_\alpha\leq\zeta_\alpha$. If $\bar\eta_\alpha <\zeta_\alpha$ (as in the first alternative of Case (ii)), (\ref{equation_case_ii_contradiction}) provides a contradiction to the minimality of $\zeta_\alpha$. If $\bar{\eta}_\alpha=\zeta_\alpha$, then because $\alpha$ is in Case (ii), we have that $\zeta_\alpha=\eta_\alpha$ and $Y_\alpha \not <_L D_\alpha$. However, under these assumptions, using correctness and elementarity we have $\pi^{-1}(Y_\beta)=Y_\alpha$, which implies that
$$Y_\beta = \pi(Y_\alpha) \not <_L \pi(D_\alpha)=D_\beta$$
again yielding a contradiction. This shows that $\beta$ is in Case (ii), and thus we have $X_\beta=D_\beta$ and $\eta_\beta=\bar\eta_\beta$. Therefore, $\pi(X_\alpha)=X_\beta$ and $\eta_\beta=\bar\eta_\beta=\bar\eta_\alpha=\eta_\alpha$.

Let us observe that the arguments above show that, no matter what case $\alpha$ and $\beta$ are in, we have $\eta_\alpha=\eta_\beta$. For the rest of the proof, let $\eta =\eta_\alpha =\eta_\beta$.

%$\eta_\alpha=\eta_\beta$. This is clear in Case (i), since then $\eta_\alpha =\zeta_\alpha =\zeta_\beta =\eta_\beta$. If we are in Case (ii), then  $\bar{\eta}_\alpha =\eta_\alpha$, and so by $\Pi^1_{\eta_\alpha}$-correctness and elementarity we have $\bar{\eta}_\alpha \leq \bar{\eta}_\beta$. But if $\bar{\eta}_\alpha <\bar{\eta}_\beta$, then since by correctness and elementarity  $\pi(D_\alpha)$ is $\bar{\eta}_\alpha$-stationary and  disjoint from $A\cap \beta$, this would contradict the fact that $A\cap \beta$ is $\bar{\eta}_\beta$-stationary. Thus, $\bar{\eta}_\beta =\bar{\eta}_\alpha$, and so also $\eta_\beta =\eta_\alpha$. For the rest of the proof, let $\eta =\eta_\alpha =\eta_\beta$.

\medskip

Now let us show that $\bar\nu_\beta=\nu_\beta$. First note that $\pi(p_\alpha)=p_\beta \in L_{\bar\nu_\beta}$, so we only need to check the minimality requirement. Fix a limit ordinal $\gamma$ with $\beta<\gamma<\bar\nu_\beta$ and $p_\beta  \in L_\gamma$. 
We must show that $L_\gamma$ is not $\Pi^1_\eta$-correct at $\beta$. Let $\pi(\gamma')=\gamma$ where $\alpha<\gamma'<\nu_\alpha$ and note that, by minimality of $\nu_\alpha$, $L_{\gamma'}$ is not $\Pi^1_\eta$-correct at $\alpha$. Thus,
there are a $\Pi^1_\eta$ formula $\Phi(Z)$, with $Z$ the only free variable, and a parameter $W\subseteq \alpha$ in $L_{\gamma'}$ such that 
$$L_{\gamma'}\models ``\langle \alpha,\in\rangle \models\Phi(W)"  \quad \mbox{ and } \quad \langle \alpha,\in\rangle \models\lnot\Phi(W).$$
  Thus, by the $\Pi^1_\eta$-correctness of $L_{\nu_\alpha}$ for $\alpha$, for the fixed $\Pi^1_\eta$ formula $\Phi(Z)$, the model $L_{\nu_\alpha}$ satisfies that there exist such a $W$, and hence by elementarity so does $L_{\nu_\alpha}\{p_\alpha\cup\beta\cup\{\alpha\}$ 
(note that $L_{\nu_\alpha}\{p_\alpha\cup\beta\cup\{\alpha\}$ satisfies that the parameter $W$ is in its own version of $L_{\gamma'}$). Now, by elementarity of $\pi$ and by the $\Pi^1_\eta$-correctness of $L_{\bar\nu_\beta}$ for $\beta$, we see that there exists $W\subseteq\beta$ in $L_\gamma$ such that 
$$L_{\gamma}\models ``\langle \beta,\in\rangle \models\Phi(W)"  \quad \mbox{ and } \quad \langle \beta,\in\rangle \models\lnot\Phi(W).$$ which shows that $L_\gamma$ is not $\Pi^1_\eta$-correct at $\beta$.

\medskip

Next, let us show that $C_\beta =C_\alpha \cap \beta$. Let $\eta =\eta_\alpha =\eta_\beta$. Since  $\bar\nu_\beta=\nu_\beta$, by Lemma \ref{lemma_coherence_of_diagonal_pi1xi_traces} and the remarks before it, we have
%\marginpar{\tiny Note that we don't need the extra clubs that appear in Lemma \ref{lemma_coherence_of_diagonal_pi1xi_traces} in this case since $\xi=\omega<\kappa$.}
\[\trace^\eta (L_{\nu_\beta},p_\beta,\beta)= \trace^\eta (L_{\nu_\alpha},p_\alpha,\alpha)\cap\beta.\]
Since $\beta \in d_\eta (C_\alpha)\cap \alpha$,  by the definition of $C_\alpha$ we must have  either:
\begin{enumerate}
\item $\trace^{\eta}(L_{\nu_\alpha},p_\alpha,\alpha)\cap A$ is  $\eta$-stationary in $\alpha$, $\trace^{\eta}(L_{\nu_\alpha},p_\alpha,\alpha)$ is  $\eta_\alpha$-club in $\alpha$,  
and $C_\alpha = d_\eta(\trace^\eta(L_{\nu_\alpha},p_\alpha,\alpha)\cap A)$, or
\item $\trace^{\eta}(L_{\nu_\alpha},p_\alpha,\alpha)\cap A$ is  not $\eta$-stationary in $\alpha$, $\trace^\eta(L_{\nu_\alpha},p_\alpha,\alpha)$ is $\eta$-club in $\alpha$, $\trace^{\eta}(L_{\rho_\alpha},t_\alpha,\alpha)\cap K_\alpha$ is $\eta$-club in $\alpha$, and  $C_\alpha = d_{\eta}( \trace^{\eta}(L_{\rho_\alpha},t_\alpha,\alpha)\cap K_\alpha)$.
\end{enumerate}
Suppose (1) holds. Then  $\trace^\eta (L_{\nu_\beta},p_\beta,\beta)\cap A=\trace^\eta (L_{\nu_\alpha},p_\alpha,\alpha)\cap A \cap\beta$ is  $\eta$-stationary in $\beta$, $\trace^\eta (L_{\nu_\beta},p_\beta,\beta)$ is $\eta$-club in $\beta$, and also $d_\eta(\trace^\eta (L_{\nu_\beta}, p_\beta ,\beta )\cap A)$ is  $\eta$-stationary in $\beta$, so by the definition of $C_\beta$,  
$$C_\beta = d_\eta (\trace^\eta (L_{\nu_\beta},p_\beta,\beta)\cap A)  = d_\eta (\trace^\eta (L_{\nu_\alpha},p_\alpha ,\alpha)\cap A)\cap \beta =C_\alpha \cap \beta.$$
Now suppose (2) holds. Since $\beta \in d_\eta (C_\alpha)$, we have that $\trace^{\eta}(L_{\rho_\alpha},t_\alpha,\alpha) \cap K_\alpha \cap \beta$ is $\eta$-club in $\beta$. 
  Letting $$\pi^*:L_{\rho_\alpha}\{t_\alpha \cup\beta \cup\{\alpha\}\}\to L_{\bar\rho_\beta}$$
be the transitive collapse, it follows by the $\Pi^1_{\eta_\alpha}$-correctness of the models $L_{\rho_\alpha}$ and $L_{\bar\rho_\beta}$, and by the elementarity of $\pi^*$, that $K_\beta= K_\alpha\cap\beta$. Furthermore, since $\pi^*(t_\alpha)=t_\beta$ and $\rho_\beta=\bar\rho_\beta$, applying Lemma \ref{lemma_coherence_of_diagonal_pi1xi_traces} as before, we obtain
\[\trace^\eta(L_{\rho_\beta},t_\beta,\beta)=\trace^\eta(L_{\rho_\alpha},t_\alpha,\alpha)\cap\beta.\]
Thus, $\trace^{\eta}(L_{\rho_\beta}, t_\beta,\beta)\cap K_\beta$ is $\eta$-club
in $\beta$ and $d_\eta(\trace^\eta(L_{\rho_\beta},t_\beta,\beta)\cap K_\beta)$ is $\eta$-stationary in $\beta$.
Finally, since $\trace^\eta(L_{\nu_\alpha},p_\alpha,\alpha)$ is $\eta$-club in $\alpha$ and $\trace^\eta(L_{\nu_\alpha},p_\alpha,\alpha)\cap A$ is not $\eta$-stationary in $\alpha$, it follows by the $\Pi^1_\eta$-correctness of $L_{\rho_\alpha}$ and $L_{\bar\rho_\beta}$, and the elementarity of $\pi^*$, that $\trace^\eta(L_{\nu_\beta},p_\beta,\beta)$ is $\eta$-club in $\beta$ and $\trace^{\eta}(L_{\nu_\beta},p_\beta,\beta)\cap A$ is  not $\eta$-stationary in $\beta$, and therefore,  by the definition of $C_\beta$,
\[C_\beta=d_\eta (\trace^{\eta}(L_{\rho_\beta},t_\beta,\beta)\cap K_\beta) =d_\eta (\trace^{\eta}(L_{\rho_\alpha},t_\alpha,\alpha)\cap K_\alpha) \cap \beta =C_\alpha \cap \beta.\]

\end{proof}

We will next define a $\xi$-stationary subset $E_A$ of $A$ which is avoided by $\tilde{S}$. Notice that we may assume, without loss of generality, that $A\subseteq \REG$. For if $A \cap \REG$ is not $\xi$-stationary, then  we may just take $E_A=A\setminus \REG$, which is $\xi$-stationary and is avoided by $\tilde{S}$ since, as argued in the proof of Claim \ref{claim_preliminary_square}, for all regular $\alpha$ we have $d_{\eta_\alpha}(C_\alpha)\cap\alpha\subseteq\REG$. 

Define $$E_A=\{\alpha \in A \st \text{$ \trace^{\eta_\alpha}(L_{\nu_\alpha}, p_\alpha , \alpha)\cap A$ is not $\eta_\alpha$-stationary in $\alpha$, or}$$ 
$$d_{\eta_\alpha}(\trace^{\eta_\alpha}(L_{\nu_\alpha}, p_\alpha , \alpha)\cap A)\cap\alpha\mbox{ is not $\eta_\alpha$-stationary in $\alpha$}\}$$
and let us first show it is $\xi$-stationary in $\kappa$. Then we will show that $\tilde{S}$ avoids $E_A$.

\begin{claim}
    $E_A$ is $\xi$-stationary in $\kappa$.
\end{claim} 

\begin{proof}
Fix $\eta <\xi$ and let $C$ be an $\eta$-club in $\kappa$. Without loss of generality, let us assume that $\eta\geq 1$. Let $\mu>\kappa$ be least   ordinal such that $A,B,C\in L_\mu$ and $L_\mu$ is $\Pi^1_{\eta}$-correct at $\kappa$. By Theorem  \ref{theorem_traces_contain_xi_clubs}, the set $F:=\trace^{\eta}(L_\mu,\{A, B,C\},\kappa)$ is $\eta$-club  in $\kappa$, because $\kappa$ is $\Pi^1_{\eta}$-indescribable.  If $\alpha \in F$, then the transitive collapse  of $X^{\eta}_\alpha (L_\mu , \{ A, B,C\},\kappa)$ is $\Pi^1_{\eta}$-correct at $\alpha$, and so, as $C$ is $\eta$-stationary in $\kappa$, by elementarity we have that $C\cap \alpha$ is $\eta$-stationary in $\alpha$, and therefore $F\subseteq d_\eta(C)\subseteq C$.
Let $\delta$ be the least element of $F\cap A$. 
Let $$\pi^{**}: L_\mu \{ \{A, B,C\} \cup \delta\cup\{\kappa\}\} \to L_{\mu_\delta}$$ be the transitive collapse. Since $\delta \in F$, $L_{\mu_\delta}$ is $\Pi^1_{\eta}$-correct at $\delta$. We will show that $\delta\in E_A$.

\medskip

Let us show first that $\eta_\delta=\eta$. To see that $\eta_\delta\geq \eta$, we consider which case applies to $\delta$. Suppose first that $\delta$ is in Case (i). We have that  $\langle \delta,\in \rangle\models \lnot\bar\varphi_{\bar\zeta_\delta}(B\cap\delta)$. If $\eta_\delta<\eta$, then $\bar{\zeta}_\delta \leq \eta$, and it would follow by $\Pi^1_\eta$-correctness and elementarity that $\<\kappa,\in\>\models \lnot\bar{\varphi}_{\bar{\zeta}_\delta}(B)$, which contradicts the fact that $\<\kappa,\in\>\models\bigwedge_{\zeta<\xi}\varphi_\zeta(B)$. Thus, $\eta_\delta\geq \eta$. Now suppose $\delta$ is in Case (ii). Then, by definition of $\eta_\delta$ in this case, $A\cap\delta$ is not $( \eta_\delta+1)$-stationary in $\delta$. But, since $A$ is $\eta$-stationary in $\kappa$, $L_\mu$ is $\Pi^1_\eta$-correct at $\kappa$, and $L_{\mu_\delta}$ is $\Pi^1_\eta$-correct at $\delta$, it follows by elementarity that $A\cap\delta$ is $\eta$-stationary in $\delta$, and hence $\eta_\delta\geq \eta$. Now we must show that $\eta_\delta\leq \eta$. First, suppose $\delta$ is $\Pi^1_\eta$-indescribable. Then $\trace^\eta(L_{\mu_\delta},\{A\cap\delta,B\cap\delta , C\cap\delta\},\delta)$ is $\eta$-club in $\delta$ by Theorem \ref{theorem_traces_contain_xi_clubs}. Furthermore, by Lemma \ref{lemma_coherence_of_diagonal_pi1xi_traces}, $$\trace^\eta(L_{\mu_\delta},\{A\cap\delta,B\cap\delta , C\cap\delta\},\delta)=  \trace^\eta(L_\mu,\{A,B,C\},\kappa) \cap \delta =F\cap\delta$$ and since $\delta$ was chosen to be the least element of $F\cap A$, this implies that $A$ is not $(\eta+1)$-stationary in $\delta$. But, in both Cases (i) and (ii), since we assumed $\eta\geq 1$, $A\cap\delta$ is $\eta_\delta$-stationary in $\delta$. Therefore, $\eta_\delta\leq \eta$. Next, suppose $\delta$ is not $\Pi^1_\eta$-indescribable. Then, by our inductive hypothesis, $\delta$ is not $(\eta +1)$-stationary, and so $A\cap\delta$ is not $(\eta +1)$-stationary in $\delta$, which implies $\eta_\delta\leq \eta$ no matter what case $\delta$ is in. This shows that $\eta_\delta=\eta$.

\medskip

Now we show that $\mu_\delta<\nu_\delta$. Suppose $\mu_\delta\geq\nu_\delta$. Suppose $\delta$ is in Case (i). Then $\eta=\eta_\delta=\zeta_\delta$ and $\<\delta,\in\>\models \lnot\psi_{\zeta_\delta}(Y_\delta,B\cap\delta)$. Since $Y_\delta\in L_{\nu_\delta}\subseteq L_{\mu_\delta}$, it follows by correctness and elementarity that
\[\<\delta,\in\>\models\lnot\psi_{\zeta_\delta}((\pi^{**})^{-1}(Y_\delta),B),\]
which implies $\<\kappa,\in\>\models\lnot\varphi(B)$, a contradiction. Now suppose, $\delta$ is in Case (ii). Then $\eta_\delta=\bar\eta_\delta$ and $D_\delta\in L_{\nu_\delta}\subseteq L_{\mu_\delta}$. So, by $\Pi^1_{\eta}$-correctness and elementarity it follows that $(\pi^{**})^{-1}(D_\delta)$ is an $\bar\eta_\delta$-club  subset of $\kappa$ disjoint from $A$, a contradiction.

%\medskip

Finally, let us show that $ \trace^{\eta_\delta}(L_{\mu_\delta},\{A\cap \delta, B\cap\delta, C\cap\delta\},\delta)\cap A=\emptyset$. We have
\begin{align*}
\trace^{\eta_\delta}(L_{\mu_\delta},\{A\cap \delta, B\cap\delta, C\cap\delta\},\delta) \cap A      &= \trace^{\eta_\delta}(L_\mu,\{A, B ,C\},\kappa)  \cap  A \cap \delta \tag{by Lemma \ref{lemma_coherence_of_diagonal_pi1xi_traces}}\\
    &=F\cap A \cap \delta\\
    &=\emptyset.
\end{align*}

%\medskip

If $\delta \not \in E_A$, then $\trace^{\eta_\delta}(L_{\nu_\delta}, p_\delta ,\delta)\cap A$ is  $\eta_\delta$-stationary  in $\delta$. Since $\mu_\delta <\nu_\delta$ and both $L_{\nu_\delta}$ and $L_{\mu_\delta}$ are $\Pi^1_{\eta_\delta}$-correct at $\delta$, it follows from Lemma \ref{lemma_basic_properties_of_diagonal_xi_trace} that there exists a club $D\subseteq \delta$ such that
$$D\cap \trace^{\eta_\delta} (L_{\nu_\delta}, p_\delta, \delta)\cap A \subseteq \trace^{\eta_\delta} (L_{\mu_\delta}, \{A\cap \delta,B\cap \delta, C\cap \delta \}, \delta )\cap A =\emptyset.$$
But since $\eta_\delta =\eta\geq 1$, and $\trace^{\eta_\delta}(L_{\nu_\delta}, p_\delta ,\delta)\cap A$ is  $\eta_\delta$-stationary  in $\delta$, we have that $D\cap \trace^{\eta_\delta} (L_{\nu_\delta}, p_\delta, \delta)\cap A \ne \emptyset$, a contradiction. 

We have thus shown that $C\cap E_A \ne \emptyset$, and since $C$ was an arbitrary $\eta$-club, for $0<\eta <\xi$, it follows that $E_A$ is $\xi$-stationary, as wanted.
\end{proof}

We next show that $\tilde{S}$ avoids $E_A$, namely $E_A\cap d_{\eta_\alpha}(C_\alpha)\cap \alpha =\emptyset$, for all regular $\alpha <\kappa$. So let $\alpha<\kappa$ be regular and assume that $d_{\eta_\alpha}(C_\alpha)\cap\alpha\neq\emptyset$ (otherwise there is nothing to prove).   There are two cases to consider.
%If $\trace^{\eta_\alpha}(L_{\nu_\alpha},p_\alpha, \alpha)$ is not a $\eta_\alpha$-club,   or it is a $\eta_\alpha$-club but $d_{\eta_\alpha}(\trace^{\eta_\alpha}(L_{\nu_\alpha},p_\alpha, \alpha)\cap A)$ is not $\eta_\alpha$-stationary, then by definition of $C_\alpha$, $d_{\eta_\alpha}(C_\alpha)\cap \alpha =\emptyset$ and  there is nothing to show. So assume  $\trace^{\eta_\alpha}(L_{\nu_\alpha},p_\alpha, \alpha)$ is an $\eta_\alpha$-club, and $d_{\eta_\alpha}(\trace^{\eta_\alpha}(L_{\nu_\alpha},p_\alpha, \alpha)\cap A)$ is $\eta_\alpha$-stationary in $\alpha$, and therefore $C_\alpha =  d_{\eta_\alpha}(\trace^{\eta_\alpha}(L_{\nu_\alpha},p_\alpha,\alpha)\cap A)$. 

Suppose first that  $C_\alpha=d_{\eta_\alpha}(\trace^{\eta_\alpha}(L_{\nu_\alpha},p_\alpha,\alpha)\cap A)$. Let $\beta\in d_{\eta_\alpha}(C_\alpha)$. By coherence, $C_\beta =C_\alpha \cap \beta$ and $\eta_\beta =\eta_\alpha$. So, let $\eta:=\eta_\beta =\eta_\alpha$.  Then $d_\eta(\trace^\eta(L_{\nu_\alpha}, p_\alpha,\alpha)\cap A)$ is $\eta$-stationary in $\beta$. Moreover,  by the proof of coherence,
$$\trace^\eta(L_{\nu_\alpha},p_\alpha,\alpha) \cap \beta =\trace^\eta(L_{\nu_\beta}, p_\beta,\beta)$$  and so, both $\trace^\eta(L_{\nu_\beta}, p_\beta,\beta)\cap A$ and $d_\eta(\trace^\eta(L_{\nu_\beta},p_\beta,\beta)\cap A)$ are $\eta$-stationary in $\beta$, and this shows $\beta \not \in E_A$. Thus $E_A\cap d_{\eta_\alpha}(C_\alpha)\cap \alpha =\emptyset$.

Now suppose  we defined $C_\alpha=d_{\eta_\alpha}(\trace^{\eta_\alpha}(L_{\rho_\alpha},t_\alpha,\alpha)\cap K_\alpha)$. Then $\trace^{\eta_\alpha}(L_{\nu_\alpha},p_\alpha,\alpha)$ is an $\eta_\alpha$-club subset of $\alpha$, and $\trace^{\eta_\alpha}(L_{\nu_\alpha},p_\alpha,\alpha)\cap A\cap K_\alpha=\emptyset$. 

Suppose  $\beta\in\trace^{\eta_\alpha}(L_{\rho_\alpha},t_\alpha,\alpha)$. Let    
    \begin{align*}\pi^*:L_{\rho_\alpha}\{t_\alpha \cup\beta \cup\{\alpha\}\}\to L_{\bar\rho_\beta}\end{align*}
be the transitive collapse. Since $\trace^{\eta_\alpha}(L_{\nu_\alpha},p_\alpha,\alpha)$ being $\eta_\alpha$-stationary in $\alpha$ is expressible by a $\Pi^1_{\eta_\alpha}$ sentence over $\<\alpha,\in\>$, and since $\pi^\ast(\alpha)=\beta$, it follows by the $\Pi^1_{\eta_\alpha}$-correctness of the models $L_{\rho_\alpha}$ and $L_{\bar\rho_\beta}$, and by the elementarity of $\pi^*$, that $\trace^{\eta_\alpha}(L_{\nu_\alpha},p_\alpha,\alpha)\cap \beta$ is $\eta_\alpha$-stationary in $\beta$ and hence $\beta\in\trace^{\eta_\alpha}(L_{\nu_\alpha},p_\alpha,\alpha)$. Thus, 
$$\trace^{\eta_\alpha}(L_{\rho_\alpha},t_\alpha,\alpha)\subseteq \trace^{\eta_\alpha}(L_{\nu_\alpha},p_\alpha,\alpha),$$
from which it follows that
\[d_{\eta_\alpha}(C_\alpha)\subseteq \trace^{\eta_\alpha}(L_{\rho_\alpha},t_\alpha,\alpha)\cap K_\alpha\subseteq \trace^{\eta_\alpha}(L_{\nu_\alpha},p_\alpha,\alpha)\cap K_\alpha.\]
Hence $d_{\eta_\alpha}(C_\alpha)\cap A\cap\alpha=\emptyset$.

 \medskip

We have thus shown that there is a $\square^{<\xi}_\kappa$ sequence on $\REG_\kappa$ that avoids $E_A$, and now we extend the definition of $\widetilde S$ to all limit ordinals $\alpha <\kappa$.

Let us recall  the \emph{global $\square$ principle}, which Jensen \cite{Je:FS} shows it holds in $L$. Let  $\SING$ denote the class of  singular ordinals, and, given a cardinal $\kappa$,  let  $\SING_\kappa$ denote the set $\SING \cap \kappa$.

\begin{definition}(Global $\square$, \cite{Je:FS})  
\label{definition_globalsquare}
There is a class sequence $\langle D_{\alpha}: \alpha  \in \SING \rangle$ such that
\begin{enumerate}
\item $D_{\alpha} \subseteq \alpha$ is a club.
\item ot($D_{\alpha}$)$<\alpha.$ 
\item If $\beta$ is a limit point of $D_{\alpha}$, then $\beta$ is singular and $D_{\beta} =  D_{\alpha} \cap \beta$.
\end{enumerate}
\end{definition}

To define $C_\alpha$ for $\alpha \in \SING_\kappa$, we take a global $\square$ sequence $\langle D_\alpha : \alpha \in  \SING_\kappa \rangle$ below $\kappa$    and extend the definition of $\tilde{S}$ to all $\alpha \in \LIM_\kappa$ by putting $\langle C_\alpha ,\eta_\alpha\rangle =\langle D_\alpha , 0\rangle$ for all $\alpha \in  \SING_\kappa$. Then the sequence $\langle \langle C_\alpha , \eta_\alpha\rangle :\alpha \in \LIM_\kappa\rangle$ is a $\square^{<\xi}_\kappa$ sequence on $\LIM_\kappa$ avoiding $E_A$, as wanted.

This completes the proof of Theorem \ref{theorem_BW_hypersquares}. 
\end{proof}

\section{Diagonal hypersquares in $L$}
\label{section_diagonal_hypersquares}

In this section we will develop the machinery necessary to formally define the diagonal hypersquares which appear in Definition \ref{definition_diagonal_hypersquare} and Theorem \ref{theorem_diagonal_squares}. First we review definitions and basic properties of canonical functions, diagonal stationarity and diagonal indescribability. Then we introduce diagonal traces and prove, under certain assumptions, the existence of diagonal hypersquares in $L$.

\subsection{Canonical functions}
\label{section_canonical_functions}

\begin{definition}
\label{defcanonical}
For each regular cardinal $\kappa$ and each ordinal $\xi\in\kappa^+\setminus\kappa$ fix a bijection $b_{\kappa,\xi}:\kappa\to\xi$. We will assume that $b_{\kappa,\kappa}$ is the identity function on $\kappa$. We define the sequence $\<F^\kappa_\xi\st\xi<\kappa^+\>$ of \emph{canonical reflection functions at $\kappa$} as follows.
\begin{itemize}
\item For each $\xi<\kappa^+$, $F^\kappa_\xi:\kappa\to P_\kappa\kappa^+$.
\item If $\xi<\kappa$, then $F^\kappa_\xi(\alpha)=\xi$, for all $\alpha<\kappa$.
\item If $\xi\in\kappa^+\setminus\kappa$, then  $F^\kappa_\xi(\alpha)=b_{\kappa,\xi}[\alpha]$, for all $\alpha<\kappa$.
\end{itemize}
The sequence $\<f^\kappa_\xi\st\xi<\kappa^+\>$ of \emph{canonical functions at $\kappa$} is defined as follows
\begin{itemize}
\item For each $\xi<\kappa^+$, $f^\kappa_\xi:\kappa\to\kappa$.
\item If $\xi<\kappa$, then $f^\kappa_\xi(\alpha)=\xi$, for all $\alpha<\kappa$.
\item If $\xi\in\kappa^+\setminus\kappa$, then  $f^\kappa_\xi(\alpha)=\ot(b_{\kappa,\xi}[\alpha])$, for all $\alpha<\kappa$. 
\end{itemize}
For each $\xi\in\kappa^+\setminus\kappa$ and $\alpha<\kappa$ we let $\pi^\kappa_{\xi,\alpha}:F^\kappa_\xi(\alpha)\to f^\kappa_\xi(\alpha)$ be the transitive collapse of $F^\kappa_\xi(\alpha)$.
\end{definition}

Let us note that for each $\xi<\kappa^+$, the definitions of $F^\kappa_\xi$ and $f^\kappa_\xi$ are indepenent of the choice of the bijection $b_{\kappa,\xi}$, \emph{modulo the nonstationary ideal}, because if $\kappa\leq\xi<\kappa^+$ and $b^1_{\kappa,\xi},b^2_{\kappa,\xi}:\kappa\to \xi$ are bijections then the set $\{\alpha<\kappa\st b^1_{\kappa,\xi}[\alpha]=b^2_{\kappa,\xi}[\alpha]\}$ contains a club in $\kappa$. See also Remark \ref{canonical_functions_L} below.

In what follows we will use many basic properties\footnote{Many useful properties of the functions $F^\kappa_\xi$ and $f^\kappa_\xi$ can be established quite efficiently using generic ultrapowers, as in \cite[Section 2]{MR4693983}.} of canonical reflection functions and canonical functions, which are mostly folklore. For example: 
\begin{itemize}
    \item $f^\kappa_\kappa ={\rm id}_\kappa$,
    \item if $\zeta <\xi<\kappa^+$, then the set $\{ \alpha <\kappa: f^\kappa_\zeta (\alpha) < f^\kappa_\xi(\alpha) \}$ contains a club and
    \item if $\xi<\kappa^+$ then $\{\alpha<\kappa\st F^\kappa_\xi(\alpha)\cap\kappa=\alpha\}$ contains a club.
\end{itemize}
Furthermore, canonical functions exhibit the following natural form of coherence under $\ZFC$, which was previously established using generic ultrapowers \cite[Proposition 2.11, Corollary 2.12]{MR4693983}, and has precursors in \cite[Section 5]{MR1077260} and \cite[Lemma 3.9]{MR763898}. Let us note that in the proof of Theorem \ref{theorem_diagonal_squares}, we will need a stronger form of this coherence which holds when $V=L$ (see Lemma \ref{lemma_trans_col_of_refl_is_refl} and Lemma \ref{corollary_crazy}).

\begin{lemma}\label{lemma_zfc_coherence_of_canonical_functions}
Suppose $\alpha$ is a regular uncountable cardinal and $\alpha\leq\xi<\alpha^+$. There is a club $D$ in $\alpha$ such that if $\beta\in D$ is regular and uncountable then
\[\pi^\alpha_{\xi,\beta}[F^\alpha_\xi(\gamma)]=F^\beta_{f^\alpha_\xi(\beta)}(\gamma)\]
for club many $\gamma<\beta$, and hence $f^\alpha_\xi\restrict\beta$ and $f^\beta_{f^\alpha_\xi(\beta)}$ agree on a club in $\beta$.
\end{lemma}

\begin{proof}
We let $D=\{\beta<\alpha\st\omega<\beta\leq f^\alpha_\xi(\beta)\}$ and suppose $\beta\in D$. We have $\beta\leq f^\alpha_\xi(\beta)<\beta^+$. The map $b=\pi^\alpha_{\xi,\beta}\circ(b_{\alpha,\xi}\restrict\beta)$ is a bijection from $\beta$ onto $f^\alpha_\xi(\beta)$, because $b_{\alpha,\xi}[\beta]=F^\alpha_\xi(\beta)$ and $\pi^\alpha_{\xi,\beta}$ is the transitive collapse of $F^\alpha_\xi(\beta)$ onto $f^\alpha_\xi(\beta)$. By the note following Definition \ref{defcanonical}, the set of $\gamma<\beta$ such that $b[\gamma]=b_{\beta,f^\alpha_\xi(\beta)}[\gamma]$ contains a club in $\beta$. For such $\gamma$ we have
\[\pi^\alpha_{\xi,\beta}[F^\alpha_\xi(\gamma)]=\pi^\alpha_{\xi,\beta}[b_{\alpha,\xi}[\gamma]]=b[\gamma]=b_{\beta,f^\alpha_\xi(\beta)}[\gamma]=F^\beta_{f^\alpha_\xi(\beta)}(\gamma).\]
Taking order types, and using that $\pi^\alpha_{\xi,\beta}$ is order preserving, gives $f^\alpha_\xi(\gamma)=f^\beta_{f^\alpha_\xi(\beta)}(\gamma)$.
\end{proof}

\subsection{Diagonal hyperstationarity}
\label{section_diagonal_hyperstationarity}

The second author \cite[Definition 6.8]{MR4693983} used canonical functions to  extend the notion of $\xi$-s-stationarity introduced by the first author \cite[Definition 2.8]{MR3894041} so that the notion is well-behaved for all $\xi<\kappa^+$.

\begin{definition}\label{definition_diagonal_xi_s_stationary}
Suppose $\kappa$ is an  ordinal and $\xi<|\kappa|^+$. 
%If $\kappa\leq\xi$ and $\kappa$ is not a regular cardinal, then no subset of $\kappa$ is $\xi$-s-stationary in $\kappa$. Otherwise, we define the following.
\begin{itemize}
\item For $A\subseteq\kappa$, we say that $A$ is \emph{$0$-simultaneously-stationary in $\kappa$} ($0$-s-stationary in $\kappa$, for short) if  and only if $A$ is unbounded in $\kappa$. 
For $\xi>0$,  $A$ is \emph{$\xi$-simultaneously-stationary in $\kappa$} ($\xi$-s-stationary in $\kappa$, for short) if and only if for every $\zeta<\xi$, every pair  $S$ and $T$ of subsets of $\kappa$ that are $\zeta$-s-stationary in $\kappa$ \emph{simultaneously $f^\kappa_\zeta(\beta)$-s-reflect}  to some $\beta \in A$, i.e., $S\cap \beta$ and $T\cap \beta$ are both $f^\kappa_\zeta(\beta)$-s-stationary in $\beta$. 

\item Define 
$$d_\xi^\kappa (A):=\{ \beta <\kappa : A\cap \beta \mbox{ is } f^\kappa_\xi (\beta)\mbox{-s-stationary in }\beta\},$$
so that
$A$ is $\xi$-s-stationary in $\kappa$ if for all $\zeta <\xi$ and all $S,T\subseteq\kappa$ which are $\zeta$-s-stationary in $\kappa$,
$$A\cap d_\zeta^\kappa (S)\cap d_\zeta^\kappa (T)\ne \emptyset.$$

\item A set $C\subseteq \kappa$ is \emph{$\xi$-s-stationary-closed in $\kappa$} if $d_\xi^\kappa (C)\subseteq C$. We say that $C\subseteq \kappa$ is \emph{$\xi$-club} if $C$ is $\xi$-s-stationary and  $\xi$-s-stationary closed.
%\item  $S$ is \emph{$\xi$-stationary in $\alpha$} if  for all $\zeta<\xi$, $\alpha$ is $\zeta$-reflecting and for every $C$ which is $\zeta$-club in $\alpha$ we have $S\cap C\neq\emptyset$.
\item We say that $\kappa$ is \emph{$\xi$-s-reflecting} if it is $\xi$-s-stationary in $\kappa$. 

\end{itemize}
\end{definition}

\begin{remark}\label{remark_convention}   
Note that, by definition, if $\kappa$ is not regular, then for $\kappa\leq\xi<\kappa^+$, $\kappa$ has no $\xi$-s-stationary subsets.
\end{remark}

\begin{remark}\label{remark1}
When $\xi<\kappa$ we have $f^\kappa_\xi(\beta)=\xi$ for all $\beta<\kappa$, hence the previous definition of $\xi$-s-stationary set agrees with that of $\xi$-s-stationary set from \cite{MR3894041} (Definition \ref{definition_xi_stationary}), and also with that of  $\xi$-stationary set from \cite{BrWe}. Also note that in this case, for $A\subseteq \kappa$, we have that $d^\kappa_\xi(A)$ is precisely the set
$$d_\xi(A)=\{ \beta <\kappa: A\cap \beta \mbox{ is } \xi\mbox{-s-stationary in }\beta\}
$$
as defined in \cite{MR3894041}. Thus, if $\xi  <\kappa$ we may omit the superscript $\kappa$ in $d^\kappa_\xi(A)$.
\end{remark}

\begin{definition}
Suppose $\kappa$ is an infinite cardinal and $\xi<\kappa^+$. We define
\[\NS_\kappa^\xi=\{X\subseteq\kappa\st \text{$X$ is not $\xi$-s-stationary in $\kappa$}\}.\]
\end{definition}

For $\xi<\kappa$, many basic properties of $\xi$-s-stationary sets were established in \cite{MR3894041}, while for $\kappa\leq\xi<\kappa^+$, comparatively less was previously known \cite{MR4693983}. In the remainder of this subsection we will establish some basic properties of $\xi$-s-stationary sets and $\xi$-clubs for $\xi<\kappa^+$.

\begin{lemma}\label{lemma_basic_facts}
Suppose $\kappa$ is a regular cardinal and $\zeta\leq\xi<\kappa^+$.
\begin{enumerate}
    \item If $X$ is $\xi$-s-stationary in $\kappa$, then $X$ is $\zeta$-s-stationary in $\kappa$. If $X\subseteq Y\subseteq\kappa$ and $X$ is $\xi$-s-stationary in $\kappa$, then so is $Y$. Consequently, $d^\kappa_\xi$ is monotone, i.e., $X\subseteq Y\subseteq\kappa$ implies $d^\kappa_\xi(X)\subseteq d^\kappa_\xi(Y)$.
    \item $\NS^\zeta_\kappa\subseteq\NS^\xi_\kappa$
    \item If $S$ is $\xi$-s-stationary in $\kappa$, then $S$ is unbounded in $\kappa$. If moreover $\xi\geq1$, then $\kappa$ is uncountable and $S$ meets every club in $\kappa$. Consequently, if $\xi\geq1$, then $\NS^\xi_\kappa$ contains all nonstationary subsets of $\kappa$.
    \item If $D$ is a $\zeta$-club in $\kappa$ and $X\subseteq D$, then $d^\kappa_\xi(X)\subseteq D$.
    \item If $S,T\subseteq\kappa$ are $\xi$-s-stationary in $\kappa$, then $\kappa\setminus(d^\kappa_\xi(S)\cap d^\kappa_\xi(T))\in\NS^{\xi+1}_\kappa$.
    \item There is a club $C^\kappa(\zeta,\xi)$ in $\kappa$ such that for all $X\subseteq\kappa$ we have \[d^\kappa_\xi(X)\cap C^\kappa(\zeta,\xi)\subseteq d^\kappa_\zeta(X).\]
    \item If $\xi\geq1$, $S$ is $\xi$-s-stationary in $\kappa$ and $C$ is a club in $\kappa$, for some $\zeta <\xi$, then $S\cap C$ is $\xi$-s-stationary in $\kappa$.
\end{enumerate}
\end{lemma}

\begin{proof}
Items (1)--(5) follow easily from the definitions and \cite{MR3894041}.

Let us prove (6). If $\zeta=\xi$, or if $\xi<\kappa$ (so that $f^\kappa_\zeta$ and $f^\kappa_\xi$ are constant with values $\zeta\leq\xi$), let $D=\kappa$. Otherwise $\zeta<\xi$ and $\kappa\leq\xi$, and by the properties of canonical functions listed after Definition \ref{defcanonical}, there is a club $D$ in $\kappa$ such that $f^\kappa_\zeta(\beta)<f^\kappa_\xi(\beta)$ for all $\beta\in D$. If $\beta\in d^\kappa_\xi(X)\cap D$, then $X\cap\beta$ is $f^\kappa_\xi(\beta)$-s-stationary in $\beta$, hence $f^\kappa_\zeta(\beta)$-s-stationary in $\beta$ by (1), so $\beta\in d^\kappa_\zeta(X)$.

Finally, we prove (7). If $\xi<\kappa$, then (7) follows from Theorem \ref{propideal}, since $\kappa$ is $\xi$-s-reflecting and so $\NS^\xi_\kappa$ is an ideal containing all nonstationary subsets of $\kappa$. So suppose $\kappa\leq\xi<\kappa^+$, and that (7) holds for all smaller ordinals. Let $\eta<\xi$ and let $P,Q$ be $\eta$-s-stationary in $\kappa$. We must find a $\beta\in S\cap C$ such that $P\cap\beta$ and $Q\cap\beta$ are $f^\kappa_\eta(\beta)$-s-stationary in $\beta$. If $\eta=0$, then $d_0(P)\cap d_0(Q)\cap C$ is club in $\kappa$, and $S$ is stationary in $\kappa$ by (3), so any $\beta\in S\cap d_0(P)\cap d_0(Q)\cap C$ is as required. If $\eta\geq1$, then $P\cap C$ and $Q\cap C$ are $\eta$-s-stationary in $\kappa$ by (7) for $\eta$, so there is a $\beta\in S$ such that $P\cap C\cap\beta$ and $Q\cap C\cap\beta$ are $f^\kappa_\eta(\beta)$-s-stationary in $\beta$. By (4), $\beta\in C$, and by (1), $P\cap\beta$ and $Q\cap\beta$ are $f^\kappa_\eta(\beta)$-s-stationary in $\beta$.\end{proof}

Recall that if a set $X\subseteq\kappa$ has stationarily-many stationary reflection points below $\kappa$, then $X$ must be stationary in $\kappa$. This result has been extended to $\xi$-stationary subsets of $\kappa$ in the case where $\xi<\kappa$ (see \cite[Section 2]{MR3894041} and the proof of \cite[Proposition 2.9]{BrWe}). In order to further extend this result to $\xi$-stationary subsets of $\kappa$ for $\kappa\leq\xi<\kappa^+$, we introduce some notation for relevant clubs.

\begin{definition}\label{definition_canonical_clubs}
Suppose $\kappa$ is a regular uncountable cardinal and $\zeta\leq\xi<\kappa^+$. We define a club $D^\kappa(\zeta,\xi)$ as follows.
\begin{enumerate}
\item If $\kappa\leq\zeta<\xi$, let $D^\kappa(\zeta,\xi)$ be a club in $\kappa$ such that every $\alpha\in D^\kappa(\zeta,\xi)$ satisfies $\omega<\alpha\leq f^\kappa_\zeta(\alpha)<f^\kappa_\xi(\alpha)$.
\item If $\kappa\leq\zeta=\xi$, let 
$D^\kappa(\xi,\xi)=\{\alpha<\kappa\st\omega<\alpha\leq f^\kappa_\xi(\alpha)\}$.
\item If $\zeta<\kappa$ and $\zeta<\xi$, let $D^\kappa(\zeta,\xi)=\{\alpha<\kappa\st\zeta<\alpha\text{ and }\zeta<f^\kappa_\xi(\alpha)\}.$
\item If $\zeta<\kappa$ and $\zeta=\xi$, let $D^\kappa(\xi,\xi)=\kappa\setminus(\xi+1)$.
\end{enumerate}
\end{definition}
Let us note that the clubs $D^\kappa(\xi,\xi)$ satisfy a natural coherence property (see Lemma \ref{lemma_coherent_clubs} below), which will be used in the proof of Theorem \ref{theorem_diagonal_squares}.

\begin{lemma}\label{lemma_diagonal_stat_many_stat_refl}
Suppose $\kappa$ is a regular uncountable cardinal, $\xi<\kappa^+$ and $X\subseteq\kappa$. If $d^\kappa_\xi(X)$ is $\xi$-s-stationary in $\kappa$, then $X$ is $\xi$-s-stationary in $\kappa$.
\end{lemma}

\begin{proof}
For $\xi<\kappa$, by \cite[Proposition 2.10(1)]{MR3894041}, the lemma is the inclusion $d_\xi(d_\xi(X))\subseteq d_\xi(X)$ from \cite[Section 2]{MR3894041} at the point $\kappa$ (see also the proof of \cite[Proposition 2.9]{BrWe}). Let us assume that $\kappa\leq\xi<\kappa^+$. Let $\zeta<\xi$ and suppose $S$ and $T$ are $\zeta$-s-stationary in $\kappa$, we must show that there is an $\alpha\in X$ such that $S$ and $T$ are $f^\kappa_\zeta(\alpha)$-s-stationary in $\alpha$. 

By Lemma \ref{lemma_basic_facts}(7), the set $d^\kappa_\xi(X)\cap D^\kappa(\zeta,\xi)$ is $\xi$-s-stationary in $\kappa$, and hence there is a $\beta\in d^\kappa_\xi(X)\cap D^\kappa(\zeta,\xi)$ such that $S$ and $T$ are $f^\kappa_\zeta(\beta)$-s-stationary in $\beta$. Since $\beta\in d^\kappa_\xi(X)$, the set $X$ is $f^\kappa_\xi(\beta)$-s-stationary in $\beta$.

Suppose $\zeta<\kappa$. Then $f^\kappa_\zeta$ is constant with value $\zeta$. Furthermore, by definition of $D^\kappa(\zeta,\xi)$ we have $\zeta<\min\{\beta,f^\kappa_\xi(\beta)\}$, so $f^\beta_{f^\kappa_\zeta(\beta)}=f^\beta_\zeta$ is also constant with value $\zeta$. Thus, $S$ and $T$ are $\zeta$-s-stationary in $\beta$ and $\zeta<f^\kappa_\xi(\beta)$. Since $X$ is $f^\kappa_\xi(\beta)$-s-stationary in $\beta$, there is an $\alpha\in X$ such that $S$ and $T$ are $f^\beta_\zeta(\alpha)=\zeta=f^\kappa_\zeta(\alpha)$-s-stationary in $\alpha$. 

Suppose $\kappa\leq\zeta$. By definition of $D^\kappa(\zeta,\xi)$, we have $\omega<\beta\leq f^\kappa_\zeta(\beta)<f^\kappa_\xi(\beta)$, which implies, by Remark \ref{remark_convention}, that $\beta$ is regular. Thus, by the proof of Lemma \ref{lemma_zfc_coherence_of_canonical_functions}, there is a club $C$ in $\beta$ on which $f^\kappa_\zeta$ and $f^\beta_{f^\kappa_\zeta(\beta)}$ agree. By Lemma \ref{lemma_basic_facts}(7), the set $X\cap C$ is $f^\kappa_\xi(\beta)$-s-stationary in $\beta$, and so there is an $\alpha\in X\cap C$ such that $S$ and $T$ are $f^\beta_{f^\kappa_\zeta(\beta)}(\alpha)=f^\kappa_\zeta(\alpha)$-s-stationary in $\alpha$.
\end{proof}

In a topological context, a limit of limit points is a limit point. When $\kappa\leq\xi<\kappa^+$, although it is possible to find such a topological context for $\xi$-s-stationary sets (see \cite{MR4693983}), under the present natural definitions, $d^\kappa_\xi$ is not the Cantor derivative of a topology. The issue involves the fact that canonical functions are only coherent on some club. Nontheless, we obtain the following.

\begin{lemma}\label{lemma_diagonal_transitivity}
Suppose $\kappa$ is a regular uncountable cardinal and $\zeta\leq\xi<\kappa^+$. Then 
\[d^\kappa_\xi(d^\kappa_\zeta(X))\cap D^\kappa(\zeta,\xi)\subseteq d^\kappa_\zeta(X)\quad\text{for all }X\subseteq\kappa,\]
where $D^\kappa(\zeta,\xi)$ is the club in $\kappa$ from Definition \ref{definition_canonical_clubs}.
\end{lemma}

\begin{proof}
Let $\beta\in d^\kappa_\xi(d^\kappa_\zeta(X))\cap D^\kappa(\zeta,\xi)$. Then $d^\kappa_\zeta(X)$ is $f^\kappa_\xi(\beta)$-s-stationary in $\beta$, and $f^\kappa_\zeta(\beta)\leq f^\kappa_\xi(\beta)$ because $\beta\in D^\kappa(\zeta,\xi)$, so $d^\kappa_\zeta(X)$ is $f^\kappa_\zeta(\beta)$-s-stationary in $\beta$ by Lemma \ref{lemma_basic_facts}(1). In other words, $\beta\in d^\kappa_\zeta(d^\kappa_\zeta(X))$. If $\zeta<\kappa$, it follows that $\beta\in d^\kappa_\zeta(X)$, since $d_\zeta(d_\zeta(X))\subseteq d_\zeta(X)$ by \cite[Section 2]{MR3894041}.

Suppose $\kappa\leq\zeta$. Then $\omega<\beta\leq f^\kappa_\zeta(\beta)$ because $\beta\in D^\kappa(\zeta,\xi)$. Moreover, $\beta$ is regular by Remark \ref{remark_convention}. By the proof of Lemma \ref{lemma_zfc_coherence_of_canonical_functions}, there is a club $C$ in $\beta$ on which $f^\kappa_\zeta$ and $f^\beta_{f^\kappa_\zeta(\beta)}$ agree. Thus $d^\kappa_\zeta(X)\cap C\subseteq d^\beta_{f^\kappa_\zeta(\beta)}(X\cap\beta)$. The set $d^\kappa_\zeta(X)\cap C$ is $f^\kappa_\zeta(\beta)$-s-stationary in $\beta$ by Lemma \ref{lemma_basic_facts}(7), and so $d^\beta_{f^\kappa_\zeta(\beta)}(X\cap\beta)$ is $f^\kappa_\zeta(\beta)$-s-stationary in $\beta$. By Lemma \ref{lemma_diagonal_stat_many_stat_refl} applied at $\beta$, the set $X\cap\beta$ is $f^\kappa_\zeta(\beta)$-s-stationary in $\beta$, which means that $\beta\in d^\kappa_\zeta(X)$.
\end{proof}

%In the case where $\zeta=\xi$, we will need coherence among the clubs appearing in Lemma \ref{lemma_diagonal_transitivity}.

The next lemma will allow us to prove that $\NS^\xi_\kappa$ is a proper ideal when $\kappa$ is $\xi$-s-stationary and $\xi<\kappa^+$.

\begin{lemma}\label{lemma_generators}
Suppose $\kappa$ is a regular uncountable cardinal, $\zeta<\kappa^+$, $\kappa$ is $(\zeta+1)$-s-stationary in $\kappa$, and $\NS^\zeta_\kappa$ is an ideal on $\kappa$. If $S$ and $T$ are $\zeta$-s-stationary in $\kappa$ and $D$ is a club in $\kappa$, then $d^\kappa_\zeta(S)\cap d^\kappa_\zeta(T)\cap D$ is $\zeta$-s-stationary in $\kappa$.
\end{lemma}

\begin{proof}
If $\zeta<\kappa$, this is \cite[Propositions 2.4 and 2.5]{BrWe} (see Proposition \ref{proposition_equivstat}). So suppose $\kappa\leq\zeta<\kappa^+$. Let $\eta<\zeta$, let $D(\eta,\zeta)$ be the club given by Lemma \ref{lemma_diagonal_transitivity}, so that $d^\kappa_\zeta(d^\kappa_\eta(X))\cap D(\eta,\zeta)\subseteq d^\kappa_\eta(X)$ for all $X\subseteq\kappa$, and let $S',T'$ be $\eta$-s-stationary in $\kappa$. We must find an element of $d^\kappa_\zeta(S)\cap d^\kappa_\zeta(T)\cap D\cap d^\kappa_\eta(S')\cap d^\kappa_\eta(T')$. By Lemma \ref{lemma_basic_facts}(5) and (2), $\kappa\setminus(d^\kappa_\eta(S')\cap d^\kappa_\eta(T'))\in\NS^{\eta+1}_\kappa\subseteq\NS^\zeta_\kappa$, and the nonstationary set $\kappa\setminus(D\cap D(\eta,\zeta))$ is in $\NS^\zeta_\kappa$ by Lemma \ref{lemma_basic_facts}(3). As $\NS^\zeta_\kappa$ is an ideal,
\[\kappa\setminus(d^\kappa_\eta(S')\cap d^\kappa_\eta(T')\cap D\cap D(\eta,\zeta))\in\NS^\zeta_\kappa.\]
Since $S\notin\NS^\zeta_\kappa$, it follows that $S\cap d^\kappa_\eta(S')\cap d^\kappa_\eta(T')\cap D\cap D(\eta,\zeta)$ is $\zeta$-s-stationary in $\kappa$, and similarly for $T$ in place of $S$. Since $\kappa$ is $(\zeta+1)$-s-stationary in $\kappa$, there is a
\[\beta\in d^\kappa_\zeta\bigl(S\cap d^\kappa_\eta(S')\cap d^\kappa_\eta(T')\cap D\cap D(\eta,\zeta)\bigr)\cap d^\kappa_\zeta\bigl(T\cap d^\kappa_\eta(S')\cap d^\kappa_\eta(T')\cap D\cap D(\eta,\zeta)\bigr).\]
By monotonicity (Lemma \ref{lemma_basic_facts}(1)), $\beta\in d^\kappa_\zeta(S)\cap d^\kappa_\zeta(T)$. By Lemma \ref{lemma_basic_facts}(4), $\beta\in D\cap D(\eta,\zeta)$. Finally, by monotonicity and the choice of $D(\eta,\zeta)$,
\[\beta\in d^\kappa_\zeta(d^\kappa_\eta(S'))\cap D(\eta,\zeta)\subseteq d^\kappa_\eta(S'),\]
and similarly $\beta\in d^\kappa_\eta(T')$.
\end{proof}

The following theorem extends Theorem \ref{propideal} (\cite[Theorem 3.1]{MR3894041}) to all $\xi <\kappa^+$.

\begin{theorem}\label{theorem_diagonal_ideal}
Suppose $\kappa$ is a regular uncountable cardinal, $\xi<\kappa^+$ and $\kappa$ is $\xi$-s-stationary in $\kappa$. Then $\NS^\xi_\kappa$ is a proper ideal on $\kappa$.
\end{theorem}

\begin{proof}
If $\xi<\kappa$, this is Theorem \ref{propideal}. So suppose $\kappa\leq\xi<\kappa^+$. We prove the lemma by induction on $\xi$, assuming it holds for all smaller ordinals. Clearly $\kappa\notin\NS^\xi_\kappa$, and $\NS^\xi_\kappa$ is closed under subsets by Lemma \ref{lemma_basic_facts}(1), so we must show that it is closed under unions of two sets. Since $\kappa$ is $\eta$-s-stationary in $\kappa$ for every $\eta\leq\xi$ by Lemma \ref{lemma_basic_facts}(1), $\NS^\eta_\kappa$ is a proper ideal for all $\eta<\xi$. For ordinals $\eta\leq\eta'<\kappa^+$, let $D(\eta,\eta')$ be the club given by Lemma \ref{lemma_diagonal_transitivity}, so that $d^\kappa_{\eta'}(d^\kappa_\eta(Z))\cap D(\eta,\eta')\subseteq d^\kappa_\eta(Z)$ for all $Z\subseteq\kappa$.

Now let $X,Y\in\NS^\xi_\kappa$. Fix $\zeta_X<\xi$ and $\zeta_X$-s-stationary sets $S_X,T_X$ in $\kappa$ such that $X\cap d^\kappa_{\zeta_X}(S_X)\cap d^\kappa_{\zeta_X}(T_X)=\emptyset$, and similarly fix $\zeta_Y<\xi$ and $\zeta_Y$-s-stationary sets $S_Y,T_Y$ in $\kappa$ such that $Y\cap d^\kappa_{\zeta_Y}(S_Y)\cap d^\kappa_{\zeta_Y}(T_Y)=\emptyset$. Without loss of generality $\zeta_X\leq\zeta_Y$. Let $D=D(\zeta_X,\zeta_Y)\cap D(\zeta_Y,\zeta_Y)$.

We will show that the sets $d^\kappa_{\zeta_X}(S_X)\cap d^\kappa_{\zeta_X}(T_X)\cap D$ and $d^\kappa_{\zeta_Y}(S_Y)\cap d^\kappa_{\zeta_Y}(T_Y)\cap D$ are $\zeta_Y$-s-stationary in $\kappa$ and witness that $X\cup Y\in\NS_\kappa^\xi$. First, let us show that each of these sets is $\zeta_Y$-s-stationary in $\kappa$. For the second set, this is Lemma \ref{lemma_generators}, which applies since $\NS^{\zeta_Y}_\kappa$ is an ideal by the inductive hypothesis and $\kappa$ is $(\zeta_Y+1)$-s-stationary in $\kappa$ (as $\zeta_Y+1\leq\xi$). If $\zeta_X=\zeta_Y$, the same holds for the first set. If $\zeta_X<\zeta_Y$, then $\zeta_Y\geq1$, and by Lemma \ref{lemma_basic_facts}(5) and (2), $\kappa\setminus(d^\kappa_{\zeta_X}(S_X)\cap d^\kappa_{\zeta_X}(T_X))\in\NS^{\zeta_X+1}_\kappa\subseteq\NS^{\zeta_Y}_\kappa$. Also, $\kappa\setminus D\in\NS^{\zeta_Y}_\kappa$ by Lemma \ref{lemma_basic_facts}(3), since it is nonstationary. Since $\NS^{\zeta_Y}_\kappa$ is an ideal and $\kappa\notin\NS^{\zeta_Y}_\kappa$, it follows that $d^\kappa_{\zeta_X}(S_X)\cap d^\kappa_{\zeta_X}(T_X)\cap D\notin\NS^{\zeta_Y}_\kappa$.

Finally, we show that these two sets witness that $X\cup Y\in\NS_\kappa^\xi$. By Lemma \ref{lemma_basic_facts}(4), monotonicity (i.e., Lemma \ref{lemma_basic_facts}(1)) and the choice of $D$,
\begin{align*}
&d^\kappa_{\zeta_Y}\bigl(d^\kappa_{\zeta_X}(S_X)\cap d^\kappa_{\zeta_X}(T_X)\cap D\bigr)\cap d^\kappa_{\zeta_Y}\bigl(d^\kappa_{\zeta_Y}(S_Y)\cap d^\kappa_{\zeta_Y}(T_Y)\cap D\bigr)\\
&\qquad\subseteq D\cap d^\kappa_{\zeta_Y}(d^\kappa_{\zeta_X}(S_X))\cap d^\kappa_{\zeta_Y}(d^\kappa_{\zeta_X}(T_X))\cap d^\kappa_{\zeta_Y}(d^\kappa_{\zeta_Y}(S_Y))\cap d^\kappa_{\zeta_Y}(d^\kappa_{\zeta_Y}(T_Y))\\
&\qquad\subseteq d^\kappa_{\zeta_X}(S_X)\cap d^\kappa_{\zeta_X}(T_X)\cap d^\kappa_{\zeta_Y}(S_Y)\cap d^\kappa_{\zeta_Y}(T_Y).
\end{align*}
The last set is disjoint from $X\cup Y$. Since $\zeta_Y<\xi$, the pair $d^\kappa_{\zeta_X}(S_X)\cap d^\kappa_{\zeta_X}(T_X)\cap D$, $d^\kappa_{\zeta_Y}(S_Y)\cap d^\kappa_{\zeta_Y}(T_Y)\cap D$ of $\zeta_Y$-s-stationary sets in $\kappa$ witnesses that $X\cup Y\in\NS^\xi_\kappa$.
\end{proof}

The following lemma is the diagonal version of Lemma \ref{lemma2.12}. It shows that $\xi$-s-stationarity can be characterized using $\zeta$-clubs.

\begin{lemma}\label{lemma_club_characterization}
Suppose $\kappa$ is a regular uncountable cardinal, $1\leq\xi<\kappa^+$, and $\kappa$ is $\xi$-s-stationary in $\kappa$. Then for every $X\subseteq\kappa$ the following are equivalent.
\begin{enumerate}
    \item $X$ is $\xi$-s-stationary in $\kappa$.
    \item For every $\zeta<\xi$, $X$ meets every $\zeta$-club in $\kappa$.
\end{enumerate}
\end{lemma}

\begin{proof}
It follows easily from the definitions that (1) implies (2). Suppose (2) holds. To show that $X$ is $\xi$-s-stationary in $\kappa$, let $\zeta<\xi$, and let $S,T$ be $\zeta$-s-stationary in $\kappa$. We must find an element of $X\cap d^\kappa_\zeta(S)\cap d^\kappa_\zeta(T)$. Let $D(\zeta,\zeta)$ be the club given by Lemma \ref{lemma_diagonal_transitivity}, so that $d^\kappa_\zeta(d^\kappa_\zeta(Z))\cap D(\zeta,\zeta)\subseteq d^\kappa_\zeta(Z)$ for all $Z\subseteq\kappa$. We show that
\[d^\kappa_\zeta(S)\cap d^\kappa_\zeta(T)\cap D(\zeta,\zeta)\]
is a $\zeta$-club in $\kappa$. It is $\zeta$-s-stationary in $\kappa$ by Lemma \ref{lemma_generators}, which applies since $\kappa$ is $(\zeta+1)$-s-stationary in $\kappa$ (as $\zeta+1\leq\xi$) and $\NS^\zeta_\kappa$ is an ideal by Theorem \ref{theorem_diagonal_ideal}. For closure, by Lemma \ref{lemma_basic_facts}(4), monotonicity and the choice of $D(\zeta,\zeta)$,
\begin{align*}
d^\kappa_\zeta\bigl(d^\kappa_\zeta(S)\cap d^\kappa_\zeta(T)\cap D(\zeta,\zeta)\bigr) &\subseteq D(\zeta,\zeta)\cap d^\kappa_\zeta(d^\kappa_\zeta(S))\cap d^\kappa_\zeta(d^\kappa_\zeta(T))\\
    &\subseteq d^\kappa_\zeta(S)\cap d^\kappa_\zeta(T)\cap D(\zeta,\zeta).
\end{align*}
By (3), $X$ meets $d^\kappa_\zeta(S)\cap d^\kappa_\zeta(T)\cap D(\zeta,\zeta)$, which gives the required element of $X\cap d^\kappa_\zeta(S)\cap d^\kappa_\zeta(T)$.
\end{proof}

%In Section \ref{section_existence_diagonal_hypersquares} we will prove Theorem \ref{theorem_diagonal_squares}, which asserts the existence, in $L$, of diagonal hypersquares at certain cardinals.

\subsection{Diagonal indescribability}
\label{section_diagonal_indescribability}

The second author extended in \cite{MR4693983} the notion of a $\Pi^1_\xi$-indescribable cardinal $\kappa$, given in \cite{MR3894041} for $\xi <\kappa$ (Definition \ref{definition_indescribability} above), to any $\xi <\kappa^+$. Let us recall next the definition. Recall that a formula is said to be \emph{$\Pi^1_\xi$ over $V_\kappa$} if it is $\Pi^1_\xi$ with first-order parameters in $V_\kappa$ and second-order parameters being subsets of $V_\kappa$.

\begin{definition}[\cite{MR4693983}]
For an infinite cardinal $\kappa$ and $\alpha <\kappa$ we define $\varphi |^\kappa_\alpha$ for $\Pi^1_\xi$ and $\Sigma^1_\xi$ formulas over $V_\kappa$, with $\xi<\kappa^+$, with only finitely many free second-order variables and second-order parameters, by simultaneous recursion on $\xi$ as follows:
If $\xi <\kappa$  and $$\varphi(X_0,\ldots ,X_k, A_0,\ldots ,A_\ell)$$
is a $\Pi^1_\xi$ $(\Sigma^1_\xi)$ formula over $V_\kappa$, where $X_0,\ldots ,X_k$ are the second-order free variables and $A_0,\ldots ,A_\ell$ are second-order parameters (i.e., subsets of $V_\kappa$), then we define $\varphi |^\kappa_\alpha$ as the formula
$$\varphi(X_0,\ldots ,X_k, A_0\cap V_\alpha,\ldots ,A_\ell \cap V_\alpha).$$
That is, when $\xi<\kappa$, the formula $\varphi|^\kappa_\alpha$ is just $\varphi$ with its second-order parameters restricted to $V_\alpha$.
If $\xi=\zeta+1 \in \kappa^+\setminus \kappa$ is a successor ordinal and
$$\varphi=\forall X_{k_1}\cdots\forall X_{k_m}\psi$$
is $\Pi^1_\xi$ over $V_\kappa$, where $\psi$ is $\Sigma^1_\zeta$ over $V_\kappa$, then we define $\varphi |^\kappa_\alpha$ as the formula
$$\forall X_{k_1}\cdots\forall X_{k_m}(\psi|^\kappa_\alpha)$$
whenever $\psi|^\kappa_\alpha$ is defined, and we leave $\varphi|^\kappa_\alpha$ undefined otherwise. Similarly, if $\varphi=\exists X_{k_1}\cdots\exists X_{k_m}\psi$ is $\Sigma^1_\xi$ over $V_\kappa$, where $\psi$ is $\Pi^1_\zeta$ over $V_\kappa$, then $\varphi|^\kappa_\alpha$ is the formula $\exists X_{k_1}\cdots\exists X_{k_m}(\psi|^\kappa_\alpha)$ whenever $\psi|^\kappa_\alpha$ is defined.
If $\xi \in \kappa^+\setminus \kappa$ is a limit ordinal, and
$$\varphi = \bigwedge_{\zeta <\xi}\varphi_\zeta$$
is $\Pi^1_\xi$ over $V_\kappa$, then we define $\varphi |^\kappa_\alpha$ as the formula
$$\bigwedge_{\zeta <f^\kappa_\xi (\alpha)}\varphi_{(\pi^\kappa_{\xi,\alpha})^{-1}(\zeta)}|^\kappa_\alpha$$
 whenever $\varphi_{(\pi^\kappa_{\xi,\alpha})^{-1}(\zeta)}|^\kappa_\alpha$ is a $\Pi^1_\zeta$ formula over $V_\alpha$, for every  $\zeta <f^\kappa_\xi (\alpha)$. We leave $\varphi |^\kappa_\alpha$ undefined otherwise. (The functions $\pi^\kappa_{\xi ,\alpha}$ and $f^\kappa_\xi$ are given as in definition \ref{defcanonical}.) Similarly, if $\varphi=\bigvee_{\zeta<\xi}\varphi_\zeta$ is $\Sigma^1_\xi$ over $V_\kappa$, then $\varphi|^\kappa_\alpha$ is the formula $\bigvee_{\zeta <f^\kappa_\xi (\alpha)}\varphi_{(\pi^\kappa_{\xi,\alpha})^{-1}(\zeta)}|^\kappa_\alpha$ whenever $\varphi_{(\pi^\kappa_{\xi,\alpha})^{-1}(\zeta)}|^\kappa_\alpha$ is a $\Sigma^1_\zeta$ formula over $V_\alpha$, for every  $\zeta <f^\kappa_\xi (\alpha)$, and $\varphi|^\kappa_\alpha$ is undefined otherwise.
\end{definition}

\begin{remark}
 Although the functions $f^\kappa_\xi$ and  $\pi^\kappa_{\xi,\alpha}$ depend on the choice of the bijections $b_{\kappa ,\xi}$  from \ref{defcanonical}, as shown in \cite[Section 3]{MR4693983} the definition of the formulas $\varphi |^\kappa_\alpha$  given above is independent of the choice of the functions $b_{\kappa ,\xi}$, modulo the non-stationary ideal. Moreover, as shown in \cite{MR4594301} (see \cite[3.8]{MR4693983}), if $\kappa$ is weakly Mahlo, then there is a club subset of $\kappa$ such that $\varphi|^\kappa_\alpha$ is defined for every regular cardinal $\alpha$ in the club. See also Remark \ref{canonical_functions_L} and Lemma \ref{lemma_collapse_equals_restriction} below.
\end{remark}

The following definition extends the notion of a $\Pi^1_\xi$-indescribable cardinal $\kappa$ for $\xi <\kappa$ (Definition \ref{definition_indescribability} above), to all $\xi <\kappa^+$. It is easily seen that the two definitions are equivalent when $\xi <\kappa$.

\begin{definition}\cite[3.9]{MR4693983}
A cardinal  $\kappa$ is \emph{$\Pi^1_\xi$-indescribable}, for $\xi <\kappa^+$, if for  every $\Pi^1_\xi$ sentence   
$\varphi$ over $V_\kappa$ (with only finitely many second-order parameters), if  $$\langle V_{\kappa},\in\rangle\models \varphi $$
then there is some $\alpha <\kappa$ such that $\varphi |^\kappa_\alpha$ is defined and $$\langle V_{\alpha},\in  \rangle\models \varphi |^\kappa_\alpha .$$
\end{definition}

\begin{remark}
\label{rem_indesc}
In the sequel we shall be considering $\Pi^1_\xi$-indescribable cardinals in $L$. In that situation, i.e., when we assume  $V=L$, we will assume that the definition of $\Pi^1_\xi$-indescribable cardinal is given as follows:
 $\kappa$ is \emph{$\Pi^1_\xi$-indescribable}  if for  every $\Pi^1_\xi$ sentence   
$\varphi$ over $L_\kappa$ (with only finitely many second-order parameters), if  $$\langle L_{\kappa},\in\rangle\models \varphi $$
then there is some $\alpha <\kappa$ such that $\varphi |^\kappa_\alpha$ is defined and $$\langle L_{\alpha},\in  \rangle\models \varphi |^\kappa_\alpha .$$
Note  that if $\kappa$ is an inaccessible cardinal, then  there are club many $\alpha <\kappa$ such that $V_\alpha =L_\alpha$. Thus, since a cardinal $\kappa$ is inaccessible iff it is $\Pi^1_0$-indescribable,  the two definitions are equivalent. 
\end{remark}

\begin{definition}
A cardinal $\kappa$ is \emph{weakly $\Pi^1_\xi$-indescribable}, for $\xi<\kappa^+$,  if for every $\Pi^1_\xi$-sentence $\varphi$ over $\kappa$ (so it may  contain finitely many second-order parameters $A_i\subseteq\kappa$), if $\langle \kappa,\in\rangle\models\varphi$ then there is some $\alpha <\kappa$ such that $\langle \alpha,\in\rangle \models\varphi\res^\kappa_\alpha$.
\end{definition}

\begin{proposition}
\label{weakindesc}
 $(V=L)$ For every $\xi$, an infinite  cardinal  is $\Pi^1_\xi$-indescribable iff   it is weakly $\Pi^1_\xi$-indescribable.
\end{proposition}

\begin{proof}
If   $\kappa$ is an infinite cardinal, then $| L_\kappa |=\kappa$. So there exists $A\subseteq \kappa$ such that for every $\Pi^1_\xi$ sentence $\varphi$ over $L_\kappa$, there is a $\Pi^1_\xi$ sentence $\varphi^\ast$ over $\kappa$, with $A$ as an additional second-order parameter, such that
$$\langle L_\kappa , \in \rangle \models \varphi \quad \mbox{ iff }\quad \langle \kappa , \in\rangle\models \varphi^\ast.$$
\end{proof}

The following proposition extends Proposition \ref{indesc_implies_hyperstat} to the diagonal case, and is proved in \cite[Proposition 6.18]{MR4693983}.

\begin{proposition}
\label{indesc_implies_hyperstat_diagonal}
    Suppose $\kappa$ is a cardinal and $\xi<\kappa^+$. If $S$ is $\Pi^1_\xi$-indescribable in $\kappa$ then it is $(\xi+1)$-s-stationary.
\end{proposition}

%\begin{proof}
%It is enough to show, by induction on $\zeta \leq \xi$,  that the $\zeta$-s-stationarity in $\kappa$ of a set $S\subseteq\kappa$ is expressible by a $\Pi^1_\zeta$-sentence in the structure $(V_\kappa,\in,S, B )$, where $B$ is a subset of $V_\kappa$ that codes a sequence $\langle b_{\kappa, \zeta}:\kappa < \zeta \leq \xi \rangle$ of bijections $b_{\kappa,\zeta}:\kappa \to \zeta$.    
%\end{proof}

\subsection{Diagonal traces, filtrations, and canonical functions in $L$}
\label{section_diagonal_traces_filtrations}

Let us extend the notions of $\Pi^1_\xi$-trace and filtration (see Section \ref{section_traces_filtrations} or \cite[Section 3.1]{BrWe}) to the diagonal setting. 

%Thus we will define the notions of $\xi$-trace and $\xi$-filtration, generalizing those given in  \cite[Section 3.1]{BrWe}, and using a similar notation.

\begin{definition}($V=L$) \label{definition_xi_trace}
Suppose $\alpha$ is a regular cardinal, $\nu>\alpha$ is a limit ordinal, and $p\in L_\nu^{<\omega}$. Given $\xi<\alpha^+$, $\xi <\nu$, the \emph{$\xi$-trace of $L_\nu,p$ on $\alpha$}, denoted by $\trace_\xi(L_\nu,p,\alpha)$, is defined in two cases as follows:
\begin{enumerate}
    \item If $\xi<\alpha$ then $\trace_\xi(L_\nu,p,\alpha)$ is the set of $\beta<\alpha$ such that 
    \[L_\nu\{p\cup\beta\cup\{\alpha\}\}\cap\alpha=\beta.\]
Thus, in this case the $\xi$-trace is just the  \emph{trace}, i.e., it does not depend on $\xi$.
    \item If $\alpha\leq\xi<\alpha^+$ then $\trace_\xi(L_\nu,p,\alpha)$ is the set of $\beta<\alpha$ such that 
    \[L_\nu\{p\cup F^\alpha_\xi(\beta)\cup\beta\cup\{\alpha,\xi\}\} \cap\xi =F^\alpha_\xi(\beta).\]
\end{enumerate}
For notational convenience later on, let
\[X^\xi_\beta(L_\nu,p,\alpha)=\begin{cases}
L_\nu\{p\cup\beta\cup\{\alpha\}\} & \text{if $\xi<\alpha$}\\
L_\nu\{p\cup F^\alpha_\xi(\beta)\cup\beta\cup\{\alpha,\xi\}\} & \text{if $\xi\geq\alpha$},
\end{cases}
\]
for $\beta<\alpha$. The \emph{$\xi$-filtration of $L_\nu,p$ on $\alpha$} is the sequence
\[\<X^\xi_\beta(L_\nu,p,\alpha)\st\beta\in\trace_\xi(L_\nu,p,\alpha)\>.\]
Note that, again, in the case $\xi <\alpha$, the $\xi$-filtration does not depend on $\xi$.
\end{definition}

\begin{remark}\label{remark_def_xi_trace}
Let us make a few simple observations under the assumptions of Definition \ref{definition_xi_trace} and that $\alpha$ is a regular uncountable cardinal.
\begin{enumerate}
\item For $\beta<\alpha$ the set $X_\beta^\xi(L_\nu,p,\alpha)$ is an elementary substructure of $L_\nu$  of cardinality less than $\alpha$.
\item For all $\xi<\alpha^+$ the set $\trace_\xi(L_\nu,p,\alpha)$ is a club subset of $\alpha$. This follows from standard closing off arguments using the fact that $F^\alpha_\xi$ is $\subseteq$-increasing and continuous, and therefore
\[\vec{X}=\<X^\xi_\beta(L_\nu,p,\alpha)\st \beta<\alpha\>\]
is a $\subseteq$-increasing continuous chain of elementary submodels of $L_\nu$. 
%Alternatively, the fact that $\trace_\xi(L_\nu,p,\alpha)$ contains a club subset of $\alpha$, which is all that is really needed, can be established quite easily using generic ultrapowers as in \cite[Section 2]{MR4693983} and \cite{MR4594301}.
%\item Hence, for every $\xi<\alpha$, our definition of $\trace_\xi(L_\nu,p,\alpha)$ agrees with the definition of $\trace(L_\nu,p,\alpha)$ in Brickhill and Welch \cite{BrWe} on a club subset of $\alpha$.
\item Suppose $\xi<\alpha$. For $\beta\in\trace_\xi(L_\nu,p,\alpha)\setminus(\xi+1)$, if $\pi_\beta:X^\xi_\beta(L_\nu,p,\alpha)\to L_{\nu_\beta}$ is the transitive collapse, then 
\begin{itemize}
\item $\pi_\beta \restriction \beta$ is the identity,
    \item $\pi_\beta(\alpha)=\beta$,
    \item $\xi<\beta$ and $\pi_\beta(\xi)=\xi$.
\end{itemize}
\item Suppose $\alpha\leq\xi<\alpha^+$. Then there is a club $C$ in $\alpha$ such that for all $\beta\in C\cap\trace_\xi(L_\nu,p,\alpha)$, if $\pi_\beta:X^\xi_\beta(L_\nu,p,\alpha)\to L_{\nu_\beta}$ is the transitive collapse, then 
\begin{itemize}
\item $\pi_\beta \restriction \beta$ is the identity,
    \item $\pi_\beta(\alpha)=\beta$,
    \item $\pi_\beta\restrict\xi$ is equal to the transitive collapse $\pi^\alpha_{\xi,\beta}$ of $F^\alpha_\xi(\beta)$, and so
    \item $\pi_\beta(\xi)=f^\alpha_\xi(\beta)$.
\end{itemize}

\end{enumerate}
\end{remark}

\begin{remark}
\label{canonical_functions_L}
In the sequel, whenever we assume $V=L$ we also implicitly assume that the canonical functions $f^\kappa_\xi$ and the canonical reflection functions $F^\kappa_\xi$, for $\xi <\kappa^+$, are taken to be the $<_L$-least ones, namely those obtained from the $<_L$-least bijections $b_{\kappa ,\xi}:\kappa \to \xi$.    
\end{remark}

Let us prove next a couple of propositions for later use. 
The first one will be useful in the proof of Lemma \ref{lemma_coherence_of_diagonal_pi1xi_traces} below (cf.~\cite[Proposition 2.11]{MR4693983}).

\begin{proposition}\label{lemma_trans_col_of_refl_is_refl} Assume $V=L$.
Suppose $\alpha$ is regular and $\xi<\alpha^+$. 
%For each $\beta<\alpha$ let $\pi^\alpha_{\xi,\beta}:F^\alpha_\xi(\beta)\to f^\alpha_\xi(\beta)$
%be the transitive collapse of $F^\alpha_\xi(\beta)$. 
Then there is a club $C^\alpha_\xi\subseteq\alpha$ such that for all regular uncountable $\beta\in C^\alpha_\xi$ we have $(\pi^\alpha_{\xi,\beta}\circ F^\alpha_\xi)\restrict\beta=F^\beta_{f^\alpha_\xi(\beta)}$.
%the set \[D^\beta_\xi=\{\beta<\beta \st \pi^\alpha_{\xi,\beta}[F^\alpha_\xi(\beta)]=F^\beta_{f^\alpha_\xi(\beta)}(\beta)\}\] is in the club filter on $\beta$. 
\end{proposition}

\begin{proof}
Pick a limit ordinal $\nu$ such that $\alpha, \xi ,F^\alpha_\xi \in L_\nu$. Then the trace \[\trace_\xi(L_\nu,\{F^\alpha_\xi\},\alpha)=\{\beta<\alpha\st L_{\nu}\{\{F^\alpha_\xi\}\cup F^\alpha_\xi(\beta)\cup \beta \cup \{\alpha,\xi\}\}\cap\xi=F^\alpha_\xi(\beta)\}\]
is club in $\alpha$. Let $C$ be a club subset of $\alpha$ as in Remark \ref{remark_def_xi_trace}(4). Suppose $\beta\in C^\alpha_\xi:=  \trace_\xi(L_\nu,\{F^\alpha_\xi\},\alpha)\cap C$ is regular and uncountable. Then $\pi(\alpha)=\beta$ and $\pi(\xi)=\pi^\alpha_{\xi,\beta}(F^\alpha_\xi(\beta))=f^\alpha_\xi(\beta)$. Thus, since the canonical reflection functions are uniquely defined  (Remark \ref{canonical_functions_L}), by elementarity, $\pi(F^\alpha_\xi)$ is the $f^\alpha_\xi(\beta)$-th canonical reflection function at $\beta$, and hence \[(\pi\circ F^\alpha_\xi)\restrict\beta=\pi(F^\alpha_\xi)=F^\beta_{f^\alpha_\xi(\beta)}.\]
\end{proof}

The next proposition will be used in the proof of Claim \ref{Main_Claim} below  (cf.~\cite[Section 5]{MR1077260}, \cite[Corollary 2.12]{MR4693983} or \cite[Lemma 3.9]{MR763898}).

\begin{proposition}\label{corollary_crazy}
Assume $V=L$. 
Suppose $\alpha$ is regular and $\xi<\alpha^+$. Then there is a club $C^\alpha_\xi\subseteq\alpha$ such that for all regular uncountable $\beta\in C^\alpha_\xi$ we have $f^\alpha_\xi\restrict\beta=f^\beta_{f^\alpha_\xi(\beta)}$.
\end{proposition}

\begin{proof}
Pick a limit ordinal $\nu$ such that $\alpha, \xi ,f^\alpha_\xi \in L_\nu$. Then the trace \[\trace_\xi(L_\nu,\{f^\alpha_\xi\},\alpha)=\{\beta<\alpha\st L_{\nu}\{\{f^\alpha_\xi\}\cup F^\alpha_\xi(\beta)\cup \beta \cup \{\alpha,\xi\}\}\cap\xi=F^\alpha_\xi(\beta)\}\]
is club in $\alpha$. Let $C$ be a club in $\alpha$ as in Remark \ref{remark_def_xi_trace}(4). Suppose $\beta\in C^\alpha_\xi\cap \trace_\xi(L_\nu,\{f^\alpha_\xi\},\alpha)$ is regular and uncountable, then $\pi(\alpha)=\beta$ and $\pi(\xi)=\pi^\alpha_{\xi,\beta}(F^\alpha_\xi(\beta))=f^\alpha_\xi(\beta)$. Thus, since the canonical functions are uniquely defined  (Remark \ref{canonical_functions_L}), by elementarity, $\pi(f^\alpha_\xi)$ is the $f^\alpha_\xi(\beta)$-th canonical function at $\beta$, and hence 
\[f^\alpha_\xi\restrict\beta=\pi(f^\alpha_\xi)=f^\beta_{f^\alpha_\xi(\beta)}.\]
\end{proof}

\subsection{Coherence of diagonal traces}
\label{section_coherence_diagonal_traces}

We shall need to keep track of $\Pi^1_\xi$ formulas that appear in a given $\xi$-filtration when we take transitive collapses. Since the formulas contain only  finitely many free second-order variables, we shall always assume that all the variables appearing in the formula belong to a preset countable collection of such variables, which always collapse to themselves. We also may, and shall, assume that all the logical symbols collapse to themselves. We shall see next that for club-many elements in the $\xi$-trace the formulas collapse nicely.

\begin{lemma}($V=L$) \label{lemma_collapse_equals_restriction}
Suppose $\alpha$ is a regular cardinal, $\nu>\alpha$ is a limit,  and $p\in L_\nu^{<\omega}$. Then, for all $\xi<\alpha^+$ with $\xi <\nu$,  there is a club $C^\nu_{\alpha,\xi}$ in $\alpha$ such that for every $\Pi^1_\xi$ $(\Sigma^1_\xi)$ formula $\varphi$ over $\alpha$ with only finitely many free second-order variables and second-order parameters, and  every   $\beta\in C^\nu_{\alpha,\xi}\cap \trace_\xi(L_\nu,p,\alpha)$ with $\varphi\in X^\xi_\beta(L_\nu,p,\alpha)$, if $\pi_\beta:X^\xi_\beta(L_\nu,p,\alpha)\to L_{\nu_\beta}$ is the transitive collapse, then
\[\pi_\beta(\varphi)=\varphi\res^\alpha_\beta\]
and $\varphi\res^\alpha_\beta$ is a $\Pi^1_{f^\alpha_\xi(\beta)}$ $(\Sigma^1_{f^\alpha_\xi(\beta)})$ formula over $\beta$. 
\end{lemma}

\begin{proof}
Since the proof for $\Sigma^1_\xi$ formulas is similar, we only give the proof for $\Pi^1_\xi$ formulas. As we work in $L$, we may assume all first-order parameters appearing in a given formula are ordinals.
Let $D^\nu_{\alpha,\xi}$ be the set of $\beta<\alpha$ such that all first-order parameters of all $\Pi^1_\xi$ formulas $\varphi \in X^\xi_\beta(L_\nu,p,\alpha)$ are less than $\beta$. A straightforward closing off argument shows that $D^\nu_{\alpha,\xi}$ is club in $\alpha$.

Suppose $\xi<\alpha$ and let $C^\nu_{\alpha,\xi}=D^\nu_{\alpha,\xi}\setminus(\xi+1)$. Let  
\[\varphi(X_0,\ldots,X_m,A_0,\ldots,A_{n})\]
be a $\Pi^1_\xi$ formula over $\alpha$ with all second-order variables and parameters displayed. Suppose $\beta \in C^\nu_{\alpha,\xi} \cap \trace_\xi(L_\nu,p,\alpha)$  with $\varphi\in X^\xi_\beta(L_\nu,p,\alpha)$. Since $\pi_\beta (\alpha)=\beta$, $\pi_\beta \restriction \beta$ is the identity,  and $\pi_\beta (\xi)=\xi$ (Remark \ref{remark_def_xi_trace}(3)), it follows by elementarity, and the fact that the first-order parameters of $\varphi$ are less than $\beta$, that $\pi_\beta(\varphi)$ is a $\Pi^1_\xi$  formula over $\beta$ and moreover
\begin{align*}
\pi_\beta(\varphi(X_0,\ldots,X_m,A_0,\ldots,A_{n}))&=\varphi(X_0,\ldots,X_m,A_0\cap\beta,\ldots,A_n\cap\beta)\\
&=\varphi(X_0,\ldots,X_m,A_0,\ldots,A_{n})\res^\alpha_\beta
\end{align*}
where the last equality is just the definition of $\varphi\res^\alpha_\beta$.

Next, suppose $\xi\in\alpha^+\setminus\alpha$ is a limit ordinal, and the result holds for $\zeta<\xi$. Let $C\subseteq \alpha$ be a club as Remark \ref{remark_def_xi_trace}(4). By normality of the club filter on $\alpha$, there is a club
\begin{align}
C^\nu_{\alpha,\xi}\subseteq\{\beta<\alpha\st \beta\in\bigcap_{\eta\in F^\alpha_\xi(\beta)}C^\nu_{\alpha,\eta}\}\cap D^\nu_{\alpha,\xi}\cap C.\label{equation_diagonal_for_collapse_vs_restriction}
\end{align}
Let  $\varphi=\bigwedge_{\zeta<\xi}\varphi_\zeta$ be  a $\Pi^1_\xi$ formula over $\alpha$. Suppose $\beta\in C^\nu_{\alpha,\xi}\cap \trace_\xi(L_\nu,p,\alpha)$  with $\varphi\in X^\xi_\beta(L_\nu,p,\alpha)$. Then  the transitive collapse $\pi_\beta:X^\xi_\beta(L_\nu,p,\alpha)\to L_{\nu_\beta}$ satisfies $\pi_\beta(\alpha)=\beta$, $\pi_\beta\restrict\xi=\pi^\alpha_{\xi,\beta}$ where $\pi^\alpha_{\xi,\beta}:F^\alpha_\xi(\beta)\to f^\alpha_\xi(\beta)$ is the transitive collapse of $F^\alpha_\xi(\beta)$, and $\pi_\beta(\xi)=f^\alpha_\xi(\beta)$ (see Remark \ref{remark_def_xi_trace}(4)). Thus, by elementarity, and the fact that the first-order parameters of $\varphi$ are less than $\beta$, $\pi_\beta(\varphi)$ is a $\Pi^1_{f^\alpha_\xi(\beta)}$ formula over $\beta$ in $L_{\nu_\beta}$, and 
\[\pi_\beta(\varphi)=\bigwedge_{\gamma<f^\alpha_\xi(\beta)}\psi_\gamma\] 
where each $\psi_\gamma$ is a $\Pi^1_\gamma$ formula over $\beta$. 

For each $\gamma<f^\alpha_\xi(\beta)$,  $\psi_\gamma$ is the $\gamma$-th formula in $\pi_\beta(\varphi)$, and so $\pi_\beta^{-1}(\psi_\gamma)$ is the $\eta$-th formula in $\varphi$, where $\eta=(\pi^\alpha_{\xi,\beta})^{-1}(\gamma)$. In other words, $\pi_\beta^{-1}(\psi_\gamma)=\varphi_{(\pi^\alpha_{\xi,\beta})^{-1}(\gamma)}$. But since $\eta\in F^\alpha_\xi(\beta)$ and $\beta\in C^\nu_{\alpha,\xi}$, it follows from (\ref{equation_diagonal_for_collapse_vs_restriction}) that $\beta\in C^\nu_{\alpha,\eta}$ and hence
\[\psi_\gamma=\pi_\beta(\pi_\beta^{-1}(\psi_\gamma))=\varphi_{(\pi^\alpha_{\xi,\beta})^{-1}(\gamma)}\res^\alpha_\beta.\]
Therefore we conclude that
\[\pi_\beta(\varphi)=\bigwedge_{\gamma<f^\alpha_\xi(\beta)}\psi_\gamma=\bigwedge_{\zeta<f^\alpha_\xi(\beta)}(\varphi_{(\pi^\alpha_{\xi,\beta})^{-1}(\zeta)}\res^\alpha_\beta)=\varphi\res^\alpha_\beta.\]

\smallskip
Finally, suppose $\xi\in \alpha^+ \setminus \alpha$ is a successor ordinal, $\xi =\zeta+1$. Then let $C^\nu_{\alpha,\xi}=C^\nu_{\alpha,\zeta}$. Let $\varphi=\forall X\psi(X,X_0,\ldots ,X_m, A_0,\ldots,A_{n})$ be a $\Pi^1_\xi$ formula  over $\alpha$ where $\psi$ is  $\Sigma^1_\zeta$. Suppose $\beta\in C^\nu_{\alpha,\xi}\cap \trace_\xi(L_\nu,p,\alpha)$  with $\varphi\in X^\xi_\beta(L_\nu,p,\alpha)$. Then since $\pi_\beta(\alpha)=\beta$ and $\pi_\beta \restriction \beta$ is the identity, we have
\begin{align*}
\pi_\beta(\varphi)&=\forall X  \pi_\beta(\psi(X,X_0,\ldots , X_m, A_0,\ldots,A_{n}))\\
	&=\forall X \psi(X,X_0,\ldots ,X_m, A_0\cap \beta,\ldots,A_{n}\cap \beta)\\
	&=\varphi\res^\alpha_\beta
\end{align*}
where the last equality holds by the definition of $\varphi\res^\alpha_\beta$.
\end{proof}

Recall (cf.~Definition \ref{defcorrect}) that for any ordinals $\alpha <\nu$ and a set $F$ of $\Pi^1_\zeta$ formulas, some $\zeta$, with $F\subseteq L_\nu$, the model  $\langle L_\nu ,\in\rangle$ is said to be \emph{$F$-correct at $\alpha$} if for every formula $\varphi( X_0,\ldots ,X_k)$ in $F$ with all free variables displayed, and all subsets $A_0,\ldots ,A_k$ of $\alpha$ that belong to $L_\nu$,
$$\langle \alpha ,\in\rangle \models \varphi(A_0,\ldots ,A_k)$$
if and only if
$$\langle L_\nu ,\in \rangle \models ``\langle \alpha ,\in\rangle \models \varphi(A_0,\ldots ,A_k)".$$

\medskip
We shall consider $\xi$-filtrations whose elements $X^\xi_\alpha (L_\nu, p, \alpha)$ transitively collapse to some $L_{\nu_\alpha}$ that is $\Pi^1_{f^\kappa_\xi(\alpha)}\cap L_{\nu_\alpha}$-correct at $\alpha$. The following definition extends the one given in \cite[3.7]{BrWe} for the case $\xi <\kappa$ to the case $\xi <\kappa^+$.

\begin{definition} ($V=L$)
For a regular cardinal $\kappa$, a limit ordinal $\nu>\kappa$, $p\in L_\nu^{<\omega}$, and $\xi<\kappa^+$ with $\xi <\nu$, we define the \emph{$\Pi^1_\xi$-trace of $L_\nu,p$ on $\kappa$} to be the set $\trace^\xi(L_\nu,p,\kappa)$ consisting of all $\alpha\in \trace_\xi(L_\nu,p,\kappa)$ such that if $\pi_\alpha:X^\xi_\alpha(L_\nu,p,\kappa)\to L_{\nu_\alpha}$ is the transitive collapse, then $L_{\nu_\alpha}$ is $\Pi^1_{f^\kappa_\xi(\alpha)}\cap L_{\nu_\alpha}$-correct at $\alpha$. The \emph{$\Pi^1_\xi$-filtration of $L_\nu,p$ on $\kappa$} is the sequence $\<X^\xi_\alpha(L_\nu,p,\kappa)\st \alpha \in \trace^\xi(L_\nu,p,\kappa)\>$.
\end{definition}

The following lemma shows that $\Pi^1_\xi$-traces are coherent modulo a club. The proof for the case $\xi <\alpha$ is simpler and is given in \cite[Lemma 3.8]{BrWe}. Indeed, when $\xi <\alpha$, in item (2) below  there is a full inclusion of the $\Pi^1_\xi$-traces above the ordinal $\beta_0$, i.e., $\trace^\xi(L_\nu,p,\alpha)\setminus \beta_0 \subseteq \trace^\xi(L_\mu,q,\alpha)$.

\begin{lemma}\label{lemma_basic_properties_of_diagonal_xi_trace}
\textup{($V=L$)} Suppose $\alpha$ is a regular cardinal, $\xi<\alpha^+$, $\mu<\nu$ are limit ordinals greater than $\xi$, $p\in L_\nu^{<\omega}$, $q\in L_\mu^{<\omega}$, and $L_\nu=L_\nu\{p \cup \alpha \cup (\xi+1)\}$. Then, 
\begin{enumerate}
\item There is an ordinal $\beta_0<\alpha$ such that  $X_\beta^\xi(L_\mu,q,\alpha)\subseteq X_\beta^\xi(L_\nu,p,\alpha)$ for all $\beta \geq \beta_0$, and
\[\trace_\xi(L_\nu,p,\alpha)\setminus \beta_0\subseteq \trace_\xi(L_\mu,q,\alpha).\]
\item If, in addition, $L_\nu$ and $L_\mu$ are $\Pi^1_\xi$-correct at $\alpha$, then there is a club $D$ in $\alpha$ such that
\[D\cap \trace^\xi(L_\nu,p,\alpha)\subseteq \trace^\xi(L_\mu,q,\alpha).\]
\end{enumerate}
\end{lemma}

\begin{proof}
From the assumption that $L_\nu=L_\nu\{p\cup \alpha \cup (\xi+1)\}$, it follows that
\[L_\nu=\bigcup_{\beta<\alpha}L_\nu\{p\cup F^\alpha_\xi(\beta)\cup\{\alpha , \xi\}\}\]
and hence we can choose $\beta_0$ such that $L_\mu,q\in L_\nu\{p\cup F^\alpha_\xi(\beta_0)\cup\{\alpha , \xi\}\}$.  Now let $\beta \geq \beta_0$ and suppose $$a\in X^\xi_\beta (L_\mu , q, \alpha)=L_\mu\{q\cup F^\alpha_\xi(\beta)\cup\beta \cup \{\alpha ,\xi\}\}.$$ Then, for some first-order formula $\varphi(x,x_1,\ldots,x_n)$ and parameters $a_1,\ldots,a_n \in q\cup F^\alpha_\xi(\beta)\cup \beta \cup\{\alpha , \xi\}$, $a$ is the unique element of $L_\mu$ such that $L_\mu\models \varphi(a,a_1,\ldots,a_n)$. Let $\varphi^{L_\mu}(x,a_1,\ldots,a_n)$ be the relativization of $\varphi(x,a_1,\ldots,a_n)$ to $L_\mu$. Then, it follows that $a$ is the unique element of $L_\nu$ such that $L_\nu\models a\in L_\mu\land \varphi^{L_\mu}(a,a_1,\ldots,a_n)$. Thus, by Lemma \ref{lemma_skolem_hull}, we have 
\[a\in L_\nu\{q\cup F^\alpha_\xi(\beta)\cup \beta \cup\{\alpha,\xi\}\cup\{L_\mu\}\}.\]
But since $\beta\geq\beta_0$ we have $L_\mu,q\in L_\nu\{p\cup F^\alpha_\xi(\beta_0)\cup\{\xi\}\}$, which implies 
\[L_\nu\{q\cup F^\alpha_\xi(\beta)\cup \beta \cup\{\alpha,\xi\}\cup\{L_\mu\}\}\subseteq L_\nu\{p\cup F^\alpha_\xi(\beta)\cup \beta \cup\{\alpha,\xi\}\}\]
and hence $a\in L_\nu\{p\cup F^\alpha_\xi(\beta)\cup \beta \cup\{\alpha,\xi\}\}$. We have thus shown that $X_\beta^\xi(L_\mu,q,\alpha)\subseteq X_\beta^\xi(L_\nu,p,\alpha)$, as wanted. Now suppose $\beta\in\trace_\xi(L_\nu,p,\alpha)\setminus\beta_0$. Since $X^\xi_\beta(L_\nu,p,\alpha)\cap\xi=F^\alpha_\xi(\beta)$ and $F^\alpha_\xi(\beta)\subseteq X^\xi_\beta(L_\mu,q,\alpha)\subseteq X^\xi_\beta(L_\nu,p,\alpha)$, it follows that $X^\xi_\beta(L_\mu,q,\alpha)\cap\xi=F^\alpha_\xi(\beta)$ and thus $\beta\in\trace_\xi(L_\mu,q,\alpha)$.

\medskip

For (2), let $\beta_0$ be as in (1) and let $C_\xi^\mu$ and $C_\xi^\nu$ be club subsets of $\alpha$ as in Lemma \ref{lemma_collapse_equals_restriction}. Let 
\[D = (C_\xi^\mu\cap C_\xi^\nu)\setminus\beta_0.\] 
 Suppose $\beta\in D\cap\trace^\xi(L_\nu,p,\alpha)$. Since $\beta\in \trace_\xi(L_\mu,q,\alpha)$, the transitive collapse maps $\pi_\beta^\mu:X_\beta^\xi(L_\mu,q,\alpha)\to L_{\bar\mu}$ and $\pi_\beta^\nu:X_\beta^\xi(L_\nu,p,\alpha)\to L_{\bar\nu}$  satisfy $\pi_\beta^\mu(\alpha)=\pi_\beta^\nu(\alpha)=\beta$. Furthermore, by (1), we have $X_\beta^\xi(L_\mu,q,\alpha)\subseteq X_\beta^\xi(L_\nu,p,\alpha)$, and since $\beta\in C_\xi^\mu\cap C_\xi^\nu$, this implies (using Lemma \ref{lemma_collapse_equals_restriction}) that
if $\psi$ is any $\Pi^1_\xi$-sentence over $\alpha$ in $X_\beta^\xi(L_\mu,q,\alpha)$, then
$$\pi_\beta^\mu(\psi)=\psi\res^\alpha_\beta=\pi_\beta^\nu(\psi).$$

It suffices to show that $L_{\bar\mu}$ is $\Pi^1_{f^\alpha_\xi(\beta)}\cap L_{\bar\mu}$-correct at $\beta$. So suppose $(\beta,\in)\models \varphi(A)$ where $\varphi(A)$ is some $\Pi^1_{f^\alpha_\xi(\beta)}$-sentence over $\beta$ such that $\varphi(A)\in L_{\bar\mu}$. Then \[(\pi_\beta^\mu)^{-1}(A)\in X_\beta^\xi(L_\mu,q,\alpha)\subseteq X_\beta^\xi(L_\nu,p,\alpha),\] and so $\pi_\beta^\nu\circ (\pi_\beta^\mu)^{-1}(A)=A\in L_{\bar\nu}$. Furthermore, $(\pi_\beta^\mu)^{-1}(\varphi(A))\in  X_\beta^\xi(L_\mu,q,\alpha)\subseteq X_\beta^\xi(L_\nu,p,\alpha)$ is a $\Pi^1_\xi$-sentence over $\alpha$.  Since $\beta\in C_\xi^\mu\cap C_\xi^\nu$, it follows by Lemma \ref{lemma_collapse_equals_restriction} that 
\[\varphi(A)=\pi_\beta^\mu\circ (\pi_\beta^\mu)^{-1}(\varphi(A))=((\pi_\beta^\mu)^{-1}(\varphi(A)))\res^\alpha_\beta=\pi_\beta^\nu\circ(\pi_\beta^\mu)^{-1}(\varphi(A))\]
and hence $(\pi_\beta^\nu)^{-1}(\varphi(A))=(\pi_\beta^\mu)^{-1}(\varphi(A))$. Thus, $\varphi(A)$ is in $L_{\bar\nu}$, and since $\beta\in\trace^\xi(L_\nu,p,\alpha)$, it follows that $L_{\bar\nu}$ is $\Pi^1_{f^\alpha_\xi(\beta)}\cap L_{\bar\nu}$-correct at $\beta$, so $((\beta,\in)\models\varphi(A))^{L_{\bar\nu}}$. This implies that $((\alpha,\in)\models (\pi_\beta^\nu)^{-1}(\varphi(A)))^{L_\nu}$, and since $L_\mu$ and $L_\nu$ are both $\Pi^1_\xi$-correct at $\alpha$ (by assumption), we have $((\alpha,\in)\models (\pi_\beta^\mu)^{-1}(\varphi(A)))^{L_\mu}$. Therefore, $((\beta,\in)\models \varphi(A))^{L_{\bar\mu}}$. 

A similar argument establishes that if $(V_\beta\models \varphi(A))^{L_{\bar\mu}}$ then $V_\beta\models\varphi(A)$. Therefore, $L_{\bar\mu}$ is $\Pi^1_{f^\alpha_\xi(\beta)}\cap L_{\bar\mu}$-correct at $\beta$.
\end{proof}

%\begin{lemma}[{\cite[Proposition 2.11]{MR4693983}}]\label{lemma_trans_col_of_refl_is_refl}
%Suppose $\alpha$ is regular and $\xi<\alpha^+$. For each $\beta<\alpha$, let $\pi^\alpha_{\xi,\beta}:F^\alpha_\xi(\beta)\to f^\alpha_\xi(\beta)$ be the transitive collapse of $F^\alpha_\xi(\beta)$. Then there is a club $C^\alpha_\xi\subseteq\alpha$ such that for all regular uncountable $\beta\in C^\alpha_\xi$ the set
%\[D^\beta_\xi=\{\gamma<\beta\st \pi^\alpha_{\xi,\beta}[F^\alpha_\xi(\gamma)]=F^\beta_{f^\alpha_\xi(\beta)}(\gamma)\}\]
%is in the club filter on $\beta$.
%\end{lemma}

Observe that if $\xi <\alpha$, then $F^\alpha_\xi(\beta)=f^\alpha _\xi(\beta)=\xi$, for all $\beta <\alpha$. Hence the lemma above trivializes, as one  may just take $C^\alpha_\xi=\alpha$ and  $D^\beta_\xi=\beta$.

\medskip
Next, we shall prove the following lemma for the diagonal case $\xi <\alpha^+$. The case $\xi <\alpha$ has a simpler proof and it follows from  the arguments of  \cite[3.9]{BrWe}, for if $\xi<\alpha$, then one may just take $C=\alpha$ and $D=\beta$ in the proof below. Hence,  in that case, equations \ref{equation_coherence} and \ref{equation_pi1xi_coherence} below yield the following equalities 
$$\trace_\xi(L_{\bar \mu},\pi(p),\beta)=\trace_\xi(L_\mu,p,\alpha)\cap \beta$$
and 
$$\trace^{\xi}(L_{\bar \mu},\pi(p),\beta)=\trace^\xi(L_\mu,p,\alpha)\cap \beta$$
for all regular uncountable $\beta\in \trace_\xi(L_\mu,p,\alpha)$.

\begin{lemma} $(V=L)$ \label{lemma_coherence_of_diagonal_pi1xi_traces}
Suppose $\alpha$ is a regular cardinal, $\xi<\alpha^+$, $\mu>\alpha$ is a limit ordinal with $\xi <\mu$, and $p\in L_\mu^{<\omega}$. Then there is a club  $C$ in $\alpha$ such that if $\beta\in C\cap\trace_\xi(L_\mu,p,\alpha)$ is regular and uncountable and $\pi:X_\beta^\xi(L_\mu,p,\alpha)\to L_{\bar{\mu}}$ is the transitive collapse, then
\begin{align}
\trace_{f^\alpha_\xi(\beta)}(L_{\bar \mu},\pi(p),\beta)=\trace_\xi(L_\mu,p,\alpha)\cap\beta,\label{equation_coherence}
\end{align}
and furthermore,
\begin{align} \trace^{f^\alpha_\xi(\beta)}(L_{\bar \mu},\pi(p),\beta)=\trace^\xi(L_\mu,p,\alpha)\cap\beta.\label{equation_pi1xi_coherence}
\end{align}
\end{lemma}

\begin{proof} 
Let $C=C^\alpha_\xi\cap D$ where $C^\alpha_\xi$ is the club subset of $\alpha$ obtained from Proposition \ref{lemma_trans_col_of_refl_is_refl} and $D$ is the club in $\alpha$ as in Remark \ref{remark_def_xi_trace}(4). Suppose $\beta\in C\cap\trace_\xi(L_\mu,p,\alpha)$ is regular and uncountable, and let $\pi:X_\beta^\xi(L_\mu,p,\alpha)\to L_{\bar\mu}$ be the transitive collapse. By Proposition  \ref{lemma_trans_col_of_refl_is_refl}, we have 
\begin{align}
(\pi^\alpha_{\xi,\beta}\circ F^\alpha_\xi)\restrict\beta = F^\beta_{f^\alpha_\xi(\beta)}.\label{equation_can_refl_for_diag_cohere}
\end{align}

%there is a club $D$ in $\beta$ with \[D\subseteq\{\gamma<\beta\st \pi^\alpha_{\xi,\beta}[F^\alpha_\xi(\gamma)]=F^\beta_{f^\alpha_\xi(\beta)}(\gamma)\}.\]

Let us prove that (\ref{equation_coherence}) holds. Suppose $\gamma<\beta$. We must show that $\gamma\in \trace_{f^\alpha_\xi(\beta)}(L_{\bar \mu},\pi(p),\beta)$ if and only if $\gamma\in \trace_\xi(L_\mu,p,\alpha)$. Since $\gamma<\beta=\crit(\pi^{-1})$ we have $\pi[\gamma]=\gamma$. From the fact that $\beta\in\trace_\xi(L_\mu,p,\alpha)$, it follows that $\pi\restrict F^\alpha_\xi(\gamma)=\pi^\alpha_{\xi,\beta}$, and by (\ref{equation_can_refl_for_diag_cohere}) we have $\pi[F^\alpha_\xi(\gamma)]=F^\beta_{f^\alpha_\xi(\beta)}(\gamma)$. Thus, since we also have $\pi(\alpha)=\beta$ and $\pi(\xi)=f^\alpha_\xi(\beta)$ (because $\beta\in D\cap \trace_\xi(L_\mu,p,\alpha)$) , it follows that
\[\pi[p\cup\gamma\cup F^\alpha_\xi(\gamma)\cup\{\alpha,\xi\}] = \pi(p)\cup\gamma\cup F^\beta_{f^\alpha_\xi(\beta)}(\gamma)\cup\{\beta,f^\alpha_\xi(\beta)\}.\]
Since 
 \[X_\gamma^{f^\alpha_\xi(\beta)}(L_{\bar\mu},\pi(p),\beta)=L_{\bar\mu}\{\pi(p)\cup\gamma\cup F^\beta_{f^\alpha_\xi(\beta)}(\gamma)\cup\{\beta,f^\alpha_\xi(\beta)\}\}\]
and 
\[X_\gamma^\xi(L_\mu,p,\alpha)=L_\mu\{p\cup\gamma\cup F^\alpha_\xi(\gamma)\cup\{\alpha,\xi\}\},\]
it follows that
\[\pi \restrict X_\gamma^\xi(L_\mu,p,\alpha): X_\gamma^\xi(L_\mu,p,\alpha)\to X_\gamma^{f^\alpha_\xi(\beta)}(L_{\bar\mu},\pi(p),\beta)\]
is an isomorphism. Therefore, if $\gamma\in\trace_{f^\alpha_\xi(\beta)}(L_{\bar \mu},\pi(p),\beta)$ we have
\begin{align*}
X_\gamma^\xi(L_\mu,p,\alpha)\cap\xi &= \pi^{-1}[X_\gamma^{f^\alpha_\xi(\beta)}(L_{\bar\mu},\pi(p),\beta)\cap f^\alpha_\xi(\beta)]\\
	&=\pi^{-1}[F^\beta_{f^\alpha_\xi(\beta)}(\gamma)\cup\gamma]\\
	&=F^\alpha_\xi(\gamma)\cup\gamma.
\end{align*}
The converse follows by a similar argument, and therefore (\ref{equation_coherence}) holds.

For (\ref{equation_pi1xi_coherence}), suppose $\gamma <\beta$. We must show that $\gamma\in \trace^{f^\alpha_\xi(\beta)}(L_{\bar \mu},\pi(p),\beta)$ if and only if $\gamma\in \trace^\xi(L_\mu,p,\alpha)$. Since 
\[\pi \restrict X_\gamma^\xi(L_\mu,p,\alpha): X_\gamma^\xi(L_\mu,p,\alpha)\to X_\gamma^{f^\alpha_\xi(\beta)}(L_{\bar\mu},\pi(p),\beta)\]
is an isomorphism, if  $\pi_0:X_\gamma^\xi(L_\mu,p,\alpha)\to L_{\mu_\gamma}$ and $\pi_1:X_\gamma^{f^\alpha_\xi(\beta)}(L_{\bar\mu},\pi(p),\beta)\to L_{\bar\mu_\gamma}$ are the transitive collapses, we see that $L_{\mu_\gamma}=L_{\bar\mu_\gamma}$. By (\ref{equation_can_refl_for_diag_cohere}),  we have $\pi^\alpha_{\xi,\beta}[F^\alpha_\xi(\gamma)]=F^\beta_{f^\alpha_\xi(\beta)}(\gamma)$ and hence, taking the transitive collapse of both sides, we have $f^\alpha_\xi(\gamma)=f^\beta_{f^\alpha_\xi(\beta)}(\gamma)$. Therefore, $L_{\mu_\gamma}$ is $\Pi^1_{f^\alpha_\xi(\gamma)}\cap L_{\mu_\gamma}$-correct at $\gamma$ if and only if $L_{\bar\mu_\gamma}$ is $\Pi^1_{f^\beta_{f^\alpha_\xi(\beta)}(\gamma)}\cap L_{\bar\mu_\gamma}$-correct at $\gamma$, which establishes (\ref{equation_pi1xi_coherence}).
\end{proof}

The next Lemma essentially follows from \cite[Lemma 3.10]{BrWe}. We include a proof for the reader's convenience.
\begin{lemma}\label{lemma_diagonal_generates_all_of_L_nu}
Suppose $\alpha$ is a regular cardinal $\xi<\alpha^+$, $p$ is a finite collection of subsets of $\alpha$ and $\nu$ is the least limit ordinal greater than $\alpha$ such that $p,\xi\in L_\nu$ and $L_\nu$ is $\Pi^1_\xi$-correct at $\alpha$. Then the following hold.
\begin{enumerate}
\item $L_\nu=L_\nu\{p\cup(\xi+1)\}$
\item If $\trace^\xi(L_\nu,p,\alpha)$ is unbounded in $\alpha$ then 
\[L_\nu=\bigcup_{\beta\in\trace^\xi(L_\nu,p,\alpha)}L_\nu\{p\cup F^\alpha_\xi(\beta)\cup\{\alpha,\xi\}\}.\]
\end{enumerate}
\end{lemma}

\begin{proof}
For (1), let $\pi:L_\nu\{p\cup(\xi+1)\}\to L_{\bar\nu}$ be the transitive collapse and note that $\bar\nu\leq\nu$. Let us show that $L_{\bar\nu}$ is $\Pi^1_\xi$-correct at $\alpha$. Suppose $\varphi\in L_{\bar\nu}$ is a $\Pi^1_\xi$-sentence over $\<\alpha,\in\>$. Since $\pi(\alpha)=\alpha$, assuming an appropriate coding mechanism, it follows that $\pi^{-1}(\varphi)=\varphi$, and thus $L_{\bar\nu}\models$ ``$\<\alpha,\in\>\models\varphi$'' is equivalent to $L_\nu\models$ ``$\<\alpha,\in\>\models\varphi$'', which is in turn equivalent to $\<\alpha,\in\>\models\varphi$. Hence $L_{\bar\nu}$ is $\Pi^1_\xi$-correct at $\alpha$, which implies $\bar\nu= \nu$ by  minimality of $\nu$.
(2) follows from (1) by Lemma \ref{lemma_skolem_hull}.
\end{proof}

\subsection{The existence of diagonal hypersquares}
\label{section_existence_diagonal_hypersquares}

In this section we shall prove Theorem \ref{theorem_diagonal_squares}, which shows that diagonal hypersquares exist in $L$. But we still need a few more preliminary results.

First, we will require a natural coherence property among some of the clubs $D^\kappa(\zeta,\xi)$ from Definition \ref{definition_canonical_clubs}.

\begin{lemma}\label{lemma_coherent_clubs}
Suppose $\kappa$ is a regular uncountable cardinal, $\xi<\kappa^+$ and $\beta\in D^\kappa(\xi,\xi)$ is a regular uncountable cardinal such that $f^\kappa_\xi\restrict\beta=f^\beta_{f^\kappa_\xi(\beta)}$. Then
\[D^\kappa(\xi,\xi)\cap\beta=D^\beta(f^\kappa_\xi(\beta),f^\kappa_\xi(\beta)).\]
\end{lemma}
\begin{proof}
Suppose $\xi<\kappa$. Then $f^\kappa_\xi(\beta)=\xi<\beta$ by definition of $D^\kappa(\xi,\xi)$, and hence
\[D^\kappa(\xi,\xi)\cap\beta=\beta\setminus(\xi+1)=D^\beta(f^\kappa_\xi(\beta),f^\kappa_\xi(\beta)).\]
Suppose $\kappa\leq\xi$. Then $\beta\leq f^\kappa_\xi(\beta)$ by definition of $D^\kappa(\xi,\xi)$, and since $f^\kappa_\xi\restrict\beta=f^\beta_{f^\kappa_\xi(\beta)}$, it follows that
\[D^\kappa(\xi,\xi)\cap\beta=\{\alpha<\beta\st \omega<\alpha\leq f^\kappa_\xi(\alpha)\}=D^\beta(f^\kappa_\xi(\beta),f^\kappa_\xi(\beta)).\]
\end{proof}

We will also need the following version of \cite[Proposition 5.12]{MR4693983}, which holds under the assumption that $V=L$.

\begin{proposition}[$V=L$] \label{proposition_restriction_of_a_restriction}
Suppose $\alpha$ is a regular uncountable cardinal and $\xi<\alpha^+$. For any formula $\varphi$ which is either $\Pi^1_\xi$ or $\Sigma^1_\xi$ over $\alpha$, there is a club $D\subseteq\alpha$ such that for all regular uncountable $\gamma\in D$, $\varphi\res^\alpha_\gamma$ is defined, and the set $D_\gamma$ of all ordinals $\beta<\gamma$ such that $(\varphi\res^\alpha_\gamma)\res^\gamma_\beta$ is defined and $(\varphi\res^\alpha_\gamma)\res^\gamma_\beta=\varphi\res^\alpha_\beta$ is in the club filter on $\gamma$.
\end{proposition}

\begin{proof}
Let $\varphi$ be a $\Pi^1_\xi$ formula over $\alpha$. Let $\nu\in \alpha^+\setminus(\xi+1)$ be a limit ordinal with $\varphi\in L_\nu$. By Lemma \ref{lemma_collapse_equals_restriction}, there is a club  $C\subseteq\alpha$ such that for  every $\gamma \in C$,   $$\varphi |^\alpha_\gamma =\pi^\alpha_\gamma(\varphi)$$
where $\pi^\alpha_\gamma : L_\nu\{\{\varphi\}\cup F^\alpha_\xi(\gamma)\cup\{\alpha,\xi\}\}\to L_{\nu_\gamma}$ is the transitive collapse. Moreover,  $\varphi|^\alpha_\gamma$  is a $\Pi^1_{f^\alpha_\xi(\gamma)}$ formula over $\gamma$, and so it is well defined.

Let $C^\alpha_\xi$ be the club subset of $\alpha$ obtained by intersecting the club from Lemma \ref{lemma_trans_col_of_refl_is_refl} with the club from from Proposition \ref{corollary_crazy}, so that if $\gamma\in C^\alpha_\xi$ is regular and uncountable, we have $f^\alpha_\xi\restrict\gamma=f^\gamma_{f^\alpha_\xi(\gamma)}$ and $(\pi^\alpha_{\xi,\gamma}\circ F^\alpha_\xi)\restrict\gamma=F^\gamma_{f^\alpha_\xi(\gamma)}$. Let $D$ be the set of limit points of $C\cap C^\alpha_\xi$. If $\gamma$ is a regular uncountable point of $D$, then again by Lemma \ref{lemma_collapse_equals_restriction} there is a club $D_\gamma \subseteq \gamma \cap D$ such that for every $\beta \in D_\gamma$,
$$(\varphi |^\alpha_\gamma)|^\gamma_\beta =\pi^\gamma_\beta (\varphi|^\alpha_\gamma)$$
where 
\[\pi^\gamma_\beta : L_{\gamma_\nu}\{\{\varphi\res^\alpha_\gamma\}\cup F^\gamma_{f^\alpha_\xi(\gamma)}(\beta)\cup\{\gamma, f^\alpha_\xi(\gamma)\}\}\to L_{\bar{\nu}_\beta}\] is the transitive collapse. Moreover,  $(\varphi |^\alpha_\gamma)|^\gamma_\beta$  is a $\Pi^1_{f^\gamma_{f^\alpha_\xi(\gamma)}(\beta)}$ formula over $\gamma$.
Now observe that,  since $\gamma \in C^\alpha_\xi$, by Proposition \ref{corollary_crazy}, we have $f^\alpha_\xi\restrict\gamma=f^\gamma_{f^\alpha_\xi(\gamma)}$, and so the formula $(\varphi |^\alpha_\gamma)|^\gamma_\beta$  is $\Pi^1_{f^\alpha_\xi (\beta)}$, hence well defined.  

Moreover, since $\beta\in C$, we see that $\varphi |^\alpha_\beta =\pi^\alpha_\beta(\varphi)$, where $\pi^\alpha_\beta:L_{\nu}\{\{\varphi\}\cup F^\alpha_\xi(\beta)\cup\{\alpha,\xi\}\}\to L_{\nu_\beta}$ is the transitive collapse. Let us show that \[(\pi^\gamma_\beta \circ \pi^\alpha_\gamma)(\varphi)=\pi^\alpha_\beta(\varphi).\]
Since $(\pi^\alpha_{\xi,\gamma}\circ F^\alpha_\xi)\restrict\gamma= F^\gamma_{f^\alpha_{\xi}(\gamma)}$ and $\pi^\alpha_{\xi,\gamma}=\pi^\alpha_\gamma\restrict F^\alpha_\xi(\gamma)$, it follows that applying $\pi^\alpha_\gamma$ to the generators of the domain of $\pi^\alpha_\beta$ produces the generators of the domain of $\pi^\gamma_\beta$; that is,
\[\pi^\alpha_\gamma[\{\varphi\}\cup F^\alpha_\xi(\beta)\cup\{\alpha,\xi\}\}]=\{\{\varphi\res^\alpha_\gamma\}\cup F^\gamma_{f^\alpha_\xi(\gamma)}(\beta)\cup\{\gamma,f^\alpha_{\xi}(\gamma)\}.\]
This implies that $(\pi^\gamma_\beta\circ \pi^\alpha_\gamma)^{-1}[L_{\bar\nu_\beta}]$ equals to domain of $\pi^\alpha_\beta$, and thus, by the uniqueness of the transitive collapse, we have $\pi^\gamma_\beta\circ\pi^\alpha_\gamma\restrict\textrm{dom}(\pi^\alpha_\beta)=\pi^\alpha_\beta$. Therefore,
\[(\varphi\res^\alpha_\gamma)\res^\gamma_\beta=(\pi^\gamma_\beta\circ\pi^\alpha_\gamma)(\varphi)=\pi^\alpha_\beta(\varphi)=\varphi\res^\alpha_\beta.\]
\end{proof}

The following lemma, which is similar to \cite[Lemma 6.17]{MR4693983}, can be proven by induction on $\xi$.

\begin{lemma}\label{lemma_diagonal_expressibility_of_xi_stationarity}
Suppose $\kappa$ is a regular cardinal and $\xi<\kappa^+$. 
\begin{enumerate}
\item There is a $\Pi^1_\xi$ formula $\Phi^\kappa_\xi(X)$ over $\<\kappa,\in\>$ and a club $C(\Phi^\kappa_\xi)$ in $\kappa$, such that for all $A\subseteq\kappa$ we have
\[\text{$A$ is $\xi$-s-stationary in $\kappa$ if and only if $\<\kappa,\in\>\models\Phi^\kappa_\xi(A)$}\]
and for all regular $\alpha\in C(\Phi^\kappa_\xi)$ we have
\[\text{$A\cap\alpha$ is $f^\kappa_\xi(\alpha)$-s-stationary in $\alpha$ if and only if $\<\alpha,\in\>\models\Phi^\kappa_\xi(A)\res^\kappa_\alpha$}.\]
\item Similarly, there is a $\Pi^1_\xi$ formula $\Psi^\kappa_\xi(X)$ over $\<\kappa,\in\>$ and a club $C(\Psi^\kappa_\xi)$ in $\kappa$, such that for all $A\subseteq\kappa$ we have
\[\text{$A$ is $\xi$-club in $\kappa$ if and only if $\<\kappa,\in\>\models\Psi^\kappa_\xi(A)$}\]
and for all regular $\alpha\in C(\Psi^\kappa_\xi)$ we have $A\cap\alpha$ is $f^\kappa_\xi(\alpha)$-s-stationary in $\alpha$ and $d^\kappa_\xi(A)\cap\alpha\subseteq A$ if and only if $\<\alpha,\in\>\models\Psi^\kappa_\xi(A)\res^\kappa_\alpha$.
Moreover, if $V=L$, then $C(\Psi^\kappa_\xi)$ can be chosen so that for all regular $\alpha\in C(\Psi^\kappa_\xi)$, the set $A\cap\alpha$ is $f^\kappa_\xi(\alpha)$-club in $\alpha$ if and only if $\<\alpha,\in\>\models\Psi^\kappa_\xi(A)\res^\kappa_\alpha$ (by Proposition \ref{corollary_crazy}).
\end{enumerate}
\end{lemma}

%\begin{corollary}\label{corollary_reg} ($V=L$) If a set $T$ is $\xi$-stationary in $\kappa$, where $2\leq\xi<\kappa^+$, then there is a set $S\subseteq T$ which is $\xi$-stationary in $\kappa$ such that $d_\xi(S)\subseteq\REG$.
%\end{corollary}

\subsection{Proofs of the main theorems} Finally, we shall prove the two main  results for the diagonal case. Namely, Theorem  \ref{theorem_diagonal_squares}, which extends to the diagonal setting, i.e., when $\kappa \leq \xi <\kappa^+$, Theorem   \ref{theorem_BW_hypersquares}, proved in the previous section, and Theorem \ref{theorem_diagonal_traces_contain_xi_clubs_diagonal},  which extends  Brickhill and Welch \cite[Lemma 3.29]{BrWe} to the diagonal setting, using our definition of $\Pi^1_\xi$-indescribable cardinals. 

Recall from Definition \ref{definition_diagonal_hypersquare} that $\<(C_\alpha,\eta_\alpha)\st \alpha\in \Gamma \>$
is a $\square^{<\xi}_\kappa$-sequence on $\Gamma \subseteq \LIM_\kappa$ if for each $\alpha\in \Gamma$:
\begin{itemize}
    \item $\eta_\alpha<f^\kappa_\xi(\alpha)$ and $C_\alpha$  is an $\eta_\alpha$-club subset of $\alpha$, and
    \item there is a club $D_\alpha^\cohere$ in $\alpha$ such that for every $\beta\in d_{\eta_\alpha}^\alpha(C_\alpha)\cap D_\alpha^\cohere$ we have $\beta\in \Gamma$ with $\eta_\beta=f^\alpha_{\eta_\alpha}(\beta)$ and $C_\beta=C_\alpha\cap\beta$.
\end{itemize}
We say that the $\square^{<\xi}_\kappa$-sequence avoids $E\subseteq\kappa$ if for all $\alpha \in  \Gamma$ there is a club $C_\alpha^\avoid$ in $\alpha$ such that $E\cap d_{\eta_\alpha}^\alpha(C_\alpha)\cap C_\alpha^\avoid=\emptyset$.

The club  $D_\alpha^\cohere$ in (2) seems to be necessary because the lemmas on diagonal traces need clubs in various places (see Lemma \ref{lemma_coherence_of_diagonal_pi1xi_traces}).

Similarly as in Proposition \ref{non-stat}, we next show that in the case of  $\xi <\kappa^+$ the existence of a  $\square^{<\xi}_\kappa$-sequence that avoids a $\xi$-s-stationary set $E\subseteq \kappa$  implies the existence of a $\xi$-s-stationary subset $E'$ of $E$ that does not reflect, i.e., such that $d_\xi^\kappa(E')=\emptyset$.

\begin{proposition}\label{proposition_nonreflecting_set_from_diagonal_hypersquare}
Suppose $\kappa$ is a regular cardinal and $\xi<\kappa^+$. If there is a $\square^{<\xi}_\kappa$-sequence on $d_\xi^\kappa (\kappa)=\{\alpha<\kappa\st \text{$\alpha$ is $f^\kappa_\xi(\alpha)$-s-stationary}\}$ avoiding a $\xi$-s-stationary subset $E$ of $\kappa$, then there is a $\xi$-s-stationary  $E'\subseteq E$ 
such that $d_\xi^\kappa(E')=\emptyset$, that is, for every $\alpha<\kappa$ the set $E'\cap\alpha$ is not $f^\kappa_\xi(\alpha)$-s-stationary in $\alpha$.
\end{proposition}

\begin{proof}
Let $\vec{C}=\<(C_\alpha,\eta_\alpha)\st\alpha\in d_\xi^\kappa(\kappa)\>$ be a $\square^{<\xi}_\kappa$-sequence on $d_\xi^\kappa(\kappa)$ avoiding $E$. Let us show that there is a club $F\subseteq \kappa$ such that $d_\xi^\kappa (E)\cap F=\emptyset$. If $\xi<\kappa$ let $F=\kappa$, and if $\kappa\leq\xi<\kappa^+$, let $F$ be a club subset of $\kappa$ such that $\alpha\in F$ implies $f^\kappa_\xi(\alpha)\geq\alpha$. For a contradiction, suppose $\alpha\in F$ and $E\cap\alpha$ is $f^\kappa_\xi(\alpha)$-s-stationary in $\alpha$. Then $\alpha\in d^\kappa_\xi(\kappa)$, and if $\kappa\leq\xi$ then $\alpha$ is regular by Remark \ref{remark_convention}, since $f^\kappa_\xi(\alpha)\geq\alpha$. Since $\vec{C}$ avoids $E$ we have $E\cap d_{\eta_\alpha}^\alpha (C_\alpha)\cap D_\alpha^{\avoid} =\emptyset$, but since $E\cap  D_\alpha^\avoid$ is $f^\kappa_\xi(\alpha)$-s-stationary in $\alpha$ by Lemma \ref{lemma_basic_facts}(7) (or by Theorem \ref{propideal} if $\xi<\kappa$) and $\eta_\alpha<f^\kappa_\xi(\alpha)$, it follows by definition of the $f^\kappa_\xi(\alpha)$-s-stationarity that $E\cap d_{\eta_\alpha}^\alpha (C_\alpha)\cap D_\alpha^{\avoid} \neq\emptyset$, a contradiction. Setting $E'=E\cap F$, it easily follows that $d_\xi^\kappa(E')=\emptyset$.
\end{proof}

%Let $\MAHLO$ denote the class of Mahlo cardinals.

The proofs of the two main results, which use simultaneous transfinite induction, also yield, inductively, a proof of Theorem \ref{theorem_equivalence_of_xi_and_xi_s_stationarity}, which establishes, in $L$, the equivalence between $\xi$-stationarity and $\xi$-s-stationarity for $\xi <\kappa^+$, a result first proved in \cite{MR3894041}  for $\xi <\kappa$ (see Theorem \ref{theorem_reflection_and_indescribability} above). Let us define the notion of $\xi$-stationary set, given in Definition \ref{definition_xi_stationary} for $\xi <\kappa$, to the diagonal setting.

\begin{definition}\label{definition_diagonal_xi_stationary}
Suppose $\kappa$ is a cardinal and $\xi<\kappa^+$. 
%If $\kappa\leq\xi$ and $\kappa$ is not a regular cardinal, then no subset of $\kappa$ is $\xi$-s-stationary in $\kappa$. Otherwise, we define the following.
\begin{itemize}
\item For $A\subseteq\kappa$, we say that $A$ is \emph{$0$-stationary in $\kappa$}  if  and only if $A$ is unbounded in $\kappa$. 
For $\xi>0$,  $A$ is \emph{$\xi$-stationary in $\kappa$}  if and only if for every $\zeta<\xi$, every  $\zeta$-stationary  $S\subseteq \kappa$, $S\cap \beta$ is $f^\kappa_\zeta(\beta)$-stationary in $\beta$. 

%\item Define 
%$$d_\xi^\kappa (A):=\{ \beta <\kappa : A\cap \beta \mbox{ is } f^\kappa_\xi (\beta)\mbox{-s-stationary in }\beta\},$$
%so that
%$A$ is $\xi$-s-stationary in $\kappa$ if for all $\zeta <\xi$ and all $S,T\subseteq\kappa$ which are $\zeta$-s-stationary in $\kappa$,
%$$A\cap d_\zeta^\kappa (S)\cap d_\zeta^\kappa (T)\ne \emptyset.$$

%\item A set $C\subseteq \kappa$ is \emph{$\xi$-stationary-closed in $\kappa$} if $d_\xi^\kappa (C)\subseteq C$. We say that $C\subseteq \kappa$ is \emph{$\xi$-club} if $C$ is $\xi$-s-stationary and  $\xi$-s-stationary closed.
%\item  $S$ is \emph{$\xi$-stationary in $\alpha$} if  for all $\zeta<\xi$, $\alpha$ is $\zeta$-reflecting and for every $C$ which is $\zeta$-club in $\alpha$ we have $S\cap C\neq\emptyset$.
\item We say that $\kappa$ is \emph{$\xi$-reflecting} if it is $\xi$-stationary in $\kappa$. 

\end{itemize}
\end{definition}

We are ready now to proceed with the proofs of the following three theorems by transfinite induction.

\begin{theorem}\label{theorem_equivalence_of_xi_and_xi_s_stationarity}
$(V=L)$ If $\kappa$ is a regular uncountable cardinal and $\xi<\kappa^+$, then $X\subseteq\kappa$ is $\xi$-stationary in $\kappa$ if and only if it is $\xi$-s-stationary in $\kappa$.
\end{theorem}

\begin{theorem}\label{theorem_diagonal_traces_contain_xi_clubs_diagonal}
    $(V=L)$ Suppose $\kappa$ is a  regular uncountable cardinal, $\xi<\kappa^+<\nu$ where $\nu$ is a limit ordinal, $L_{\nu}$ is $\Pi^1_\xi$-correct at $\kappa$ and $p\in L_{\nu}^{<\omega}$.
    \begin{enumerate}
        \item If $\kappa$ is $\Pi^1_\xi$-indescribable then $\trace^\xi(L_\nu,p,\kappa)$ is $\xi$-stationary in $\kappa$.
        \item If $\trace^\xi(L_\nu,p,\kappa)$ is $\xi$-stationary in $\kappa$ then there is a club $C^\kappa_{\nu,p}$ in $\kappa$ such that $\trace^\xi(L_\nu,p,\kappa)\cap C^\kappa_{\nu,p}$ is $\xi$-club in $\kappa$.
    \end{enumerate}
\end{theorem}

\retateDiagonalHypersquareTheorem*

\begin{remark}\label{remark_induction}
    We prove Theorem \ref{theorem_equivalence_of_xi_and_xi_s_stationarity}, Theorem \ref{theorem_diagonal_traces_contain_xi_clubs_diagonal} and Theorem \ref{theorem_diagonal_squares} by simultaneous transfinite induction on the lexicographic ordering on pairs $(\kappa,\xi)$, where $\kappa$ is a cardinal and $\xi<\kappa^+$. At step $(\kappa,\xi)$, we prove Theorem \ref{theorem_equivalence_of_xi_and_xi_s_stationarity} by the inductive hypothesis and using Proposition \ref{indesc_implies_hyperstat_diagonal}. Then, in the proofs of Theorem \ref{theorem_diagonal_traces_contain_xi_clubs_diagonal} and Theorem \ref{theorem_diagonal_squares}, we can assume that $\zeta$-stationarity and $\zeta$-s-stationarity are equivalent for subsets of $\alpha<\kappa$ with $\zeta<\alpha^+$, and for subsets of $\kappa$ with $\zeta\leq\xi$, and thus we use them interchangeably in these two proofs. For example, $d^\alpha_\zeta$ may be computed using either notion and the results of Section \ref{section_diagonal_hyperstationarity} as well as Lemma \ref{lemma_diagonal_expressibility_of_xi_stationarity} also apply to $\zeta$-stationary sets.
\end{remark}

\begin{proof}[Proof of Theorem \ref{theorem_equivalence_of_xi_and_xi_s_stationarity}]
Suppose $\kappa$ is regular, $\xi<\kappa^+$ and the three theorems hold for all $(\alpha,\zeta)<_{lex}(\kappa,\xi)$. If $\xi$ is a limit ordinal or if $\xi=1$, then the result follows easily. Suppose $\xi=\zeta+1\geq 2$.  

Suppose $X\subseteq\kappa$ is $\xi$-s-stationary in $\kappa$. To show that $X$ is $\xi$-stationary in $\kappa$, assume that $S$ is $\zeta$-stationary in $\kappa$. By the inductive hypothesis (Theorem \ref{theorem_equivalence_of_xi_and_xi_s_stationarity} at $(\kappa,\zeta)$), $S$ is $\zeta$-s-stationary in $\kappa$. Applying the $\xi$-s-stationarity of $X$, using the pair $S,S$, there is some $\alpha\in X$ with $S\cap\alpha$ an $f^\kappa_\zeta(\alpha)$-s-stationary set in $\alpha$. By the induction hypothesis, $S\cap \alpha$ is $f^\kappa_\zeta(\alpha)$-stationary in $\alpha$. Hence $S$ is $\xi$-stationary in $\kappa$.

Conversly, suppose $X$ is $\xi$-stationary in $\kappa$. Then $\kappa$ is $(\zeta+1)$-stationary and, by the inductive hypothesis, is $\Pi^1_\zeta$-indescribable (by the ``Consequently'' clause of Theorem \ref{theorem_diagonal_squares} at the pair $(\kappa,\zeta)$). Thus, by Proposition \ref{indesc_implies_hyperstat_diagonal} (see the proof in \cite[Proposition 6.18]{MR4693983}), $\kappa$ is $(\zeta+1)$-s-stationary, and by Lemma \ref{lemma_club_characterization} it suffices to show that $X$ meets every $\eta$-club subset of $\kappa$ for $\eta\leq\zeta$.\footnote{Let us note that $\Pi^1_\zeta$-indescribability is only needed here so that we may conclude that $\kappa$ is $(\zeta+1)$-s-stationary and apply Lemma \ref{lemma_club_characterization}.} So suppose $\eta< \zeta$ and $C$ is $\eta$-club in $\kappa$. By the inductive hypothesis (Theorem \ref{theorem_equivalence_of_xi_and_xi_s_stationarity} at $(\kappa,\zeta)$), $X$ is $\zeta$-s-stationary in $\kappa$, and hence there is some $\alpha\in d^\kappa_\eta(C)\cap X\subseteq C\cap X$. Now suppose $\eta=\zeta$ and $C$ is $\zeta$-club in $\kappa$. Then, $C$ is $\zeta$-stationary in $\kappa$, and since $X$ is $(\zeta+1)$-stationary in $\kappa$ there is some $\alpha\in X$ such that $C\cap\alpha$ is $f^\kappa_\zeta(\alpha)$-stationary in $\alpha$. By the inductive hypothesis (Theorem \ref{theorem_equivalence_of_xi_and_xi_s_stationarity} at $(\alpha,f^\kappa_\zeta(\alpha))$), $C\cap\alpha$ is $f^\kappa_\zeta(\alpha)$-s-stationary in $\alpha$, and since $C$ is $\zeta$-club in $\kappa$ we have $\alpha\in C\cap X$.
\end{proof}

\begin{proof}[Proof of Theorem \ref{theorem_diagonal_squares}]

We go by induction on $\xi$. Working in $L$, we fix a  regular uncountable cardinal $\kappa$ and an ordinal $0< \xi<\kappa^+$, and assume that Theorem \ref{theorem_diagonal_traces_contain_xi_clubs_diagonal} and Theorem \ref{theorem_diagonal_squares} hold for all cardinals $\alpha\leq\kappa$ and all $\eta<\alpha^+$ with $(\alpha,\eta)<_{lex}(\kappa,\xi)$. We shall assume $\xi$ is a limit ordinal, since in the case $\xi$ is a successor ordinal the proof is similar, with some of the steps being simpler.

Fix a $\xi$-stationary $A\subseteq \kappa$. We will first define a $\square^{<\xi}_\kappa$-sequence $$\tilde{S}=\<(C_\alpha ,\eta_\alpha)\st\alpha\in \REG \cap C^0\>$$ for a particular club $C^0$ in $\kappa$. Then we will define a $\xi$-stationary set $E_A\subseteq A$ and will show that $\tilde{S}$ avoids $E_A$. Finally, we will extend $\tilde{S}$ to a $\square^{<\xi}_\kappa$-sequence on $\LIM_\kappa$ which avoids $E:=E_A\cap C^0$, which is a $\xi$-stationary subset of $A$, thus proving the theorem.

Since $\kappa$ is not $\Pi^1_\xi$-indescribable, there is some $B\subseteq \kappa$ and some $\Pi^1_\xi$ sentence $\varphi(B) =\bigwedge_{\zeta<\xi}\varphi_\zeta (B)$, with $B$ as the only  parameter,  such that $\langle \kappa,\in \rangle \models\varphi(B)$ and for all $\alpha<\kappa$ for which $\varphi(B)\res^\kappa_\alpha$ is defined, it holds that $\langle \alpha,\in \rangle\models\lnot\varphi(B)\res^\kappa_\alpha$. 
%By   re-enumerating the conjunction $\bigwedge_{\zeta<\xi}\varphi_\zeta (B)$, we may  assume that $\varphi_0$ and $\varphi_1$ are tautologies. 
Let $\bar C$ be the $<_L$-least  club subset of $\kappa\setminus(\omega+1)$ such that for all regular $\alpha\in \bar C$, the formula $\varphi(B)|^\kappa_\alpha$ is defined (see  Proposition \ref{proposition_restriction_of_a_restriction}), and moreover  $f^\kappa_\xi(\alpha)$ is a limit ordinal.

If $\alpha\in \REG \cap\bar C$, then we define ordinals $\zeta_\alpha$ and $\bar\eta_\alpha$, a set $D_\alpha$, and a sentence $\Phi_\alpha$ as follows.

Let  $\bar\zeta_\alpha$ be the least ordinal $\bar\zeta$ such that there is a sub-sentence $\bar\varphi$ of $\varphi(B)\res^\kappa_\alpha$ that is $\Pi^1_{\bar\zeta}$ over $\<\alpha,\in\>$ and $\<\alpha,\in\>\models\lnot\bar\varphi$. Thus, $\bar\zeta_\alpha$ is either $0$ or a successor ordinal. If $\bar\zeta_\alpha$ is a successor ordinal, let $\bar\zeta_\alpha=\zeta_\alpha+1$ and note that any such $\bar\varphi$ must be of the form $\forall X \bar\psi_{\zeta_\alpha}(X,B\cap\alpha)$, with $\bar\psi_{\zeta_\alpha}$ being $\Sigma^1_{\zeta_\alpha}$ over $\<\alpha,\in\>$, and so there exists $\bar Y_\alpha\subseteq\alpha$ satisfying
\[\<\alpha,\in\>\models\lnot\bar\psi_{\zeta_\alpha}(\bar Y_\alpha,B\cap \alpha).\]
\begin{itemize}
\item In the case $\bar\zeta_\alpha=\zeta_\alpha+1$, define $\Phi_\alpha$ to be the $<_L$-least $\Pi^1_{\zeta_\alpha+1}$-sub-sentence $\Phi_\alpha=\forall X\psi_{\zeta_\alpha}(X,B\cap\alpha)$ of $\varphi(B)\res^\kappa_\alpha$ over $\<\alpha,\in\>$ that is false in $\<\alpha,\in\>$, and let $Y_\alpha$ be the $<_L$-least subset of $\alpha$ such that $\<\alpha,\in\>\models\lnot\psi_{\zeta_\alpha}(Y_\alpha,B\cap\alpha)$. If $\bar\zeta_\alpha=0$ then define $\zeta_\alpha=0$, $Y_\alpha=\emptyset$ and let $\Phi_\alpha$ be the $<_L$-least $\Pi^1_0$-sub-sentence of $\varphi(B)\res^\kappa_\alpha$ over $\<\alpha,\in\>$ that is false in $\<\alpha,\in\>$.

\item If it exists, let $\bar\eta_\alpha$ be the maximal ordinal less than $\alpha^+$ such that $A\cap\alpha$ is $\bar\eta_\alpha$-stationary in $\alpha$ (or $0$ if $A\cap\alpha$ is bounded in $\alpha$), and let $D_\alpha$ be the $<_L$-least $\bar\eta_\alpha$-stationary set in $\alpha$ such that $d^\alpha_{\bar\eta_\alpha}(D_\alpha)\cap A\cap\alpha=\emptyset$. If no such $\eta_\alpha$ exists, we leave $\eta_\alpha$ and $D_\alpha$ undefined.
\end{itemize}

Next, we define $\eta_\alpha<f^\kappa_\xi(\alpha)$ and $X_\alpha$ in cases as follows: 
\begin{itemize}
    \item \textbf{Case (i)}: Suppose that $A\cap\alpha$ is $\zeta_\alpha$-stationary in $\alpha$ (hence $\zeta_\alpha\leq \bar\eta_\alpha$), and if $\zeta_\alpha = \bar{\eta}_\alpha$, then $Y_\alpha <_L D_\alpha$. In this case we define $\eta_\alpha= \max(\zeta_\alpha, 1)$ and $X_\alpha=\{Y_\alpha,\Phi_\alpha\}$. 
    \item \textbf{Case (ii)}: Otherwise,  $A\cap\alpha$ is not $\zeta_\alpha$-stationary in $\alpha$ (so $\zeta_\alpha > \bar\eta_\alpha$ or $A$ is bounded in $\alpha$ and $\zeta_\alpha=\bar\eta_\alpha=0$), or $\zeta_\alpha =\bar{\eta}_\alpha$ and $Y_\alpha \not <_L D_\alpha$. In this case we 
     define $\eta_\alpha = \max(\bar\eta_\alpha,1)$ and $X_\alpha=D_\alpha$. 
\end{itemize}
Notice that in both cases  $A\cap\alpha$ is $\eta_\alpha$-stationary in $\alpha$, unless $A$ is bounded in $\alpha$ and $\eta_\alpha=0$.

Let $\nu_\alpha$ be the least limit ordinal greater than $\eta_\alpha$  such that $L_{\nu_\alpha}$ is $\Pi^1_{\eta_\alpha}$-correct at $\alpha$ and contains  
\[p_\alpha:=\{X_\alpha,A\cap\alpha,B\cap\alpha,  \bar{C}\cap \alpha , \varphi(X)\res^\kappa_\alpha,\Phi^\alpha_{\eta_\alpha}(X),\Psi^\alpha_{\eta_\alpha}(X)\},\] where $\Phi^{\eta_\alpha}_\alpha(X)$ and $\Psi^\alpha_{\eta_\alpha}(X)$ are the canonical $<_L$-least $\Pi^1_{\eta_\alpha}$-formulas over $\<\alpha,\in\>$ asserting that $X$ is $\eta_\alpha$-stationary in $\alpha$ and $\eta_\alpha$-club in $\alpha$, respectively.

\medskip

Let $C^0:=d_0(\bar C)$. For $\alpha\in  \REG \cap C^0$  define $C_\alpha$ as follows.   
\begin{itemize}
    \item Suppose that $\trace^{\eta_\alpha}(L_{\nu_\alpha},p_\alpha,\alpha)\cap A$ is  $\eta_\alpha$-stationary in $\alpha$. 
    \begin{itemize}
        \item If     $d_{\eta_\alpha}^\alpha(\trace^{\eta_\alpha}(L_{\nu_\alpha},p_\alpha,\alpha)\cap A)$ is $\eta_\alpha$-stationary in $\alpha$, then let $$C_\alpha = d_{\eta_\alpha}^\alpha(\trace^{\eta_\alpha}(L_{\nu_\alpha},p_\alpha,\alpha)\cap A)\cap D^\alpha(\eta_\alpha,\eta_\alpha),$$ 
        where $D^\alpha(\eta_\alpha,\eta_\alpha)$ is the club in $\alpha$ from Definition \ref{definition_canonical_clubs}.
    
    \item Otherwise,  $\alpha$ is not $(\eta_\alpha +1)$-stationary (by the inductive hypothesis on Theorem \ref{theorem_diagonal_traces_contain_xi_clubs_diagonal},  and Lemma \ref{lemma_club_characterization}). Since $\alpha$ is $\eta_\alpha$-stationary, let $S$ be the $<_L$-least  $\eta_\alpha$-stationary subset of $\alpha$ such that $d_{\eta_\alpha}^\alpha(S)\cap \alpha=\emptyset$, and put $C_\alpha =S$. 
    \end{itemize}
       
        \item Suppose $\trace^{\eta_\alpha}(L_{\nu_\alpha},p_\alpha,\alpha)\cap A$ is not  $\eta_\alpha$-stationary  in $\alpha$. 

\begin{itemize}
    \item Suppose  $\trace^{\eta_\alpha}(L_{\nu_\alpha},p_\alpha,\alpha)$ is $\eta_\alpha$-stationary in $\alpha$.   
    Let $$t_\alpha=p_\alpha\cup \{\trace^{\eta_\alpha}(L_{\nu_\alpha},p_\alpha,\alpha)\}$$ and let $\rho_\alpha$ be the least limit ordinal greater than  $\nu_\alpha$ such that $t_\alpha\in L_{\rho_\alpha}$ and $L_{\rho_\alpha}$ is $\Pi^1_{\eta_\alpha}$-correct at $\alpha$. Let $K_\alpha\in L_{\rho_\alpha}$ be the $<_L$-least set which is $\theta$-club in $\alpha$ for some $\theta<\eta_\alpha$, such that $\trace^{\eta_\alpha}(L_{\nu_\alpha},p_\alpha,\alpha)\cap A \cap K_\alpha =\emptyset$, and let $\theta_\alpha$ be the least such $\theta$. Further, suppose    $d_{\eta_\alpha}^\alpha(\trace^{\eta_\alpha}(L_{\rho_\alpha}, t_\alpha,\alpha)\cap K_\alpha)$ is $\eta_\alpha$-stationary in $\alpha$. Then let $$C_\alpha=d_{\eta_\alpha}^\alpha(\trace^{\eta_\alpha}(L_{\rho_\alpha}, t_\alpha,\alpha)\cap K_\alpha)\cap D^\alpha(\eta_\alpha,\eta_\alpha),$$
where, again, $D^\alpha(\eta_\alpha,\eta_\alpha)$ is the club in $\alpha$ from Definition \ref{definition_canonical_clubs}.

\item Otherwise,   $\alpha$ is not $(\eta_\alpha +1)$-stationary (by the inductive hypothesis on Theorem \ref{theorem_diagonal_traces_contain_xi_clubs_diagonal},  and Lemma \ref{lemma_club_characterization}). Since $\alpha$ is $\eta_\alpha$-stationary, let $S$ be the $<_L$-least  $\eta_\alpha$-stationary subset of $\alpha$ such that $d_{\eta_\alpha}^\alpha(S)\cap \alpha=\emptyset$, and put $C_\alpha =S$. 
\end{itemize}

\end{itemize}

\begin{claim}
\label{Main_Claim}
$\widetilde S= \<(C_\alpha,\eta_\alpha)\st\alpha\in \REG \cap  C^0\>$ is a $\square^{<\xi}_\kappa$-sequence.
\end{claim}

\begin{proof}
Clearly, for each $\alpha\in \REG \cap  C^0$, $\eta_\alpha< f^\kappa_{\xi}(\alpha)$. If $C_\alpha=S$, in either case of the definition of $C_\alpha$, then $C_\alpha$ is trivially an $\eta_\alpha$-club in $\alpha$ since it is $\eta_\alpha$-stationary in $\alpha$ and $d^\alpha_{\eta_\alpha}(S)=\emptyset$. Furthermore, in the remaining cases of the definition, $C_\alpha$ is $\eta_\alpha$-stationary by Lemma \ref{lemma_basic_facts}(7) (as $\eta_\alpha\geq1$), and $\eta_\alpha$-closed by Lemma \ref{lemma_basic_facts}(1),(4) and Lemma \ref{lemma_diagonal_transitivity}(1). Hence each $C_\alpha$ is $\eta_\alpha$-club in $\alpha$, and so it only remains to check the coherence property:
\begin{quote} for each $\alpha\in  \REG \cap C^0$ there is a club $D_\alpha^\cohere$ in $\alpha$ such that for every $\beta\in d_{\eta_\alpha}^\alpha(C_\alpha)\cap D_\alpha^\cohere$ we have $\beta\in  C^0$ with $\eta_\beta=f^\alpha_{\eta_\alpha}(\beta)$ and  $C_\beta =C_\alpha\cap \beta$.
\end{quote} 

\medskip
Let $\alpha\in \REG \cap C^0$. %We will define a club $C\subseteq \alpha$. 
%We will assume $\eta_\alpha\geq 1$ since the definition of $C$ will depend on this (for example,  clause (5) below would be slightly different when $\bar\zeta_\alpha=0$). 
Let $D_\alpha^\cohere$ be a club in $\alpha$ contained in $\bar{C}$ such that if $\beta\in D_\alpha^\cohere$ then the following hold:
%If $d^\alpha_{\eta_\alpha}(C_\alpha)\cap \alpha=\emptyset$, then the coherence property holds trivially. So, suppose $d^\alpha_{\eta_\alpha}(C_\alpha)\cap \alpha\neq\emptyset$.

\begin{enumerate}
\item\label{item_beta_in_C_p} If $\trace^{\eta_\alpha}(L_{\nu_\alpha}, p_\alpha ,\alpha)$ is $\eta_\alpha$-stationary, then $\beta\in d_0(C^\alpha_{\nu_\alpha , p_\alpha})$ where $C^\alpha_{\nu_\alpha , p_\alpha}$ is the $<_L$-least  club subset of $\alpha$ such that $\trace^{\eta_\alpha}(L_{\nu_\alpha}, p_\alpha ,\alpha)\cap C^\alpha_{\nu_\alpha, p_\alpha}$ is  $\eta_\alpha$-club in $\alpha$, which exist by Theorem \ref{theorem_diagonal_traces_contain_xi_clubs_diagonal}.
\item\label{item_beta_in_C_t} If $\trace^{\eta_\alpha}(L_{\rho_\alpha}, t_\alpha ,\alpha)$ is $\eta_\alpha$-stationary, then $\beta\in d_0( C^\alpha_{\rho_\alpha , t_\alpha})$ where $C^\alpha_{\rho_\alpha , t_\alpha}$ is the $<_L$-least  club subset of $\alpha$ such that $\trace^{\eta_\alpha}(L_{\rho_\alpha}, t_\alpha ,\alpha)\cap C^\alpha_{\rho_\alpha , t_\alpha}$ is a $\eta_\alpha$-club in $\alpha$, which exist by Theorem \ref{theorem_diagonal_traces_contain_xi_clubs_diagonal}.
%\item\label{item_beta_in_C_p_and_C_t} $\beta\in d_0(C_{p_\alpha}\cap C_{t_\alpha})$.
\item\label{item_expressibility} If $\beta$ is regular and uncountable, then for any set $W\subseteq \alpha$ we have
\[\text{$W$ is $f^\alpha_{\eta_\alpha}(\beta)$-stationary in $\beta$ if and only if }\<\beta,\in\>\models \Phi^\alpha_{\eta_\alpha}(W)\res^\alpha_\beta\]
and
\[\text{$W$ is $f^\alpha_{\eta_\alpha}(\beta)$-club in $\beta$ if and only if }\<\beta,\in\>\models \Psi^\alpha_{\eta_\alpha}(W)\res^\alpha_\beta\]
(see Lemma \ref{lemma_diagonal_expressibility_of_xi_stationarity}).

\item\label{item_double_restriction_is_single_restriction}  $(\varphi(B)\res^\kappa_\alpha)\res^\alpha_\beta=\varphi(B)\res^\kappa_\beta$ is a $\Pi^1_{f^\kappa_\xi(\beta)}$ sentence over $\<\alpha,\in\>$ (by  Lemma \ref{lemma_collapse_equals_restriction} and Proposition \ref{proposition_restriction_of_a_restriction}).   
\item\label{item_canonical_function_coherence1} If $\beta$ is regular and uncountable then $f^\alpha_{\eta_\alpha}\restriction \beta =f^\beta_{f^\alpha_{\eta_\alpha}(\beta)}$ (see Proposition \ref{corollary_crazy}).

\item\label{item(5)_restriction_is_subsentence} $\Phi_\alpha\res^\alpha_\beta$ is a $\Pi^1_{f^\alpha_{\zeta_\alpha}(\beta)+1}$ sub-sentence of $(\varphi(B)\res^\kappa_\alpha)\res^\alpha_\beta$ (see Lemma \ref{lemma_collapse_equals_restriction}).\footnote{We are assuming here that $\bar\zeta_\alpha=\zeta_\alpha+1$ is a successor ordinal (i.e., not $0$). The  case $\bar{\zeta}=0$ is similar and easier.}

\item\label{item_beta_in_trace_of_p_alpha} $\beta\in \trace_{\eta_\alpha}(L_{\nu_\alpha}, p_\alpha,\alpha)$\footnote{Note that $\trace_{\eta_\alpha}(L_{\nu_\alpha}, p_\alpha,\alpha)$ is a club subset of $\alpha$.} and the transitive collapse
\[\pi_\beta:L_{\nu_\alpha}\{p_\alpha,F^\alpha_{\eta_\alpha}(\beta),\{\alpha,\eta_\alpha\}\}\to L_{\bar\nu_\beta}\]
has the following properties.
\begin{enumerate}
    \item\label{item_p_alpha_collapse_of_eta_alpha} $\pi_\beta \restriction  \beta$ is the identity, $\pi_\beta (\alpha)=\beta$, $\pi_\beta (\eta_\alpha)=f^\alpha_{\eta_\alpha} (\beta)$ (see Remark \ref{remark_def_xi_trace})
    \item\label{item_p_alpha_collapse_of_sentence_is_restriction} $\pi_\beta(\psi)=\psi\res^\alpha_\beta$ for all $\Pi^1_{\eta_\alpha}$ sentences $\psi\in \textrm{dom}(\pi_\beta)$ over $\<\alpha,\in\>$ (see Lemma \ref{lemma_collapse_equals_restriction})

    \item \label{item_p_alpha_collapse_of_varphi_is_restriction} $\pi_\beta(\varphi(B)\res^\kappa_\alpha)=(\varphi(B)\res^\kappa_\alpha)\res^\alpha_\beta$ (even though the complexity of $\varphi(B)\res^\kappa_\alpha$ may not be $\Pi^1_{\eta_\alpha}$,  we can obtain this along with (\ref{item_p_alpha_collapse_of_sentence_is_restriction}) by intersecting the corresponding two clubs provided by Lemma \ref{lemma_collapse_equals_restriction}).
    \item\label{item_p_alpha_traces_cohere}
    If $\beta$ is regular and uncountable then \[\trace^{f^\alpha_{\eta_\alpha}(\beta)}(L_{\bar{\nu}_\beta}, \pi_\beta (p_\alpha), \beta)=\trace^{\eta_\alpha}(L_{\nu_\alpha}, p_\alpha ,\alpha)\cap\beta\]
    (by Lemma \ref{lemma_coherence_of_diagonal_pi1xi_traces}).
\end{enumerate}

\item\label{item_beta_in_trace_of_t_alpha} $\beta\in \trace_{\eta_\alpha}(L_{\rho_\alpha},t_\alpha,\alpha)$ and the transitive collapse \[\pi_\beta^*:L_{\rho_\alpha}\{t_\alpha,F^\alpha_{\eta_\alpha}(\beta)\cup \{\alpha,\eta_\alpha\}\}\to L_{\bar\rho_\beta},\] has the following properties.
\begin{enumerate}
    \item\label{item_t_alpha_collapse_of_eta_alpha} $\pi_\beta^* \restriction  \beta$ is the identity, $\pi^*_\beta (\alpha)=\beta$, $\pi_\beta^* (\eta_\alpha)=f^\alpha_{\eta_\alpha} (\beta)$ (see Remark \ref{remark_def_xi_trace})
    \item\label{item_t_alpha_collapse_of_sentence_is_restriction} $\pi_\beta^*(\psi)=\psi\res^\alpha_\beta$ for all $\Pi^1_{\eta_\alpha}$ sentences $\psi\in \textrm{dom}(\pi^*_\beta)$ over $\<\alpha,\in\>$ (see Lemma \ref{lemma_collapse_equals_restriction})

    \item \label{item_t_alpha_collapse_of_varphi_is_restriction} $\pi_\beta^*(\varphi(B)\res^\kappa_\alpha)=(\varphi(B)\res^\kappa_\alpha)\res^\alpha_\beta$ (again by Lemma \ref{lemma_collapse_equals_restriction}).
    \item\label{item_t_alpha_traces_cohere} 
    If $\beta$ is regular and uncountable then \[ \trace^{f^\alpha_{\eta_\alpha}(\beta)}(L_{\bar{\rho}_\beta}, \pi_\beta^\ast (t_\alpha), \beta)=\trace^{\eta_\alpha}(L_{\rho_\alpha}, t_\alpha ,\alpha)\cap\beta\]
    (by Lemma \ref{lemma_coherence_of_diagonal_pi1xi_traces}).
\end{enumerate}
\end{enumerate}

\medskip
Suppose $\beta\in d^\alpha_{\eta_\alpha}(C_\alpha)\cap D_\alpha^\cohere$. We will prove the following:  $\beta \in \trace^{\eta_\alpha}(L_{\nu_\alpha}, p_\alpha ,\alpha)$, $\beta\in \REG \cap C^0$, $\eta_\beta=f^\alpha_{\eta_\alpha}(\beta)$, and $C_\beta=C_\alpha\cap\beta$.

\medskip
To show that $\beta\in\trace^{\eta_\alpha}(L_{\nu_\alpha},p_\alpha,\alpha)$, suppose first that 
\[C_\alpha=d_{\eta_\alpha}^\alpha (\trace^{\eta_\alpha}(L_{\nu_\alpha},p_\alpha,\alpha)\cap A)\cap D^\alpha(\eta_\alpha,\eta_\alpha).\]
Since $\beta\in d^\alpha_{\eta_\alpha}(C_\alpha)\subseteq D^\alpha(\eta_\alpha,\eta_\alpha)$ (by Lemma \ref{lemma_basic_facts}(4)), it follows that 
\[\beta\in d^\alpha_{\eta_\alpha}(\trace^{\eta_\alpha}(L_{\nu_\alpha},p_\alpha,\alpha)\cap A)\] (by Lemma \ref{lemma_basic_facts}(1) and Lemma \ref{lemma_diagonal_transitivity}(1)), and so $\trace^{\eta_\alpha}(L_{\nu_\alpha},p_\alpha,\alpha)$   is $f^\alpha_{\eta_\alpha}(\beta)$-stationary in $\beta$. Since $\beta\in D_\alpha^\cohere\subseteq d_0(C^\alpha_{\nu_\alpha , p_\alpha})$ (by (\ref{item_beta_in_C_p})),  $\trace^{\eta_\alpha}(L_{\nu_\alpha}, p_\alpha ,\alpha)\cap C^\alpha_{\nu_\alpha ,p_\alpha}$ is an $\eta_\alpha$-club subset of $\alpha$ which is $f^\alpha_{\eta_\alpha}(\beta)$-stationary in $\beta$. Hence, $$\beta \in d^\alpha_{\eta_\alpha}(\trace^{\eta_\alpha}(L_{\nu_\alpha}, p_\alpha ,\alpha)\cap C^\alpha_{\nu_\alpha ,p_\alpha})\subseteq \trace^{\eta_\alpha}(L_{\nu_\alpha}, p_\alpha ,\alpha)\cap C^\alpha_{\nu_\alpha ,p_\alpha}$$
and so $\beta\in\trace^{\eta_\alpha}(L_{\nu_\alpha},p_\alpha,\alpha)$. Since $\alpha$ is regular, $\pi_\beta(\alpha)=\beta$ (by (\ref{item_p_alpha_collapse_of_eta_alpha})) and $\beta\in\trace^{\eta_\alpha}(L_{\nu_\alpha},p_\alpha,\alpha)$, by elementarity and correctness $\beta$ is also regular and uncountable.

Now suppose that $C_\alpha=d_{\eta_\alpha}^\alpha (\trace^{\eta_\alpha}(L_{\rho_\alpha},t_\alpha,\alpha)\cap K_\alpha)\cap D^\alpha(\eta_\alpha,\eta_\alpha)$. As in the previous case, since $\beta\in d^\alpha_{\eta_\alpha}(C_\alpha)$ and $d^\alpha_{\eta_\alpha}(C_\alpha)\subseteq D^\alpha(\eta_\alpha,\eta_\alpha)$ (by Lemma \ref{lemma_basic_facts}(4)), it follows that $\beta\in d^\alpha_{\eta_\alpha}(\trace^{\eta_\alpha}(L_{\rho_\alpha},t_\alpha,\alpha)\cap K_\alpha)$ (by Lemma \ref{lemma_basic_facts}(1) and Lemma \ref{lemma_diagonal_transitivity}(1)), and so $\trace^{\eta_\alpha}(L_{\rho_\alpha},t_\alpha,\alpha)$ is $f^\alpha_{\eta_\alpha}(\beta)$-stationary in $\beta$. Since $\beta \in D^\cohere_\alpha \subseteq d_0(C^\alpha_{\rho_\alpha , t_\alpha})$ (by (\ref{item_beta_in_C_t})),  $\trace^{\eta_\alpha}(L_{\rho_\alpha},t_\alpha,\alpha)\cap C^\alpha_{\rho_\alpha , t_\alpha}$ is an $\eta_\alpha$-club subset of $\alpha$ which is $f^\alpha_{\eta_\alpha}(\beta)$-stationary in $\beta$. Hence, 
$$\beta \in d^\alpha_{\eta_\alpha}(\trace^{\eta_\alpha}(L_{\rho_\alpha}, t_\alpha ,\alpha)\cap C^\alpha_{\rho_\alpha ,t_\alpha})\subseteq \trace^{\eta_\alpha}(L_{\rho_\alpha}, t_\alpha ,\alpha)\cap C^\alpha_{\rho_\alpha ,t_\alpha}$$
and so $\beta\in\trace^{\eta_\alpha}(L_{\rho_\alpha},t_\alpha,\alpha)$. Let    \begin{align*}\pi^*:L_{\rho_\alpha}\{t_\alpha \cup F^\alpha_{\eta_\alpha}(\beta) \cup\{\alpha,\eta_\alpha\}\}\to L_{\bar\rho_\beta}\end{align*} be the transitive collapse. Then, by (\ref{item_t_alpha_collapse_of_eta_alpha}) we have $\pi^\ast(\alpha)=\beta$ and $\pi^\ast(\eta_\alpha)=f^\alpha_{\eta_\alpha}(\beta)$. Furthermore, $L_{\bar{\rho}_\beta}$ is $\Pi^1_{f^\alpha_{\eta_\alpha}(\beta)}\cap L_{\bar\rho_\beta}$-correct at $\beta$. Since $\alpha$ is regular and $\pi^\ast(\alpha)=\beta$, by elementarity and correctness $\beta$ is also regular and uncountable.

Since $C^\alpha_{\nu_\alpha , p_\alpha}$ is the $<_L$-least  club subset of $\alpha$ such that $\trace^{\eta_\alpha}(L_{\nu_\alpha}, p_\alpha ,\alpha)\cap C^\alpha_{\nu_\alpha, p_\alpha}$ is  $\eta_\alpha$-club in $\alpha$, and since $L_{\rho_\alpha}$ is $\Pi^1_{\eta_\alpha}$-correct at $\alpha$ and contains $\trace^{\eta_\alpha}(L_{\nu_\alpha},p_\alpha, \alpha)$, we have that $C^\alpha_{\nu_\alpha , p_\alpha}\in L_{\rho_\alpha}$. Thus,  $\trace^{\eta_\alpha}(L_{\nu_\alpha},p_\alpha,\alpha)\cap C^\alpha_{\nu_\alpha ,p_\alpha}$ is an  $\eta_\alpha$-club subset of $\alpha$ that belongs to $L_{\rho_\alpha}$. By the $\Pi^1_{\eta_\alpha}$-correctness of $L_{\rho_\alpha}$ at $\alpha$,  
\[L_{\rho_\alpha}\models\text{``$\<\alpha,\in\>\models \Phi^\alpha_{\eta_\alpha}(\trace^{\eta_\alpha}(L_{\nu_\alpha},p_\alpha,\alpha)\cap C^\alpha_{\nu_\alpha , p_\alpha})$''}.\]
By (\ref{item_t_alpha_collapse_of_sentence_is_restriction}) we see that 
\[\pi^*(\Phi^\alpha_{\eta_\alpha}(\trace^{\eta_\alpha}(L_{\nu_\alpha},p_\alpha,\alpha)\cap C^\alpha_{\nu_\alpha ,p_\alpha})=\Phi^\alpha_{\eta_\alpha}(\trace^{\eta_\alpha}(L_{\nu_\alpha},p_\alpha,\alpha)\cap C^\alpha_{\nu_\alpha ,p_\alpha})\res^\alpha_\beta,\]
and then by elementarity
\[L_{\bar\rho_\alpha}\models\text{``$\<\beta,\in\>\models \Phi^\alpha_{\eta_\alpha}(\trace^{\eta_\alpha}(L_{\nu_\alpha},p_\alpha,\alpha)\cap C^\alpha_{\nu_\alpha ,p_\alpha})\res^\alpha_\beta$''}.\]
Since $\beta$ is regular in the present case, by (\ref{item_expressibility}) it now follows that $\trace^{\eta_\alpha}(L_{\nu_\alpha},p_\alpha,\alpha)\cap C^\alpha_{\nu_\alpha ,p_\alpha} \cap\beta$ is $f^\alpha_{\eta_\alpha}(\beta)$-stationary in $\beta$, and so  since $\trace^{\eta_\alpha}(L_{\nu_\alpha}, p_\alpha ,\alpha)\cap C^\alpha_{\nu_\alpha ,p_\alpha}$ is an $\eta_\alpha$-club subset of $\alpha$, $$\beta \in d^\alpha_{\eta_\alpha}(\trace^{\eta_\alpha}(L_{\nu_\alpha}, p_\alpha ,\alpha)\cap C^\alpha_{\nu_\alpha ,p_\alpha})\subseteq \trace^{\eta_\alpha}(L_{\nu_\alpha}, p_\alpha ,\alpha)\cap C^\alpha_{\nu_\alpha ,p_\alpha}$$ which yields  $\beta\in \trace^{\eta_\alpha}(L_{\nu_\alpha},p_\alpha,\alpha)$.

In both cases above, we showed that $\beta$ is regular, thus, to show that $\beta\in \REG \cap  C^0$, it suffices to check that $\beta\in C^0$. Let $$\pi: L_{\nu_\alpha}\{p_\alpha\cup F^\alpha_{\eta_\alpha}(\beta)\cup\{\alpha,\eta_\alpha\}\}\to L_{\bar\nu_\beta}$$ be the transitive collapse. Then by (\ref{item_p_alpha_collapse_of_eta_alpha}), $\pi(\alpha)=\beta$ and $\pi(\eta_\alpha)=f^\alpha_{\eta_\alpha}(\beta)$. So, since $\beta\in \trace^{\eta_\alpha}(L_{\nu_\alpha},p_\alpha,\alpha)$, $L_{\bar\nu_\beta}$ is $\Pi^1_{\eta_\alpha}$-correct at $\beta$. Since $\bar C$ is unbounded in $\alpha$, by elementarity $\bar C$ is unbounded in $\beta$, hence $\beta\in d_0(\bar C)=C^0$.

%The Mahloness of $\alpha$ can be expressed by a $\Pi_1^1$ sentence over $\langle \alpha, \in\rangle$, and since $\alpha \in L_{\nu_\alpha}$ and $\eta_\alpha \geq 1$, by the $\Pi^1_{\eta_\alpha}$-correctness of $L_{\nu_\alpha}$ and $L_{\bar\nu_\beta}$, and the elementarity of $\pi$, it follows that   $\beta$ is Mahlo. 

To verify the desired coherence property  we will first show that $\alpha$ and $\beta$ must fall into the same case (Case (i) or Case (ii) above).

Suppose $\alpha$ is in Case (i). Then $A\cap \alpha$ is $\zeta_\alpha$-stationary in $\alpha$ (hence $\zeta_\alpha\leq\bar\eta_\alpha$), and if $\zeta_\alpha=\bar\eta_\alpha$, then $Y_\alpha<_{L}D_\alpha$. Furthermore, $\eta_\alpha=\zeta_\alpha$ and $X_\alpha=\{\Phi_\alpha,Y_\alpha\}$ where $\Phi_\alpha=\forall X\psi_{\zeta_\alpha}(X,B\cap\alpha)$ is the $<_L$-least false $\Pi^1_{\zeta_\alpha+1}$-sub-sentence of $\varphi(B)\res^\kappa_\alpha$ witnessed by $Y_\alpha$. Let us argue that $\zeta_\beta\leq \pi(\zeta_\alpha)$. Since $\eta_\alpha=\max(\zeta_\alpha,1)$ and $\pi(\eta_\alpha)=f^\alpha_{\eta_\alpha}(\beta)$ (by \ref{item_p_alpha_collapse_of_eta_alpha}), we must show that $\zeta_\beta\leq f^\alpha_{\zeta_\alpha}(\beta)$. Since $\<\alpha,\in\>\models\lnot\psi_{\zeta_\alpha}(Y_\alpha,B\cap\alpha)$ and $\lnot\psi_{\zeta_\alpha}(Y_\alpha,B\cap\alpha)\in L_{\nu_\alpha}$, it follows, by correctness and elementarity, that 
\[\<\beta,\in\>\models \pi(\lnot\psi_{\zeta_\alpha}(Y_\alpha,B\cap\alpha)).\] Hence, by (\ref{item_p_alpha_collapse_of_sentence_is_restriction}), we have
\[\<\beta,\in\>\models \lnot(\forall X \psi_{\zeta_\alpha}(X,B\cap\alpha)\res^\alpha_\beta).\]
Since by (\ref{item(5)_restriction_is_subsentence}), $\forall X \psi_{\zeta_\alpha}(X,B\cap\alpha)\res^\alpha_\beta$ is a $\Pi^1_{f^\alpha_{\zeta_\alpha}(\beta)+1}$-sub-sentence of $(\varphi(B)\res^\kappa_\alpha)\res^\alpha_\beta=\varphi(B)\res^\kappa_\beta$ that is false in $\<\beta,\in\>$, the minimality of $\bar\zeta_\beta=\zeta_\beta+1$ implies that
\[\zeta_\beta\leq f^\alpha_{\zeta_\alpha}(\beta).\]

Suppose, for the sake of contradiction that $\beta$ is in Case (ii). So, $\eta_\beta=\max(\bar\eta_\beta,1)$ and $X_\beta=D_\beta$. Let us assume $\eta_\beta=\bar\eta_\beta$. From the definition of Case (ii), we see that $A\cap\beta$ is not $\zeta_\beta$-stationary in $\beta$ (so $\zeta_\beta>\bar\eta_\beta$) or $\zeta_\beta=\bar\eta_\beta$ and $Y_\beta\not<_LD_\beta$. Suppose $A\cap\beta$ is not $\zeta_\beta$-stationary in $\beta$. Since $\zeta_\beta\leq f^\alpha_{\zeta_\alpha}(\beta)=f^\alpha_{\eta_\alpha}(\beta)$, of course, it also follows that $A\cap\beta$ is not $f^\alpha_{\eta_\alpha}(\beta)$-stationary in $\beta$. Since $\pi(\Phi^\alpha_{\eta_\alpha}(X))=\Phi^\alpha_{\eta_\alpha}(X)\res^\alpha_\beta\in L_{\bar\nu_\beta}$ (by (\ref{item_p_alpha_collapse_of_sentence_is_restriction})), we have by (\ref{item_expressibility}) and the $\Pi^1_{f^\alpha_{\eta_\alpha}(\beta)}\cap L_{\bar\nu_\beta}$-correctness of $L_{\bar\nu_\beta}$ at $\beta$ that
\[L_{\bar\nu_\beta}\models\text{``$\<\beta,\in\>\models \lnot\Phi^\alpha_{\eta_\alpha}(A\cap\beta)\res^\alpha_\beta$''}.\]
Then, by elementarity of $\pi$ and by the $\Pi^1_{\eta_\alpha}\cap L_{\nu_\alpha}$-correctness of $L_{\nu_\alpha}$ at $\alpha$, we have that $\<\alpha,\in\>\models \lnot\Phi^\alpha_{\eta_\alpha}(A\cap \alpha)$, and hence $A\cap\alpha$ is not $\eta_\alpha$-stationary in $\alpha$. But this contradicts the fact that $A$ is $\zeta_\alpha$-stationary in $\alpha$ and $\eta_\alpha=\zeta_\alpha$. Suppose that the second alternative of $\beta$ being in Case (ii) holds; that is, suppose $\zeta_\beta=\bar\eta_\beta$ and $Y_\beta\not<_LD_\beta$. Then we have $\zeta_\beta=\bar\eta_\beta\leq f^\alpha_{\eta_\alpha}(\beta)=f^\alpha_{\zeta_\alpha}(\beta)$. Notice that we must have $\bar\eta_\beta=f^\alpha_{\eta_\alpha}(\beta)$ because otherwise, $\bar\eta_\beta<f^\alpha_{\eta_\alpha}(\beta)$, and arguing as before, the fact that $A\cap\beta$ is not $f^\alpha_{\eta_\alpha}(\beta)$-stationary in $\beta$ implies that $A\cap\alpha$ is not $\eta_\alpha$-stationary in $\alpha$, a contradiction. Thus
\[\zeta_\beta=\bar\eta_\beta= f^\alpha_{\eta_\alpha}(\beta)=f^\alpha_{\zeta_\alpha}(\beta).\]
Since $\pi(\zeta_\alpha)=f^\alpha_{\zeta_\alpha}(\beta)=\zeta_\beta$ (by  (\ref{item_p_alpha_collapse_of_eta_alpha})), it follows that $\pi(\Phi_\alpha)$ is the $<_L$-least false $\Pi^1_{\zeta_\beta}$-sub-sentence of $\pi(\varphi(B)\res^\kappa_\alpha))=(\varphi(B)\res^\kappa_\alpha)\res^\alpha_\beta=\varphi(B)\res^\kappa_\beta$. Hence, the sentence $\forall X\psi_{\zeta_\beta}(X,B\cap\beta)=\Phi_\beta=\pi(\Phi_\alpha)\in L_{\bar\nu_\beta}$ is an element of $L_{\bar\nu_\beta}$. Therefore, by correctness and elementarity it follows that $\pi(Y_\alpha)=Y_\beta$ is the $<_L$-least witness to the fact that $\<\beta,\in\>\models\lnot\forall X\psi_{\zeta_\beta}(X,B\cap\beta)$. Therefore $Y_\beta\in L_{\bar\nu_\beta}$, and because we are assuming the second alternative of Case (ii) applies to $\beta$, we have $Y_\beta\not<_L D_\beta$, and therefore $D_\beta\leq_L Y_\beta$. Hence $D_\beta\in L_{\bar\nu_\beta}$.  Recall that, since $\alpha$ is in Case (i) we have $\zeta_\alpha\leq\bar\eta_\alpha$. Using the fact that $\pi(\Psi^\alpha_{\eta_\alpha}(X))=\Psi^\alpha_{\eta_\alpha}(X)\res^\alpha_\beta\in L_{\bar\nu_\beta}$, and using (\ref{item_expressibility}), by correctness and elementarity, it follows that $\pi^{-1}(D_\beta)$ is a $\zeta_\alpha$-stationary subset of $\alpha$ with $d^\alpha_{\zeta_\alpha}(D_\alpha)\cap A\cap\alpha=\emptyset$. Hence, $\zeta_\alpha=\bar\eta_\alpha$, and since $\alpha$ is in Case (i), it follows that $Y_\alpha<_L D_\alpha$. This is a contradiction because $\pi(Y_\alpha)=Y_\beta$, $\pi(D_\alpha)=D_\beta$ and $Y_\beta\not <_L D_\beta$. This shows that $\alpha$ is in Case (i).

Now let us suppose that Case (ii) applies to $\alpha$. Then $\eta_\alpha=\max(\bar\eta_\alpha,1)$ and $X_\alpha=D_\alpha$. Since a similar argument works for the case where $\bar\eta_\alpha=0$ and $\eta_\alpha=1$, let us assume that $\eta_\alpha=\bar\eta_\alpha$. Since $A\cap\alpha,D_\alpha,\Phi^\alpha_{\eta_\alpha}(X),\Psi^\alpha_{\eta_\alpha}(X)\in L_{\nu_\alpha}$, and $A\cap \alpha$ is $\eta_\alpha$-stationary in $\alpha$, it follows, using (\ref{item_expressibility}), as well as the $\Pi^1_{\eta_\alpha}$-correctness of $L_{\nu_\alpha}$, the $\Pi^1_{f^\alpha_{\eta_\alpha}(\beta)}$-correctness of $L_{\bar\nu_\beta}$ and the elementarity of $\pi$, that $\pi(A)=A\cap\beta$ is $f^\alpha_{\eta_\alpha}(\beta)$-stationary in $\beta$, and  $\pi(D_\alpha)=D_\alpha\cap\beta$ is the $<_L$-least $f^\alpha_{\eta_\alpha}(\beta)$-stationary set in $\beta$ with $d^\beta_{f^\alpha_{\eta_\alpha}(\beta)}(D_\alpha)\cap A\cap \beta=\emptyset$.  Hence, $\bar{\eta}_\beta = f^\alpha_{\eta_\alpha}(\beta)=f^\alpha_{\bar\eta_\alpha}(\beta)$, and moreover, by $<_L$-minimality, $\pi(X_\alpha)=\pi(D_\alpha)=D_\beta$.

It remains to show that $\beta$ is in Case (ii). Since $\alpha$ is in Case (ii), either $A\cap\alpha$ is not $\zeta_\alpha$-stationary in $\alpha$ (hence $\eta_\alpha=\bar\eta_\alpha <\zeta_\alpha$), or $\zeta_\alpha =\bar{\eta}_\alpha=\eta_\alpha$ and $Y_\alpha \not <_L D_\alpha$. Hence $\eta_\alpha=\bar\eta_\alpha\leq\zeta_\alpha$. To show that $\beta$ is also in Case (ii), suppose for a contradiction it is in Case (i).    Then $\eta_\beta= \zeta_\beta \leq \bar{\eta}_\beta$. Suppose first that $\zeta_\beta <\bar\eta_\beta$. Then $\bar\zeta_\beta =\zeta_\beta +1 < f^\alpha_{\eta_\alpha}(\beta)$, and since
$$\langle \beta ,\in \rangle \models \neg \forall X \psi_{\zeta_\beta}(X,B\cap \beta),$$ it follows by $\Pi^1_{f^\alpha_{\eta_\alpha}(\beta)}$-correctness of $L_{\bar\nu_\beta}$ at $\beta$, elementarity of $\pi$ and $\Pi^1_{\eta_\alpha}$-correctness of $L_{\nu_\alpha}$ at $\alpha$, that
$$\langle \alpha ,\in\rangle \models \neg\pi^{-1}( \forall X \psi_{\zeta_\beta}(X, B\cap \beta)).$$
But since $\pi^{-1}(\zeta_\beta)<\pi^{-1}(f^\alpha_{\eta_\alpha}(\beta))=\eta_\alpha\leq\zeta_\alpha$, this contradicts the minimality of $\bar\zeta_\alpha$.
Now suppose $\zeta_\beta = \bar{\eta}_\beta$. Since $\beta$ is in Case (i),  it follows that  $Y_\beta <_L D_\beta$, and since $D_\beta \in L_{\bar\nu_\beta}$, we also have $Y_\beta \in L_{\bar\nu_\beta}$. 
Thus we have
$$\langle \beta ,\in \rangle \models \neg  \psi_{\zeta_\beta}(Y_\beta,B\cap \beta),$$ and so by correctness and elementarity, 
\begin{align}
    \langle \alpha ,\in\rangle \models \neg  \pi^{-1}(\psi_{\zeta_\beta}(Y_\beta, B\cap \alpha)).\label{equation_case_ii_contradiction_diagonal}
\end{align}
Recall that $\zeta_\beta = \bar\eta_\beta =f^\alpha_{\bar\eta_\alpha}(\beta)=f^\alpha_{\eta_\alpha}(\beta)$ and $\eta_\alpha\leq\zeta_\alpha$. If $\bar\eta_\alpha <\zeta_\alpha$ (as in the first alternative of Case (ii)), (\ref{equation_case_ii_contradiction_diagonal}) provides a contradiction to the minimality of $\bar\zeta_\alpha$. If $\bar{\eta}_\alpha=\zeta_\alpha$, then because $\alpha$ is in Case (ii), we have that $\zeta_\alpha=\bar\eta_\alpha$ and $Y_\alpha \not <_L D_\alpha$. However, under these assumptions, using correctness and elementarity we have $\pi^{-1}(Y_\beta)=Y_\alpha$, which implies that
$$Y_\beta = \pi(Y_\alpha) \not <_L \pi(D_\alpha)=D_\beta$$
again yielding a contradiction. This shows that $\beta$ is in Case (ii).

Let us show next that 
$\pi (p_\alpha)=p_\beta$. Observe that $\pi (\alpha)=\beta$, $\pi (A\cap\alpha)=A\cap\beta$,  $\pi (B\cap\alpha)=B\cap\beta$, and $\pi(\bar{C}\cap \alpha)=\bar{C}\cap \beta$. Since $\beta\in C^\cohere_\alpha$ we have by (\ref{item_p_alpha_collapse_of_eta_alpha}) that $\pi (\eta_\alpha)=f^\alpha_{\eta_\alpha}(\beta)$ and \begin{align*}
\pi (\varphi(B)\res^\kappa_\alpha)&=(\varphi(B)\res^\kappa_\alpha)\res^\alpha_\beta\tag{by (\ref{item_p_alpha_collapse_of_varphi_is_restriction})}\\
  &= \varphi(B)\res^\kappa_\beta.\tag{by (\ref{item_double_restriction_is_single_restriction})}
\end{align*} 
Similarly, using (\ref{item_p_alpha_collapse_of_eta_alpha}) and (\ref{item_p_alpha_collapse_of_sentence_is_restriction}), we see that 
\begin{align*}
    \pi (\Phi^\alpha_{\eta_\alpha}(X))&=\Phi^\alpha_{\eta_\alpha}(X)\res^\alpha_\beta =\Phi^\beta_{f^\alpha_{\eta_\alpha}(\beta)}(X)
\end{align*}
and
\begin{align*}
    \pi (\Psi^\alpha_{\eta_\alpha}(X))&=\Psi^\alpha_{\eta_\alpha}(X)\res^\alpha_\beta =\Psi^\beta_{f^\alpha_{\eta_\alpha}(\beta)}(X).
\end{align*}
In order to prove that $\pi (p_\alpha)=p_\beta$, it only remains to show that $\eta_\beta=f^\alpha_{\eta_\alpha}(\beta)$ and $\pi (X_\alpha)=X_\beta$. As shown above,  $\alpha$ and $\beta$ are either both in Case (i) or both in Case (ii). By using correctness and elementarity, an argument similar to those in the previous paragraphs, shows that if $\alpha$ and $\beta$ are both in Case (i), then $\pi(X_\alpha)=\{\pi(Y_\alpha),\pi(\Phi_\alpha)\}=\{Y_\beta,\Phi_\beta\}=X_\beta$ and $\pi(\eta_\alpha)=f^\alpha_{\eta_\alpha}(\beta)=\eta_\beta$. Similarly, if $\alpha$ and $\beta$ are both in Case (ii), then it follows that $\pi(X_\alpha)=\pi(D_\alpha)=D_\beta$ and $\pi(\eta_\alpha)=f^\alpha_{\eta_\alpha}(\beta)=\eta_\beta$.

\medskip

Now let us show that $\bar\nu_\beta=\nu_\beta$. We have that $p_\beta=\pi (p_\alpha)\in L_{\bar\nu_\beta}$ and $L_{\bar\nu_\beta}$ is $\Pi^1_{\eta_\beta}\cap L_{\bar\nu_\beta}$-correct at $\beta$ (because $\beta\in\trace^{\eta_\alpha}(L_{\nu_\alpha},p_\alpha,\alpha)$ and $\pi (\eta_\alpha)=f^\alpha_{\eta_\alpha}(\beta)=\eta_\beta$), so we only need to check the minimality requirement. Fix a limit ordinal $\gamma$ with $\beta<\gamma<\bar\nu_\beta$ and $p_\beta\in L_\gamma$. 
We must show that $L_\gamma$ is not $\Pi^1_{\eta_\beta}\cap L_\gamma$-correct at $\beta$. Let $\gamma'$ be such that $\pi (\gamma')=\gamma$. Then $\alpha<\gamma'<\nu_\alpha$ and note that, by minimality of $\nu_\alpha$, $L_{\gamma'}$ is not $\Pi^1_{\eta_\alpha}\cap L_{\gamma'}$-correct at $\alpha$. Let $\Phi$ the the $<_L$-least
 $\Pi^1_{\eta_\alpha}$ sentence over $\<\alpha,\in\>$ in $L_{\gamma'}$ such that $\Phi\in L_{\gamma'}$ and 
\begin{align}
    L_{\gamma'}\models ``\langle \alpha,\in\rangle \models\Phi"  \quad \mbox{ and } \quad \langle \alpha,\in\rangle \models\lnot\Phi.\label{equation_gamma_prime}
\end{align}
Thus, by the $\Pi^1_{\eta_\alpha}\cap L_{\nu_\alpha}$-correctness of $L_{\nu_\alpha}$ at $\alpha$, the model $L_{\nu_\alpha}$ satisfies (\ref{equation_gamma_prime}) and hence by elementarity so does $\text{dom}(\pi )=L_{\nu_\alpha}\{p_\alpha\cup F^\alpha_{\eta_\alpha}(\beta)\cup\{\alpha,\eta_\alpha\}\}$. Now, by elementarity of $\pi$ and by the $\Pi^1_{\eta_\beta}\cap L_{\bar\nu_\beta}$-correctness of $L_{\bar\nu_\beta}$ at $\beta$ we see that 
$$L_{\gamma}\models ``\langle \beta,\in\rangle \models\pi(\Phi)"  \quad \mbox{ and } \quad \langle \beta,\in\rangle \models\lnot\pi(\Phi),$$ which shows that $L_\gamma$ is not $\Pi^1_{\eta_\beta}\cap L_\gamma$-correct at $\beta$.

\medskip

Finally we must show that $C_\beta=C_\alpha\cap\beta$.
From the definition of $C_\alpha$, there are two cases to consider:
\begin{enumerate}[label=(\Alph*)]
    \item\label{item_first_case_for_coherence}  $\trace^{\eta_\alpha}(L_{\nu_\alpha},p_\alpha,\alpha)\cap A$ and     $d_{\eta_\alpha}^\alpha(\trace^{\eta_\alpha}(L_{\nu_\alpha},p_\alpha,\alpha)\cap A)$ are $\eta_\alpha$-stationary in $\alpha$, and $$C_\alpha = d_{\eta_\alpha}^\alpha(\trace^{\eta_\alpha}(L_{\nu_\alpha},p_\alpha,\alpha)\cap A)\cap D^\alpha(\eta_\alpha,\eta_\alpha).$$
    \item \label{item_second_case_for_coherence} $\trace^{\eta_\alpha}(L_{\nu_\alpha},p_\alpha,\alpha)\cap A$ is not  $\eta_\alpha$-stationary  in $\alpha$, both $\trace^{\eta_\alpha}(L_{\nu_\alpha},p_\alpha,\alpha)$ and $d_{\eta_\alpha}^\alpha(\trace^{\eta_\alpha}(L_{\rho_\alpha}, t_\alpha,\alpha)\cap K_\alpha)$ are $\eta_\alpha$-stationary in $\alpha$, and  $$C_\alpha=d_{\eta_\alpha}^\alpha(\trace^{\eta_\alpha}(L_{\rho_\alpha}, t_\alpha,\alpha)\cap K_\alpha)\cap D^\alpha(\eta_\alpha,\eta_\alpha).$$
\end{enumerate}

First, suppose \ref{item_first_case_for_coherence} holds. 
Since $\pi(p_\alpha)=p_\beta$, $\pi(\eta_\alpha)=f^\alpha_{\eta_\alpha}(\beta)=\eta_\beta$, $\bar\nu_\beta=\nu_\beta$ and $\beta\in D_\alpha^\cohere$, it follows by (\ref{item_p_alpha_traces_cohere}) that 
\begin{align} \trace^{\eta_\beta}(L_{\nu_\beta},p_\beta,\beta)=  \trace^{\eta_\alpha}(L_{\nu_\alpha},p_\alpha,\alpha)\cap\beta. \label{equation_p_alpha_cohere}
\end{align}
Moreover, by (\ref{item_canonical_function_coherence1}), 
\begin{align}
f^\alpha_{\eta_\alpha}\restriction \beta =f^\beta_{f^\alpha_{\eta_\alpha}(\beta)}=f^\beta_{\eta_\beta}.\label{equation_can_cohere}
\end{align}
Since 
\begin{align*}
\beta\in d^\alpha_{\eta_\alpha}(C_\alpha)
    &=d^\alpha_{\eta_\alpha}(d^\alpha_{\eta_\alpha}(\trace^{\eta_\alpha}(L_{\nu_\alpha},p_\alpha,\alpha)\cap A)\cap D^\alpha(\eta_\alpha,\eta_\alpha))\\
    &\subseteq d^\alpha_{\eta_\alpha}(d^\alpha_{\eta_\alpha}(\trace^{\eta_\alpha}(L_{\nu_\alpha},p_\alpha,\alpha)\cap A))\cap D^\alpha(\eta_\alpha,\eta_\alpha)\\
    &\subseteq d^\alpha_{\eta_\alpha}(\trace^{\eta_\alpha}(L_{\nu_\alpha},p_\alpha,\alpha)\cap A),\tag{by Lemma \ref{lemma_diagonal_transitivity}}
\end{align*} 
we see that $\trace^{\eta_\alpha}(L_{\nu_\alpha},p_\alpha,\alpha)\cap A$ and $d^\alpha_{\eta_\alpha}(\trace^{\eta_\alpha}(L_{\nu_\alpha},p_\alpha,\alpha)\cap A)$ are both $f^\alpha_{\eta_\alpha}(\beta)$-stationary in $\beta$. Thus, from (\ref{equation_p_alpha_cohere}) and the fact that $\eta_\beta=f^\alpha_{\eta_\alpha}(\beta)$, it follows that $\trace^{\eta_\beta}(L_{\nu_\beta},p_\beta,\beta)\cap A$ is $\eta_\beta$-stationary in $\beta$. Using (\ref{equation_p_alpha_cohere}) and (\ref{equation_can_cohere}) we obtain
\[d_{\eta_\beta}^\beta(\trace^{\eta_\beta}(L_{\nu_\beta}, p_\beta ,\beta)\cap A) =d_{\eta_\alpha}^\alpha(\trace^{\eta_\alpha}(L_{\nu_\alpha}, p_\alpha ,\alpha)\cap A)\cap\beta,\]
and thus we see that $d_{\eta_\beta}^\beta(\trace^{\eta_\beta}(L_{\nu_\beta}, p_\beta ,\beta)\cap A)$ is $\eta_\beta$-stationary in $\beta$.  Hence, by definition of $C_\beta$ we have,
$$C_\beta = d_{\eta_\beta}^\beta( \trace^{\eta_\beta}(L_{\nu_\beta}, p_\beta ,\beta) \cap A)\cap D^\beta(\eta_\beta,\eta_\beta),$$ and therefore,
\begin{align*}
C_\beta &= d_{\eta_\beta}^\beta(\trace^{\eta_\beta}(L_{\nu_\beta}, p_\beta ,\beta)\cap A)\cap D^\beta(\eta_\beta,\eta_\beta)\tag{defn. of $C_\beta$}\\
    &=d_{\eta_\alpha}^\alpha(\trace^{\eta_\alpha}(L_{\nu_\alpha}, p_\alpha ,\alpha)\cap A)\cap D^\alpha(\eta_\alpha,\eta_\alpha)\cap\beta \tag{by (\ref{equation_p_alpha_cohere}), (\ref{equation_can_cohere}) and Lemma \ref{lemma_coherent_clubs}}\\
    &=C_\alpha \cap \beta.
\end{align*}

%===to be removed=== First, suppose \ref{item_first_case_for_coherence} holds. Then, since $\beta\in d^\alpha_{\eta_\alpha}(C_\alpha)$ we have that $\trace^{\eta_\alpha}(L_{\nu_\alpha},p_\alpha,\alpha)\cap A$ and $d^\alpha_{\eta_\alpha}(  \trace^{\eta_\alpha}(L_{\nu_\alpha}, p_\alpha ,\alpha)\cap A)$ are  both $\eta_\alpha$-stationary in $\beta$.    Hence, by definition, $$C_\beta = d_{\eta_\beta}^\beta( \trace^{\eta_\beta}(L_{\nu_\beta}, p_\beta ,\beta) \cap A).$$ Now letting $D:=D^\beta$, where $D^\beta$ is as in (\ref{item_p_alpha_traces_cohere}),  we have \begin{align*} C_\beta\cap D &= d_{\eta_\beta}^\beta(\trace^{\eta_\beta}(L_{\nu_\beta}, p_\beta ,\beta)\cap A)\cap D \tag{defn. of $C_\beta$}\\ &=d_{\eta_\alpha}^\alpha(\trace^{\eta_\alpha}(L_{\nu_\alpha}, p_\alpha ,\alpha)\cap A) \cap D \tag{by (\ref{item_p_alpha_traces_cohere})}\\ &=C_\alpha \cap D.\end{align*}

Now suppose \ref{item_second_case_for_coherence} holds. We already showed that $\beta \in \trace^{\eta_\alpha}(L_{\rho_\alpha}, t_\alpha ,\alpha)$. Since $\nu_\alpha$ is  first-order definable from $\alpha$ in the model $L_{\rho_\alpha}$, and since $ \pi^\ast(\alpha)=\beta$ and $L_{\bar{\rho}_\beta}$ is $\Pi^1_{\eta_\beta}$-correct at $\beta$, by elementarity we have that $\pi^\ast (\nu_\alpha)=\nu_\beta$. Moreover, as in the case of $\pi_\beta$ we can show that $\pi^\ast(p_\alpha)=p_\beta$ and $\pi^\ast(\eta_\alpha)=\eta_\beta$. Hence, $\pi^\ast(\trace^{\eta_\alpha}(L_{\nu_\alpha}, p_\alpha ,\alpha))=\trace^{\eta_\beta}(L_{\nu_\beta}, p_\beta,\beta)$, and therefore $\pi^\ast(t_\alpha)=t_\beta$. Using this, similarly as before in the case of $\pi$ we can then show that $\bar{\rho}_\beta =\rho_\beta$.

Since $\trace^{\eta_\alpha} (L_{\nu_\alpha} , p_\alpha ,\alpha) \in t_\alpha$, using the $\Pi^1_{\eta_\alpha}$-correctness of $L_{\rho_\alpha}$ at $\alpha$, the elementarity of $\pi^*$, the $\Pi^1_{\eta_\beta}$-correctness of $L_{\bar\rho_\alpha}$ at $\beta$, the fact that 
\[\pi^*(\Phi^\alpha_{\eta_\alpha}(\trace^{\eta_\alpha} (L_{\nu_\alpha} , p_\alpha ,\alpha)\cap A))=\Phi^\alpha_{\eta_{\alpha}}(\trace^{\eta_\alpha} (L_{\nu_\alpha} , p_\alpha ,\alpha)\cap A)\res^\alpha_\beta\] 
(by (\ref{item_t_alpha_collapse_of_sentence_is_restriction})), and using (\ref{item_expressibility}), it follows that $\trace^{\eta_\beta} (L_{\nu_\beta}, p_\beta ,\beta) \cap A$ is not $\eta_\beta$-stationary in $\beta$. Since $K_\alpha$ and $\theta_\alpha$ are definable in $L_{\rho_\alpha}$ from $t_\alpha$, $\alpha$ and $\eta_\alpha$, they are in the domain of $\pi^*$. By elementarity and correctness, and the fact that $\bar\rho_\beta=\rho_\beta$, it follows that $\pi^*(\theta_\alpha)=\theta_\beta$, and thus, by a similar argument, it follows that $K_\beta=K_\alpha\cap\beta$ and $\trace^{\eta_\beta} (L_{\rho_\beta}, t_\beta ,\beta) \cap K_\beta$ is $\eta_\beta$-stationary in $\beta$. By (\ref{item_p_alpha_traces_cohere}), $\trace^{\eta_\beta}(L_{\nu_\beta},p_\beta,\beta)=\trace^{\eta_\alpha}(L_{\nu_\alpha},p_\alpha,\alpha)\cap\beta$, which is $\eta_\beta$-stationary in $\beta$ as shown above. By (\ref{item_t_alpha_traces_cohere}), (\ref{item_canonical_function_coherence1}) and $K_\beta=K_\alpha\cap\beta$, we have $d^\beta_{\eta_\beta}(\trace^{\eta_\beta}(L_{\rho_\beta},t_\beta,\beta)\cap K_\beta)=d^\alpha_{\eta_\alpha}(\trace^{\eta_\alpha}(L_{\rho_\alpha},t_\alpha,\alpha)\cap K_\alpha)\cap\beta$, which contains $C_\alpha\cap\beta$ and so is $\eta_\beta$-stationary in $\beta$. Hence, by definition,
$$C_\beta = d_{\eta_\beta}^\beta( \trace^{\eta_\beta}(L_{\rho_\beta}, t_\beta ,\beta) \cap K_\beta)\cap D^\beta(\eta_\beta,\eta_\beta).$$
Furthermore, by (\ref{item_t_alpha_traces_cohere}) we have
\[\trace^{\eta_\beta}(L_{\bar\rho_\beta},\pi^*(t_\alpha),\beta)=\trace^{\eta_\alpha}(L_{\rho_\alpha},t_\alpha,\alpha)\cap\beta.\]
Hence, since $\trace^{\eta_\beta}(L_{\bar\rho_\beta},\pi^*(t_\alpha),\beta)=\trace^{\eta_\beta}(L_{\rho_\beta},t_\beta,\beta)$, we have 
\begin{align*}
C_\beta &= d_{\eta_\beta}^\beta(\trace^{\eta_\beta}(L_{\rho_\beta}, t_\beta ,\beta)\cap K_\beta)\cap D^\beta(\eta_\beta,\eta_\beta)\\
    &=d_{\eta_\alpha}^\alpha(\trace^{\eta_\alpha}(L_{\rho_\alpha}, t_\alpha ,\alpha)\cap K_\alpha)\cap D^\alpha(\eta_\alpha,\eta_\alpha)\cap\beta\tag{by Lemma \ref{lemma_coherent_clubs}} \\
    &=C_\alpha \cap \beta.
\end{align*}
This ends the proof of Claim \ref{Main_Claim}.
\end{proof}

We will next define a $\xi$-stationary subset $E_A$ of $A$ which is avoided by $\tilde{S}$. 
%Notice that we may assume, without loss of generality, that $A\subseteq \REG$. For if $A \cap \REG$ is not $\xi$-stationary, then  we may just take $E_A=A\setminus \REG$, which is $\xi$-stationary and is clearly avoided by $\tilde{S}$. 
Namely, define $$E_A=\{\alpha \in A\cap \REG_\kappa \st \text{$ \trace^{\eta_\alpha}(L_{\nu_\alpha}, p_\alpha , \alpha)\cap A$ is not $\eta_\alpha$-stationary in $\alpha$, or}$$ 
$$d_{\eta_\alpha}^\alpha(\trace^{\eta_\alpha}(L_{\nu_\alpha}, p_\alpha , \alpha)\cap A)\cap\alpha\mbox{ is not $\eta_\alpha$-stationary in $\alpha$}\}$$
and let us first show that $E_A$ is a $\xi$-stationary subset of  $\kappa$. Then we will show that $\tilde{S}$ avoids $E_A$. 

\begin{claim}
    $E_A$ is $\xi$-stationary in $\kappa$.
\end{claim}

\begin{proof}
Fix $\eta <\xi$,   and let $C$ be an $\eta$-club in $\kappa$. Let $\mu>\kappa$ be the least ordinal such that $p:=\{A,B,C,\Phi^\kappa_\eta(X),\psi^\kappa_\eta(X),\varphi(B)\}\in L_\mu$ and $L_\mu$ is $\Pi^1_{\eta}$-correct at $\kappa$.

Let $C^*$ be a club in $\kappa$ such that for all $\delta\in C^*$ the following properties hold.
\begin{enumerate}
\item For any set $W\subseteq \kappa$ we have
\[\text{$W$ is $f^\kappa_{\eta}(\delta)$-stationary in $\delta$ if and only if }\<\delta,\in\>\models \Phi^\kappa_{\eta}(W)\res^\kappa_\delta\]
and
\[\text{$W$ is $f^\kappa_{\eta}(\delta)$-club in $\delta$ if and only if }\<\delta,\in\>\models \Psi^\kappa_{\eta}(W)\res^\kappa_\delta\]
(see Lemma \ref{lemma_diagonal_expressibility_of_xi_stationarity}).
\item $\delta\in \trace_{\eta}(L_\mu,p,\kappa)$ and the transitive collapse
\[\pi:L_{\mu}\{p\cup F^\kappa_{\eta}(\delta)\cup\{\kappa,\eta\}\}\to L_{\bar\mu}\]
has the following properties.
\begin{enumerate}
    \item\label{item_beta_in_trace_of_p} $\pi \restriction  \delta$ is the identity, $\pi (\kappa)=\delta$, $\pi (\eta)=f^\kappa_{\eta} (\delta)$ (see Remark \ref{remark_def_xi_trace}).
    \item\label{item_p_collapse_of_sentence_is_restriction} $\pi(\psi)=\psi\res^\kappa_\delta$
for all $\Pi^1_{\eta}$ sentences $\psi\in \textrm{dom}(\pi)$ (see Lemma \ref{lemma_collapse_equals_restriction}).
    \item $\pi(\varphi(B))=\varphi(B)\res^\kappa_\delta$ (using Lemma \ref{lemma_collapse_equals_restriction}).
    \item\label{item_p_traces_cohere} $  \trace^{f^\kappa_{\eta}(\delta)}(L_{\bar{\mu}}, \pi (p), \delta)=\trace^{\eta}(L_{\mu}, p ,\kappa)\cap\delta$
    (by Lemma \ref{lemma_coherence_of_diagonal_pi1xi_traces}).
\end{enumerate}
\end{enumerate}

Since $\kappa$ is $\Pi^1_\eta$-indescribable, it follows by the inductive hypothesis and Theorem \ref{theorem_diagonal_traces_contain_xi_clubs_diagonal} that the set $F:=\trace^{\eta}(L_\mu,p,\kappa)$ contains an $\eta$-club in $\kappa$.  If $\delta \in F\cap C^*$, then the transitive collapse  of $L_\mu\{p\cup F^\kappa_\eta(\delta)\cup\{\kappa,\eta\}\}$ is $\Pi^1_{f^\kappa_\eta(\delta)}$-correct at $\delta$, so we can assume without loss of generality that $\delta$ is regular and uncountable. Since $C$ is $\eta$-stationary in $\kappa$ and $\delta\in C^*$, it follows by correctness and elementarity that $C\cap \delta$ is $f^\kappa_\eta(\delta)$-stationary in $\delta$, and therefore $F\cap C^*\subseteq d^\kappa_\eta(C)\subseteq C$.

Let $\delta$ be the least element of $F\cap A\cap d^\kappa_0(C^*)$. 
Let 
$$\pi^{**}: L_\mu \{ p \cup F^\kappa_\xi(\delta)\cup\{\kappa,\eta\}\} \to L_{\mu_\delta}$$ be the transitive collapse. Since $\delta \in F$, $L_{\mu_\delta}$ is $\Pi^1_{f^\kappa_\eta(\delta)}$-correct at $\delta$. We will show that $\delta\in E_A$.

\medskip

Let us show first that $\eta_\delta=f^\kappa_\eta(\delta)$. To see that $\eta_\delta\geq f^\kappa_\eta(\delta)$, we consider which case applies to $\delta$. Suppose first that $\delta$ is in Case (i). Suppose $\eta_\delta<f^\kappa_\eta(\delta)$. Then, since $\eta_\delta=\zeta_\delta$ we have $\zeta_\delta<f^\kappa_\eta(\delta)$ and hence $\bar\zeta_\delta\leq f^\kappa_\eta(\delta)$. But since $\varphi(B)\res^\kappa_\delta\in L_{\mu_\delta}$, the $\Pi^1_{\bar\zeta_\delta}$-subsentence $\Phi_\delta=\forall X\psi_{\zeta_\delta}(X,B\cap\delta)$ of $\varphi(B)\res^\kappa_\delta$ is also in $L_{\mu_\delta}$, and thus, by $\Pi^1_{f^\kappa_\eta(\delta)}\cap L_{\mu_\delta}$-correctness of $L_{\mu_\delta}$ at $\delta$ we have \[L_{\mu_\delta}\models\text{``$\<\delta,\in\>\models \lnot\forall X\psi_{\zeta_\delta}(X,B\cap\delta)$''}.\] Since $\pi^{**}(\eta)=f^\kappa_\eta(\delta)$ we see that $(\pi^{**})^{-1}(\bar\zeta_\delta)\leq \eta$. Hence, using elementarity and the $\Pi^1_\eta$-correctness of $L_\mu$ at $\kappa$, we obtain
\[\<\kappa,\in\>\models \lnot (\pi^{**})^{-1}(\forall X\psi_{\zeta_\delta}(X,B\cap\delta)).\]
Since $(\pi^{**})^{-1}(\forall X\psi_{\zeta_\delta}(X,B\cap\delta))$ is a subsentence of $\varphi(B)$ (see Lemma \ref{lemma_collapse_equals_restriction}) we have $\<\kappa,\in\>\models\lnot\varphi(B)$, a contradiction. Now suppose $\delta$ is in Case (ii). Then $A\cap \delta$ is $\eta_\delta$-stationary but not $(\eta_\delta+1)$-stationary. Since $A$ is $\eta$-stationary and $\delta\in D$, it follows by $\Pi^1_\eta$-correctness of $L_\mu$ at $\kappa$, elementarity and $\Pi^1_{f^\kappa_\eta(\delta)}$-correctness of $L_{\mu_\delta}$ at $\delta$, that $\delta$ is $f^\kappa_\eta(\delta)$-stationary, and thus $\eta_\delta\geq f^\kappa_\eta(\delta)$.

Let us show that $\eta_\delta\leq f^\kappa_\eta(\delta)$. First, suppose $\delta$ is $\Pi^1_{f^\kappa_\eta(\delta)}$-indescribable. By our inductive assumption, using Theorem \ref{theorem_diagonal_traces_contain_xi_clubs_diagonal}, we see that the set $\trace^{f^\kappa_\eta(\delta)}(L_{\mu_\delta},\pi^{**}(p),\delta)$ contains an $f^\kappa_\eta(\delta)$-club in $\delta$. Furthermore, by (\ref{item_p_traces_cohere}), we have
\[\trace^{f^\kappa_\eta(\delta)}(L_{\mu_\delta},\pi^{**}(p),\delta)=\trace^\eta(L_\mu,p,\kappa)\cap\delta.\]
Since $\delta$ is the least element of $F\cap A\cap d^\kappa_0(C^*)$, it follows that $\trace^{f^\kappa_\eta(\delta)}(L_{\mu_\delta},\pi^{**}(p),\delta)\cap d^\kappa_0(C^*)$ contains an $f^\kappa_\eta(\delta)$-club in $\delta$ that is disjoint from $A$. Hence $A$ is not $(f^\kappa_\eta(\delta)+1)$-stationary in $\delta$. But, since we assumed $\eta\geq 1$, $A$ is unbounded in $\delta$, so no matter which case (Case (i) or Case (ii)) applies to $\delta$, $A\cap \delta$ is $\eta_\delta$-stationary in $\delta$. Therefore $\eta_\delta\leq f^\kappa_\eta(\delta)$. Next, suppose $\delta$ is not $\Pi^1_{f^\kappa_\eta(\delta)}$-indescribable. Then, by our inductive hypothesis, $\delta$ is not $(f^\kappa_\eta(\delta)+1)$-stationary, and so $A\cap \delta$ is not $(f^\kappa_\eta(\delta)+1)$-stationary in $\delta$, which implies $\eta_\delta\leq f^\kappa_\eta(\delta)$, no matter what case $\delta$ is in. This shows that $\eta_\delta=f^\kappa_\eta(\delta)$.

Now we show that $\mu_\delta<\nu_\delta$. Suppose $\mu_\delta\geq\nu_\delta$. Suppose $\delta$ is in Case (i). We assume that $\zeta_\delta\geq 1$, as the case where $\zeta_\delta=0$ is similar but easier. Then $f^\kappa_\eta(\delta)=\eta_\delta=\zeta_\delta$ and $Y_\delta\in L_{\nu_\delta}\subseteq L_{\mu_\delta}$ witnesses $\<\delta,\in\>\models \lnot\forall X\psi_{\zeta_\delta}(X,B\cap\delta)$. It follows by correctness and elementarity that
\[\<\kappa,\in\>\models\lnot(\pi^{**})^{-1}(\psi_{\zeta_\delta}(Y_\delta,B\cap\delta)),\]
and thus
\[\<\kappa,\in\>\models\lnot (\pi^{**})^{-1}(\forall X\psi_{\zeta_\delta}(X,B\cap\delta)),\]
where $(\pi^{**})^{-1}(\forall X\psi_{\zeta_\delta}(X,B\cap\delta))$ is a subsentence of $\varphi(B)$.
This implies $\<\kappa,\in\>\models\lnot\varphi(B)$, a contradiction. Now suppose, $\delta$ is in Case (ii). We assume $\bar\eta_\delta\geq 1$ since the case where $\bar\eta_\delta=0$ is similar but easier. Then $\eta_\delta=\bar\eta_\delta$ and $D_\delta\in L_{\nu_\delta}\subseteq L_{\mu_\delta}$. So, by correctness and elementarity it follows that $(\pi^{**})^{-1}(D_\delta)$ is an $(\pi^{**})^{-1}(\eta_\delta)=\eta$-stationary subset of $\kappa$ with $d^\kappa_\eta((\pi^{**})^{-1}(D_\delta))\cap A=\emptyset$, which contradicts that $A$ is $\xi$-stationary in $\kappa$ and $\eta<\xi$.

Finally, let us show that $ \trace^{\eta_\delta}(L_{\mu_\delta},\pi^{**}(p),\delta)\cap A\cap d^\kappa_0(C^*)=\emptyset$. We have
\begin{align*}
\trace^{\eta_\delta}(L_{\mu_\delta},\pi^{**}(p),\delta) \cap A\cap d^\kappa_0(C^*)     
    &= \trace^{\eta}(L_\mu,p,\kappa)  \cap  A\cap d^\kappa_0(C^*) \cap \delta \\
    &=F\cap A\cap d^\kappa_0(C^*) \cap\delta\\
    &=\emptyset.
\end{align*}

If $\delta \not \in E_A$, then $\trace^{\eta_\delta}(L_{\nu_\delta}, p_\delta ,\delta)\cap A$ is  $\eta_\delta$-stationary  in $\delta$. Since $\mu_\delta <\nu_\delta$ and both $L_{\nu_\delta}$ and $L_{\mu_\delta}$ are $\Pi^1_{\eta_\delta}$-correct at $\delta$, it follows from Lemma \ref{lemma_basic_properties_of_diagonal_xi_trace} that there exists a club $D\subseteq \delta$ such that
$$D\cap \trace^{\eta_\delta} (L_{\nu_\delta}, p_\delta, \delta) \subseteq \trace^{\eta_\delta} (L_{\mu_\delta}, \pi^{**}(p), \delta ).$$
But then the set
\[\trace^{\eta_\delta}(L_{\nu_\delta},p_\delta,\delta) \cap A\cap d^\kappa_0(C^*) \cap D\]
is $\eta_\delta$-stationary in $\delta$ (since $\eta_\delta=f^\kappa_\eta(\delta)\geq 1$) and
\[\trace^{\eta_\delta}(L_{\nu_\delta},p_\delta,\delta) \cap A\cap d^\kappa_0(C^*) \cap D\subseteq \trace^{\eta_\delta}(L_{\mu_\delta},\pi^{**}(p),\delta) \cap A\cap d^\kappa_0(C^*) =\emptyset,\]
a contradiction.

We have thus shown that $C\cap E_A \ne \emptyset$, and since $C$ was an arbitrary $\eta$-club, for $0<\eta <\xi$, it follows that $E_A$ is $\xi$-stationary, as desired.   
\end{proof}

We next show that $\widetilde S$ avoids $E_A$, that is, for all $\alpha\in  \REG \cap C^0$ there is a club $D_\alpha^\avoid$ in $\alpha$ such that $E_A\cap d^\alpha_{\eta_\alpha}(C_\alpha)\cap D_\alpha^\avoid=\emptyset$. So fix  $\alpha\in \REG \cap C^0$ and assume that $d_{\eta_\alpha}^\alpha(C_\alpha)\cap\alpha\neq\emptyset$ (otherwise there is nothing to prove). There are two cases to consider.

Suppose first that  $C_\alpha=d_{\eta_\alpha}^\alpha(\trace^{\eta_\alpha}(L_{\nu_\alpha},p_\alpha,\alpha)\cap A)\cap D^\alpha(\eta_\alpha,\eta_\alpha)$. We let $D_\alpha^\avoid:=D_\alpha^\cohere$ be the club defined in the proof of Claim \ref{Main_Claim}, so that for all $\beta\in d_{\eta_\alpha}^\alpha(C_\alpha)\cap D_\alpha^\cohere$, $\beta$ is regular uncountable, $\eta_\beta=f^\alpha_{\eta_\alpha}(\beta)$ and $C_\beta=C_\alpha \cap\beta$. Fix $\beta\in d_{\eta_\alpha}^\alpha(C_\alpha)\cap D_\alpha^\avoid$. Then $d_{\eta_\alpha}^\alpha(\trace^{\eta_\alpha}(L_{\nu_\alpha}, p_\alpha,\alpha)\cap A)$ is $\eta_\beta$-stationary in $\beta$. Moreover, by the proof of coherence,
$$\trace^{\eta_\alpha}(L_{\nu_\alpha},p_\alpha,\alpha) =\trace^{\eta_\beta}(L_{\nu_\beta}, p_\beta,\beta)\cap \beta.$$  Since $\beta\in D^\alpha(\eta_\alpha,\eta_\alpha)$, it follows by Lemma \ref{lemma_diagonal_transitivity} that $\trace^{\eta_\beta}(L_{\nu_\beta}, p_\beta,\beta)\cap A$ is $\eta_\beta$-stationary in $\beta$. Since both $\trace^{\eta_\beta}(L_{\nu_\beta}, p_\beta,\beta)\cap A$ and are $\eta_\beta$-stationary in $\beta$ we see that $\beta\notin E_A$. Thus $E_A\cap d_{\eta_\alpha}^\alpha(C_\alpha)\cap D_\alpha^\avoid =\emptyset$.

Now suppose $C_\alpha=d_{\eta_\alpha}^\alpha(\trace^{\eta_\alpha}(L_{\rho_\alpha},t_\alpha,\alpha)\cap K_\alpha)\cap D^\alpha(\eta_\alpha,\eta_\alpha)$. Let $D_1$ be a club in $\alpha$ such that $d^\alpha_{\eta_\alpha}(X)\cap D_1\subseteq d^\alpha_{\theta_\alpha}(X)$ for all $X\subseteq \alpha$ (Lemma \ref{lemma_basic_facts}(6)), and let $D_\alpha^{\avoid}=D_\alpha^\cohere\cap D_1$. Suppose $\beta\in d^\alpha_{\eta_\alpha}(C_\alpha)\cap D_\alpha^{\avoid}$. Since $C_\alpha\subseteq D^\alpha(\eta_\alpha,\eta_\alpha)$, we have $\beta\in D^\alpha(\eta_\alpha,\eta_\alpha)$. Since $C_\alpha\subseteq d^\alpha_{\eta_\alpha}(\trace^{\eta_\alpha}(L_{\rho_\alpha},t_\alpha,\alpha)\cap K_\alpha)$, it follows by Lemma \ref{lemma_diagonal_transitivity} that $\beta\in d^\alpha_{\eta_\alpha}(\trace^{\eta_\alpha}(L_{\rho_\alpha},t_\alpha,\alpha)\cap K_\alpha)$. Moreover, since $\beta\in d^\alpha_{\eta_\alpha}(C_\alpha)\cap D^\cohere_\alpha$, we have $\beta\in\trace^{\eta_\alpha}(L_{\nu_\alpha},p_\alpha,\alpha)$ (this was already demonstrated in the proof of Claim \ref{Main_Claim} in the case where $C_\alpha=d^\alpha_{\eta_\alpha}(\trace^{\eta_\alpha}(L_{\rho_\alpha},t_\alpha,\alpha)\cap K_\alpha)\cap D^\alpha(\eta_\alpha,\eta_\alpha)$). Since $\trace^{\eta_\alpha}(L_{\rho_\alpha},t_\alpha,\alpha)\cap K_\alpha\subseteq K_\alpha$, Lemma \ref{lemma_basic_facts}(1) gives $\beta\in d^\alpha_{\eta_\alpha}(K_\alpha)$. Since $\beta\in D_1$ and $K_\alpha$ is a $\theta_\alpha$-club in $\alpha$, we have $\beta\in d^\alpha_{\eta_\alpha}(K_\alpha)\cap D_1\subseteq d^\alpha_{\theta_\alpha}(K_\alpha)\subseteq K_\alpha$. Thus $\beta\in\trace^{\eta_\alpha}(L_{\nu_\alpha},p_\alpha,\alpha)\cap K_\alpha$, and this set is disjoint from $E_A$, since $E_A\subseteq A$. This shows that $\tilde S$ avoids $E_A$.

\medskip
We may finally  extend $\tilde S$ to a $\square_\kappa^{<\xi}$-sequence on $\LIM_\kappa$. First, we extend it to the whole of $C^0$  by using a global square sequence  $\langle D_\alpha :\alpha \in \SING \rangle$ (Definition \ref{definition_globalsquare}) and setting $C_\alpha =D_\alpha$ and $\eta_\alpha =0$ for all $\alpha \in \SING \cap C^0$. Since $E_A\subseteq \REG_\kappa$, the extended sequence still avoids $E_A$. 

Now note that if $\alpha$ is a limit ordinal less than $\kappa$ that is not in $C^0$, then $\bar{C}$ is bounded below $\alpha$, so may define $C_\alpha =\alpha \setminus (\sup (\bar{C}\cap \alpha)+1)$, and set $\eta_\alpha=0$. Then $C_\alpha$ is a club subset of $\alpha$ and coherence holds, because if $\beta\in d_0(C_\alpha)$, then $\bar{C}$ is also bounded below $\beta$, and therefore $\beta \not \in C^0$, so $C_\beta =C_\alpha \cap \beta$. So we can extend $\tilde S$ further to all $\alpha \in \LIM_\kappa$. This sequence may not avoid $E_A$, but it does avoid $E:=E_A\cap C^0$, which is a $\xi$-stationary subset of $A$.

This completes the proof of Theorem \ref{theorem_diagonal_squares}. 
\end{proof}

It only remains to prove Theorem \ref{theorem_diagonal_traces_contain_xi_clubs_diagonal}, which we do next.

\begin{proof}[Proof of Theorem \ref{theorem_diagonal_traces_contain_xi_clubs_diagonal}] We are in the inductive step at $(\kappa,\xi)$, and Remark \ref{remark_induction} applies (in particular Theorem \ref{theorem_equivalence_of_xi_and_xi_s_stationarity} at $(\kappa,\xi)$ is already proved).

For each $\alpha\in \trace_\xi(L_\nu,p,\kappa)$ let $\pi_\alpha:X^\xi_\alpha(L_\nu,p,\kappa)\to L_{\nu_\alpha}$ be the transitive collapse of $X^\xi_\alpha(L_\nu,p,\kappa)$.

First we prove (1). Suppose $\kappa$ is $\Pi^1_\xi$-indescribable. We will define a set $E^\xi\subseteq\kappa$ that is $(\xi+1)$-stationary in $\kappa$ and show that $E^\xi\subseteq\trace^\xi(L_\nu,p,\kappa)$. 

%First let us show that the set $\trace^\xi(L_\nu,p,\kappa)$ of $\alpha\in\trace_\xi(L_\nu,p,\kappa)$ such that $L_{\nu_\alpha}$ is $\Pi^1_{f^\kappa_\xi(\alpha)}\cap L_{\nu_\alpha}$-correct at $\alpha$ is $(\xi +1)$-stationary in $\kappa$.

For all $\Pi^1_\xi$ sentences $\psi$ over $\kappa$, if $(\kappa,\in)\models\psi$ we let
\[R^\xi_\psi=\{\alpha\in\REG\cap\kappa\st (\alpha ,\in)\models\psi\res^\kappa_\alpha\}\]
and otherwise we let $R^\xi_\psi=\kappa$. For $\alpha\in \trace_\xi(L_\nu,p,\kappa)$ we define
\[R^\xi_\alpha=\bigcap_{\psi\in\Pi^1_\xi\cap X^\xi_\alpha(L_\nu,p,\kappa)}R^\xi_\psi.\]
Since $|X^\xi_\alpha(L_\nu,p,\kappa)|\leq\alpha$, it follows that $R^\xi_\alpha$ is in the $\Pi^1_\xi$-indescribability filter $\Pi^1_\xi(\kappa)^*$ on $\kappa$. Furthermore, if $\trace_\xi(L_\nu,p,\kappa)\cap\alpha$ is unbounded in $\alpha$ then 
\[R^\xi_\alpha=\bigcap\{R^\xi_\eta\st\eta\in\trace_\xi(L_\nu,p,\kappa)\cap\alpha\}.\] 
Let $C^\nu_{\kappa,\xi}$ be the club subset of $\kappa$ obtained from Lemma \ref{lemma_collapse_equals_restriction}. By normality, the set
\[E^\xi=\{\alpha\in d_0(\trace_\xi(L_\nu,p,\kappa))\cap C^\nu_{\kappa,\xi}\st \alpha\in\bigcap\{R^\xi_\eta\st\eta\in\trace_\xi(L_\nu,p,\kappa)\cap\alpha\}\}\]
is in the filter $\Pi^1_\xi(\kappa)^*$ and is hence $(\xi +1)$-s-stationary in $\kappa$ by \cite[Proposition 6.18]{MR4693983}, and is thus $\xi$-stationary in $\kappa$ (since we already proved Theorem \ref{theorem_equivalence_of_xi_and_xi_s_stationarity} at $(\kappa,\xi)$).

Let us show that $E^\xi\subseteq\trace^\xi(L_\nu,p,\kappa)$. Choose $\alpha\in E^\xi$. We must show that $L_{\nu_\alpha}$ is $\Pi^1_{f^\kappa_\xi(\alpha)}\cap L_{\nu_\alpha}$-correct at $\alpha$. 

So suppose $\varphi$ is a $\Pi^1_{f^\kappa_\xi(\alpha)}$ sentence over $\alpha$ that belongs to $L_{\nu_\alpha}$ and
\[L_{\nu_\alpha}\models\text{``$(\alpha,\in)\models\varphi$''}.\]
Since $\pi_\alpha^{-1}(\varphi)\in X^\xi_\alpha(L_\nu,p,\kappa)$ and since $\alpha\in\trace_\xi(L_\nu,p,\kappa)\cap C^\nu_{\kappa ,\xi}$ it follows that $\pi_\alpha^{-1}(f^\kappa_\xi(\alpha))=\xi$ and hence by elementarity we see that $\pi_\alpha^{-1}(\varphi)$ is a $\Pi^1_\xi$ sentence over $\kappa$ and
\[L_\nu\models\text{``$(\kappa,\in)\models\pi_\alpha^{-1}(\varphi)$''}.\]
Therefore $(\kappa,\in)\models\pi_\alpha^{-1}(\varphi)$. Since $\trace_\xi(L_\nu,p,\kappa)\cap\alpha$ is unbounded in $\alpha$ and $\alpha\in E^\xi$, we have
\[\alpha\in\bigcap\{R^\xi_\eta\st\eta\in\trace_\xi(L_\nu,p,\kappa)\cap\alpha\}=R^\xi_\alpha.\]
Since $\pi_\alpha^{-1}(\varphi)\in X^\xi_\alpha(L_\nu,p,\kappa)$, it follows from the definition of $R^\xi_\alpha$ that $(\alpha,\in)\models\pi_\alpha^{-1}(\varphi)\res^\kappa_\alpha$. But since $\alpha\in C^\nu_{\kappa,\xi}$, using Lemma \ref{lemma_collapse_equals_restriction}, we see that 
\[\pi_\alpha^{-1}(\varphi)\res^\kappa_\alpha=\pi_\alpha(\pi_\alpha^{-1}(\varphi))=\varphi\]
and hence $(\alpha,\in)\models \varphi$.

Conversely, suppose $\varphi\in\Pi^1_{f^\kappa_\xi(\alpha)}\cap L_{\nu_\alpha}$ and $(\alpha,\in)\models\varphi$. We must show that \[L_{\nu_\alpha}\models\text{``$(\alpha,\in)\models\varphi$''}.\] If not, then \[L_{\nu_\alpha}\models\text{``$(\alpha,\in)\models\neg \varphi$''}.\] But then, by considering cases in which $f^\kappa_\xi(\alpha)$ is either a limit or a successor ordinal, and by using the fact established in the previous paragraph that whenever $\psi$ is a $\Pi^1_{f^\kappa_\xi(\alpha)}$ sentence over $(\alpha,\in)$ and
\[L_{\nu_\alpha}\models \text{``$(\alpha,\in)\models\psi$''}\]
we have $(\alpha,\in)\models\psi$, we can easily obtain a contradiction.

Thus, $\trace^\xi(L_\nu,p,\kappa)$ contains a $(\xi+1)$-stationary set and is hence $(\xi+1)$-stationary in $\kappa$.

Now, let us prove (2). Suppose $\trace^\xi(L_{\nu},p,\kappa)$ is $\xi$-stationary in $\kappa$. We will define a club $C^\kappa_p$ in $\kappa$ such that $\trace^\xi(L_{\nu},p,\kappa)$ is $\xi$-club in $\kappa$.

For each $\Pi^1_\xi$ sentence $\psi$ over $(\kappa,\in)$, let $D^\kappa_\psi$ be the club subset of $\kappa$ obtained from Proposition \ref{proposition_restriction_of_a_restriction}; that is, for all regular $\alpha\in D^\kappa_\psi$ there is a club $E^\alpha_\psi$ in $\alpha$ such that for all regular $\beta\in E^\alpha_\psi$ we have $(\psi\res^\kappa_\alpha)\res^\alpha_\beta=\psi\res^\kappa_\beta$. For each $\alpha\in \trace_\xi(L_\nu,p,\kappa)$, let 
\[D^\kappa_\alpha=\bigcap_{\psi\in\Pi^1_\xi\cap X^\xi_\alpha(L_\nu,p,\kappa)}D^\kappa_\psi,\]
and note that $D^\kappa_\alpha$ is a club in $\kappa$ since $|X^\xi_\alpha(L_\nu,p,\kappa)|\leq\alpha<\kappa$. Furthermore, if $\trace_\xi(L_\nu,p,\kappa)\cap\alpha$ is unbounded in $\alpha$ then
\[D^\kappa_\alpha=\bigcap\{D^\kappa_\gamma\st\gamma\in \trace_\xi(L_\nu,p,\kappa)\cap\alpha\}.\]
By Lemma \ref{lemma_collapse_equals_restriction}, there is a club $C^\nu_{\kappa,\xi}$ in $\kappa$ such that for all $\alpha\in C^\nu_{\kappa,\xi}\cap\trace_\xi(L_\nu,p,\kappa)$ if $\pi_\alpha:X^\xi_\alpha(L_\nu,p,\kappa)\to L_{\nu_\alpha}$ is the transitive collapse, then $\pi_\alpha(\varphi)=\varphi\res^\kappa_\alpha$ for all $\Pi^1_\xi$-sentences $\varphi\in \text{dom}(\pi_\alpha)$. Notice that, by normality of the club filter, there is a club $C^\kappa_p$ in $\kappa$ such that
\[C^\kappa_p\subseteq\{\alpha\in d_0(\trace_\xi(L_\nu,p,\kappa)\cap C^\nu_{\kappa,\xi})\st\alpha\in\bigcap\{D^\kappa_\gamma\st\gamma\in\trace_\xi(L_\nu,p,\kappa)\cap\alpha\}\}.\]
%\[C^*=\{\alpha\in d_0(C_\xi\cap \trace_\xi (L_\nu, p,\kappa))\st  \alpha\in\bigcap\{S^\xi_\eta\st\eta\in\trace^\xi(L_\nu,p,\kappa)\}\}.\]
We will show that $C^\kappa_p\cap \trace^\xi(L_\nu,p,\kappa)$ is $\xi$-club in $\kappa$.

Since $\trace^\xi(L_\nu,p,\kappa)$ is $\xi$-stationary in $\kappa$, it follows that the set $C^\kappa_p\cap \trace^\xi(L_\nu,p,\kappa)$ is $\xi$-stationary in $\kappa$ (see Lemma \ref{lemma_club_characterization}), and so it suffices to show that it is $\xi$-stationary closed below $\kappa$. So suppose that $C^\kappa_p\cap\trace^\xi(L_\nu,p,\kappa)$ is $f^\kappa_\xi(\alpha)$-stationary in $\alpha$, for some $\alpha <\kappa$,  and for the sake of contradiction assume $\alpha\notin C^\kappa_p\cap\trace^\xi(L_\nu,p,\kappa)$. Thus, we may assume $\alpha\notin \trace^\xi(L_\nu,p,\kappa)$. 
Since $\alpha$  is $f^\kappa_\xi(\alpha)$-stationary, by our inductive assumption that Theorem \ref{theorem_diagonal_squares} holds for  $\alpha$ and the ordinal $f^\kappa_\xi(\alpha)<\alpha^+$, it follows that $\alpha$ is $\Pi^1_\eta$-indescribable for all $\eta<f^\kappa_\xi(\alpha)$. Now, $\alpha\notin\trace^\xi(L_\nu,p,\kappa)$ implies $L_{\nu_\alpha}$ is not $\Pi^1_{f^\kappa_\xi(\alpha)}\cap L_{\nu_\alpha}$-correct at $\alpha$, and hence there is some $\varphi\in \Pi^1_{f^\kappa_\xi(\alpha)}\cap L_{\nu_\alpha}$ such that, say,  $L_{\nu_\alpha}\models$ ``$(\alpha,\in)\models\varphi$'' and yet $(\alpha,\in)\models\lnot\varphi$.  Since $L_{\nu_\alpha}\models$ ``$(\alpha,\in)\models\varphi$'' we see that $X^\xi_\alpha(L_\nu,p,\kappa)\models$ ``$(\kappa,\in)\models\pi_\alpha^{-1}(\varphi)$'' and hence $L_\nu\models$ ``$(\kappa,\in)\models\pi_\alpha^{-1}(\varphi)$'', which implies $(\kappa,\in)\models\pi_\alpha^{-1}(\varphi)$. Since $\alpha$ is $\Pi^1_\eta$-indescribable for all $\eta<f^\kappa_\xi(\alpha)$ it follows that 
\[C=\{\beta<\alpha\st (\beta,\in)\models\lnot\varphi\res^\alpha_\beta\}\]
is $\eta_0$-club in $\alpha$ for some fixed $\eta_0<f^\kappa_\xi(\alpha)$. Since $\alpha\in C^\kappa_p$, it follows that $\alpha\in D^\kappa_\alpha$ and hence $\alpha\in D^\kappa_{\pi_\alpha^{-1}(\varphi)}$. Therefore, we may let $E^\alpha_{\pi^{-1}(\varphi)}$ be the club subset of $\alpha$ obtained from Proposition \ref{proposition_restriction_of_a_restriction}. Since $\alpha\in d_0(C^\nu_{\kappa,\xi})$ and $\trace^\xi(L_\nu,p,\kappa)$ is $f^\kappa_\xi(\alpha)$-stationary in $\alpha$, we may fix an 
\[\beta\in C\cap C^\nu_{\kappa,\xi}\cap E^\alpha_{\pi^{-1}(\varphi)}\cap \trace^\xi(L_\nu,p,\kappa)\]
such that $\pi_\alpha^{-1}(\varphi)\in X^\xi_\beta(L_\nu,p,\kappa)$. By Remark \ref{remark_def_xi_trace}, $\pi_\alpha(\xi)=f^\kappa_\xi(\alpha)$ and so it follows that $L_\nu$ satisfies that $\pi_\alpha^{-1}(\varphi)$ is a $\Pi^1_\xi$ sentence over $\kappa$. Thus, $L_{\nu_\beta}$ satisfies that $\pi_\beta(\pi_\alpha^{-1}(\varphi))$ is a $\Pi^1_{f^\kappa_\xi(\beta)}$ sentence over $\beta$. Furthermore, since $L_\nu\models$ ``$(\kappa,\in)\models\pi_\alpha^{-1}(\varphi)$'' and $\beta\in\trace^\xi(L_\nu,p,\kappa)$ we have $(\beta,\in)\models\pi_\beta(\pi_\alpha^{-1}(\varphi))$. While $(\beta,\in)\models\lnot\varphi\res^\alpha_\beta$ because $\beta\in C$. This is a contradiction because
\begin{align*}
\pi_\beta(\pi_\alpha^{-1}(\varphi))&=(\pi_\alpha^{-1}(\varphi))\res^\kappa_\beta \tag{since $\beta\in C^\nu_{\kappa,\xi}$}\\
	&=(\pi_\alpha^{-1}(\varphi)\res^\kappa_\alpha)\res^\alpha_\beta\tag{since $\alpha\in D^\kappa_{\pi_\alpha^{-1}(\varphi)}$ and $\beta\in E^\alpha_{\pi^{-1}(\varphi)}$}\\
	&=(\pi_\alpha\circ\pi_{\alpha}^{-1}(\varphi))\res^\alpha_\beta\tag{since $\alpha\in C^\nu_{\kappa,\xi}$}\\
	&=\varphi\res^\alpha_\beta
\end{align*}
\end{proof}

%\bibliographystyle{alpha} 
%\bibliographystyle{plain} 
%\bibliography{masterbiblio}

\end{document}